\documentclass{amsart}

\usepackage{amsmath,amssymb,amsthm,mathtools,bm,mathrsfs}
\usepackage{enumitem}
\usepackage{needspace}
\usepackage{aliascnt}
\usepackage{iftex}
\ifptex
  \usepackage[dvipdfmx,hidelinks]{hyperref}
\else
  \usepackage[hidelinks]{hyperref}
\fi
\usepackage{cleveref}

\numberwithin{equation}{section}

\theoremstyle{plain}
\newtheorem{theorem}{Theorem}[section]
\newaliascnt{proposition}{theorem}
\newtheorem{proposition}[proposition]{Proposition}
\aliascntresetthe{proposition}
\newaliascnt{lemma}{theorem}
\newtheorem{lemma}[lemma]{Lemma}
\aliascntresetthe{lemma}
\newaliascnt{corollary}{theorem}
\newtheorem{corollary}[corollary]{Corollary}
\aliascntresetthe{corollary}
\crefname{theorem}{Theorem}{Theorems}
\crefname{proposition}{Proposition}{Propositions}
\crefname{lemma}{Lemma}{Lemmas}
\crefname{corollary}{Corollary}{Corollaries}

\theoremstyle{definition}
\newaliascnt{definition}{theorem}
\newtheorem{definition}[definition]{Definition}
\aliascntresetthe{definition}
\crefname{definition}{Definition}{Definitions}

\theoremstyle{remark}
\newaliascnt{remark}{theorem}
\newtheorem{remark}[remark]{Remark}
\aliascntresetthe{remark}
\crefname{remark}{Remark}{Remarks}
\crefname{section}{Section}{Sections}
\crefname{equation}{Equation}{Equations}

\setlist[enumerate]{leftmargin=2em,itemsep=0.25em,topsep=0.25em}
\newcommand{\R}{\mathbb R}
\newcommand{\C}{\mathbb C}
\newcommand{\HH}{\mathbb H}
\newcommand{\OO}{\mathrm{O}}
\newcommand{\SO}{\mathrm{SO}}
\newcommand{\UU}{\mathrm{U}}
\newcommand{\SU}{\mathrm{SU}}
\newcommand{\Sp}{\mathrm{Sp}}
\newcommand{\Spin}{\mathrm{Spin}}
\newcommand{\GL}{\mathrm{GL}}
\newcommand{\SL}{\mathrm{SL}}
\newcommand{\N}{\mathbb N}
\newcommand{\E}{\mathbb E}
\newcommand{\1}{\mathbf 1}
\newcommand{\Pyr}{\mathcal P}
\newcommand{\Meas}{\mathcal M}
\newcommand{\ip}[2]{\langle#1,#2\rangle}
\newcommand{\norm}[1]{\lVert#1\rVert}
\newcommand{\abs}[1]{\lvert#1\rvert}
\newcommand{\dd}{\,\mathrm d}
\DeclareMathOperator{\Tr}{Tr}

\DeclareMathOperator{\Sym}{Sym}
\DeclareMathOperator{\Wg}{Wg}
\DeclareMathOperator{\supp}{supp}
\DeclareMathOperator{\cX}{\mathcal{X}}

\title{Gaussian pyramid limits\\ of high-dimensional classical groups}
\author[S. L. Cacciatori]{Sergio Luigi Cacciatori}
\address{Department of Science and High Technology, Universit\`a dell'Insubria,
Via Valleggio 11, IT-22100 Como, Italy; and INFN, Via Celoria 16,
IT-20133 Milano, Italy}
\email{sergio.cacciatori@uninsubria.it}

\author[T. Shioya]{Takashi Shioya}
\address{Mathematical Institute, Tohoku University, Sendai, Japan}
\email{shioya@math.tohoku.ac.jp}

\author[P. Ursino]{Pietro Ursino}
\address{Department of Mathematics and Informatics, Universit\`a degli Studi
 di Catania, Viale Andrea Doria 6, 95125 Catania, Italy; and National
 Group for Algebraic and Geometric Structures and their Applications
 (GNSAGA), INdAM, Italy}
\email{pietro.ursino@unict.it}

\author[S. Yokota]{Shigeaki Yokota}
\address{Department of Mathematics, Graduate School of Science,
The University of Osaka, Japan}
\email{shigeaki.yokota.t4@dc.tohoku.ac.jp}
\date{}

\begin{document}

\begin{abstract}
We determine the high-dimensional limits of
the special orthogonal group $\SO(n)$, the special unitary group $\SU(n)$,
the compact symplectic group $\Sp(n)$, and the spin group $\Spin(n)$,
equipped with normalized Haar probability measures and intrinsic
Frobenius metrics, with the spin metric pulled back from
$\SO(n)$.
After scaling the distances by $\sqrt n$, the limits are
explicit multiples of the infinite-dimensional standard
Gaussian pyramid.
The proof combines fixed-degree Haar--Gaussian moment
comparisons with Gaussian Fock-space reconstruction and
heat-semigroup regularization.
These methods extend the comparison from polynomial
observables to general Lipschitz observables and transfer
their Lipschitz bounds to the Gaussian limit.
\end{abstract}

\maketitle

\section{Introduction}\label{sec:introduction}

The spheres $S^n(\sqrt n)\subset\R^{n+1}$, with their uniform probability
measures, converge as $n\to\infty$ to the infinite-dimensional Gaussian
pyramid $\Gamma^\infty$ \cite[Theorem~1.1(3)]{ShioyaSphere}.
In the study of measure concentration initiated by L\'evy and Milman,
Gromov introduced the observable distance between
metric measure spaces (\emph{mm-spaces}) and the associated concentration
topology \cite[\S3\textonehalf]{Gromov}.  The second author developed this
theory further in \cite{ShioyaMMG}, formalizing Gromov's notion of a pyramid.
A pyramid is a generalization of an mm-space,
defined as a set of mm-isomorphism classes of mm-spaces
satisfying certain axioms.
The space of pyramids forms a natural compactification
(called the \emph{pyramidal compactification})
of the space of mm-spaces with the concentration topology.
In this compactification, the pushforwards of the measures by
$1$-Lipschitz maps describe the limit.  For the spheres above, this limit
realizes infinite-dimensional Gaussian space as a pyramid.
The basic definitions are recalled in \Cref{sec:preliminaries}.

The concentration topology and its pyramidal compactification
have been developed in several directions.
These include stability results for curvature conditions
under concentration convergence
\cite{funano-shioya2013concentration,kazukawa-ozawa-suzuki2020rough,oshima2023negative,ozawa-yokota2019rcd}
and Mosco convergence of Cheeger energies
\cite{gigli-vincini2024heat}.
The invariants and structure of pyramids have also been investigated
\cite{esaki-kazukawa-mitsuishi2024invariants,gigli-suzuki-vincini2026pyramids,kazukawa-nakajima-shioya2026bundle,ozawa2017concentration,ozawa2015limit,yokota2026observable}.
Explicit pyramid limits have been obtained for
complex projective spaces \cite{ShioyaSphere},
Stiefel and flag manifolds \cite{shioya-takatsu2018stiefel-flag},
ellipsoids \cite{kazukawa-shioya2024ellipsoids},
Euclidean spaces equipped with generalized Cauchy distributions
\cite{esaki-kazukawa-mitsuishi2025cones},
Poincar\'e balls equipped with beta-type measures
\cite{yokota2026poincare},
and hyperbolic spaces equipped with certain radial probability measures
\cite{yokota2026hyperbolic}.

In this paper, we establish
Gaussian-pyramid limit theorems for compact
classical groups equipped with Frobenius
metrics. The main difficulty is to show that every subsequential
pyramid limit is contained in the corresponding Gaussian
pyramid. Fixed-degree Haar--Gaussian moment comparisons
apply to polynomial observables, whereas this upper
inclusion requires control of the joint distributions
of finite families of Lipschitz observables.

The groups $\SO(n)$, $\SU(n)$, and $\Sp(n)$ carry
the raw Frobenius Riemannian metrics and Haar probability
measures defined in \Cref{sec:preliminaries}.
The Riemannian metric on $\Spin(n)$ is the pullback of
the metric on $\SO(n)$ along the covering map.

\begin{theorem}\label{thm:main}
As $n\to\infty$, the four mm-spaces
\[
 \sqrt n\,\SO(n),\qquad \sqrt n\,\SU(n),\qquad
 \sqrt n\,\Sp(n),\qquad \sqrt n\,\Spin(n)
\]
converge weakly, as pyramids, to
$\sqrt2\,\Gamma^\infty$, $\Gamma^\infty$,
$2^{-1/2}\Gamma^\infty$, and $\sqrt2\,\Gamma^\infty$, respectively.
\end{theorem}

Let $\SO(n)_{\mathrm{ch}}$, $\SU(n)_{\mathrm{ch}}$, and
$\Sp(n)_{\mathrm{ch}}$ denote the mm-spaces on these groups with normalized
Haar measure and the chordal distance, i.e.,
the ambient distance induced by the raw Frobenius norm.

\begin{theorem}\label{thm:connected-chordal-limit}
As $n\to\infty$, the three mm-spaces
$\sqrt n\,\SO(n)_{\mathrm{ch}}$, $\sqrt n\,\SU(n)_{\mathrm{ch}}$, and
$\sqrt n\,\Sp(n)_{\mathrm{ch}}$ converge weakly to
$\sqrt2\,\Gamma^\infty$, $\Gamma^\infty$, and
$2^{-1/2}\Gamma^\infty$, respectively.
\end{theorem}

Let $\OO(n)_{\mathrm{ch}}$ denote the full orthogonal group
equipped with normalized Haar measure and the chordal
Frobenius distance.
It has two connected components, each of Haar measure $1/2$.
Under the scaling by $\sqrt{n}$, the distance between
the two components tends to infinity, while each component,
equipped with the normalized restriction of Haar measure,
converges to $\sqrt2\,\Gamma^\infty$.
The limit therefore retains two separate Gaussian contributions,
each carrying half of the total measure.
This is expressed by the weighted direct sum
$(\sqrt{2}\,\Gamma^\infty)^{1/2}+(\sqrt{2}\,\Gamma^\infty)^{1/2}$,
whose precise definition is given in \Cref{sec:preliminaries}.

\begin{corollary}\label{thm:orthogonal-direct-sum}
As $n\to\infty$,
$\sqrt{n}\,\OO(n)_{\mathrm{ch}}$
converges weakly to $(\sqrt{2}\,\Gamma^\infty)^{1/2}+(\sqrt{2}\,\Gamma^\infty)^{1/2}$.
\end{corollary}

This limit is distinct from $a\Gamma^\infty$ for every $a>0$,
as shown in Remark~\ref{rem:orthogonal-limit-variance}.

Shioya and Takatsu proved Gaussian limit theorems
for Stiefel and (projective) flag manifolds equipped
with the chordal Frobenius distance and normalized
invariant measures
\cite{shioya-takatsu2018stiefel-flag}.
For Stiefel manifolds of $n\times k_n$ matrices,
their theorem applies, in particular, when
$k_n=o(n^{1/3})$.
It does not cover the full-rank case $k_n=n$,
where the Stiefel manifolds are
$\OO(n)$, $\UU(n)$, and $\Sp(n)$.
In this paper, we study $\SO(n)$, $\SU(n)$,
and $\Sp(n)$ with both intrinsic and chordal
Frobenius distances, as well as $\Spin(n)$
with its intrinsic metric.

To prove the Gaussian lower inclusion, we construct Lipschitz
maps from the classical groups with their chordal Frobenius distances
to finite-dimensional Euclidean spaces using matrix entries.
Under Haar measure, the distributions of these maps converge to Gaussian
distributions. By controlling their Lipschitz constants, we show that every
subsequential chordal pyramid limit contains all finite-dimensional
standard Gaussian spaces with their distances scaled by
the corresponding factor in \Cref{thm:connected-chordal-limit}.
This yields the Gaussian lower inclusion.

For the upper inclusion, we must approximate the joint law of each finite
family of bounded $1$-Lipschitz observables arising in a subsequential pyramid
limit by such laws on finite-dimensional Gaussian spaces, with the
corresponding scaling in \Cref{thm:main}. After heat regularization, we
combine the fixed-degree Haar--Gaussian comparison with estimates for Laplace
eigenvalues and Fock-space reconstruction to realize the finite-degree limits on a
common Gaussian probability space, preserving multiplication and the
limiting heat evolution. Uniform heat-tail estimates then give joint
convergence of the regularized observables, their squares, and their
further heat evolutions.

This joint convergence allows us to transfer finite-time semigroup
variances, even though pointwise gradients on the varying spaces cannot be
compared directly. Letting the variance time tend to zero on the Gaussian
space yields the required bound on the weighted Gaussian carr\'e du champ.
Finite-dimensional conditional expectations then produce $1$-Lipschitz
observables with convergent joint laws. Finally, removing the original
heat regularization gives the upper inclusion.
Since the chordal distance is bounded by the intrinsic distance,
these two inclusions yield both matrix-group limit theorems.

The methods developed in this paper also provide a basis for studying the high-dimensional limits of $\UU(n)$. While bi-invariant Riemannian metrics on $\SO(n)$, $\SU(n)$, $\Sp(n)$, $\Spin(n)$, and $\OO(n)$ are unique up to scaling for $n\geq5$, this is not the case for $\UU(n)$. We classify all possible high-dimensional limits arising from sequences of arbitrary bi-invariant Riemannian metrics on $\UU(n)$. This classification will be presented in a separate paper.

The paper is organized as follows.
\Cref{sec:preliminaries} recalls the basic notions of metric
measure geometry and pyramids.
\Cref{sec:lower-inclusion} proves the Gaussian lower inclusion
for the chordal Frobenius distance,
while \Cref{sec:upper-inclusion} establishes the upper inclusion
for the intrinsic distance using the methods outlined above.
\Cref{sec:matrix-limits} combines these inclusions to prove
the intrinsic and chordal limits for the connected matrix groups,
and then treats the full orthogonal group.
\Cref{sec:spin-limits} proves the intrinsic limit for the spin groups.
Section~7 discusses possible applications to quantum
information science.
Finally, Appendices~\ref{app:algebraic-input} and
\ref{app:semigroup-domain} provide the algebraic and
analytic details used in the proofs, respectively.

\section{Preliminaries}\label{sec:preliminaries}

We recall the metric measure notions used below, with the conventions of
\cite{ShioyaMMG}.
Throughout, let $\N:=\{1,2,\ldots\}$.

An \emph{mm-space} is a complete separable metric space equipped with a Borel probability measure.
For an mm-space $X$, its metric and measure are denoted by $d_X$ and $\mu_X$, respectively.
Two mm-spaces $X$ and $Y$ are said to be \emph{mm-isomorphic} if there exists a measure preserving isometry $f : \supp\mu_X \to \supp\mu_Y$, where $\supp\mu$ is the support of a Borel measure $\mu$ and `measure preserving' means that the push-forward measure $f_*\mu_X$ coincides with $\mu_Y$.
Note that an mm-space $X$ is always mm-isomorphic to $(\supp\mu_X,d_X,\mu_X)$.  We assume
\[
X = \supp\mu_X
\]
unless otherwise stated.  When a probability measure $\nu$ is given on an
ambient metric space $(S,d_S)$, we use $(S,d_S,\nu)$ to denote the
mm-space $(\supp\nu,d_S,\nu)$.
We sometimes identify an mm-space with its mm-isomorphism class.

For probability measures on a fixed metric space $X$,
$\Rightarrow$ denotes weak convergence:
$\nu_j\Rightarrow\nu$ means that
$\int_X h\,\dd\nu_j\to\int_X h\,\dd\nu$ for every bounded continuous
real-valued function $h$.  Applied to random variables, this arrow
refers to weak convergence of their distributions.

For mm-spaces $X$ and $Y$, we say that $Y$ (\emph{Lipschitz}) \emph{dominates} $X$ and write $X\prec Y$ if there exists a $1$-Lipschitz measure preserving map from $Y$ to $X$.
This relation $\prec$ is called the \emph{Lipschitz order}.
The Lipschitz order induces a partial order relation between
mm-isomorphism classes of mm-spaces.

A \emph{parameter} of an mm-space $X$ is defined to be a Borel measurable map
$\varphi\colon[0,1)\to X$ with $\varphi_*\mathcal L^1=\mu_X$, where
$\mathcal L^1$ is the one-dimensional Lebesgue measure on $[0,1)$.
We define the \emph{box distance} $\Box(X,Y)$ between mm-spaces $X$ and $Y$ to be the infimum of all
$\varepsilon>0$ for which there are parameters $\varphi$ of $X$ and
$\psi$ of $Y$ and a Borel set $I_0\subset[0,1)$ such that
\[
 \mathcal L^1(I_0)\geq1-\varepsilon,\qquad
 \bigl|d_X(\varphi(s),\varphi(t))-
 d_Y(\psi(s),\psi(t))\bigr|\leq\varepsilon
 \quad(s,t\in I_0).
\]
There is another notion of distance called the \emph{observable distance} $d_{\mathrm{conc}}(X,Y)$ between mm-spaces $X$ and $Y$ introduced along the idea of concentration of measure due to L\'evy and Milman.  We omit to state its definition because we do not use it in this paper.  The topology induced by $d_{\mathrm{conc}}$ on the set of mm-isomorphism classes of mm-spaces, say $\cX$, is called the \emph{concentration topology}.

A subset $\mathcal P \subset \cX$ is called a \emph{pyramid} if
the following (1), (2) and (3) are satisfied.
\begin{enumerate}
 \item If $X\in\mathcal P$ and $Y\prec X$, then $Y\in\mathcal P$.
 \item For any $X,Y\in\mathcal P$, there is $Z\in\mathcal P$ such that $X\prec Z$ and $Y\prec Z$.
 \item $\mathcal P$ is nonempty and $\Box$-closed in $\cX$.
\end{enumerate}

$\cX$ itself is a pyramid.
It is known that $\Pyr(X)\coloneqq\{Y \in \cX\mid Y\prec X\}$
is a pyramid, which we call the \emph{pyramid associated with} $X$.
In particular, $\Pyr(*) = \{*\}$ is a pyramid, where $*$ denotes a one-point mm-space.

We say that a sequence of pyramids $\mathcal P_n$ \emph{converges weakly} to $\mathcal P$ if every $X\in\mathcal P$ admits
$X_n\in\mathcal P_n$ with $\Box(X_n,X)\to0$, while every box limit of
$X_j\in\mathcal P_{n_j}$ with $n_j\to\infty$ belongs to $\mathcal P$.

It is a theorem 
\cite[Theorems~6.22, 6.23, and~6.25; Lemma~7.14]{ShioyaMMG}
that there exists a metric $\rho$ on the set of pyramids, say $\Pi$,
compatible with weak convergence such that
\begin{enumerate}
\item $\iota : \cX \ni X \mapsto \Pyr(X) \in \Pi$ is a $1$-Lipschitz topological embedding map with respect to $d_{\mathrm{conc}}$ and $\rho$;
\item $\Pi$ is compact with respect to $\rho$;
\item the image $\iota(\cX)$ is dense in $\Pi$ with respect to $\rho$.
\end{enumerate}

For $n\geq 1$, let $\gamma^n$ be the \emph{$n$-dimensional standard Gaussian measure} on $\R^n$, i.e., its Lebesgue density is
\[
 (2\pi)^{-n/2}\exp(-\norm{x}_2^2/2),\qquad x\in\R^n,
\]
where $\|\cdot\|_2$ is the $\ell^2$-norm.
The \emph{$n$-dimensional standard Gaussian mm-space} is defined by
\[
 \Gamma^n:=(\R^n,\norm{\cdot}_2,\gamma^n).
\]
The \emph{infinite-dimensional Gaussian pyramid} is defined by
\[
 \Gamma^\infty\coloneqq\overline{\bigcup_{n\geq1}\Pyr(\Gamma^n)}^{\Box},
\]
where bar with $\Box$ means the closure with respect to the box distance.
For an mm-space $X$ and $a>0$, let $aX$ denote the mm-space $X$ with distance $ad_X$ and measure $\mu_X$.
For a pyramid $\Pyr$, define $a\Pyr:=\{aX\mid X\in\Pyr\}$.

For pyramids $\mathcal P_1,\mathcal P_2$ and $0<\alpha<1$, their \emph{weighted direct sum}
\[
\mathcal P_1^\alpha+\mathcal P_2^{1-\alpha}
\]
is defined to be the set of the mm-spaces $X$ for which there are $X_i\in\mathcal P_i$ and $1$-Lipschitz
maps $f_i\colon X_i\to X$, $i=1,2$, such that
\[
 \mu_X=\alpha(f_1)_*\mu_{X_1}+(1-\alpha)(f_2)_*\mu_{X_2}.
\]
This is introduced by Miyamoto \cite{miyamoto2026direct}.

For a metric space $(S,d_S)$, let $\nu,\nu'$ be Borel probability measures
on $S$.  The \emph{Prokhorov distance} $d_{\mathrm P}(\nu,\nu')$ between $\nu$ and $\nu'$ is defined to be the
infimum of all $\varepsilon>0$ such that
$\nu(A)\leq\nu'(A^\varepsilon)+\varepsilon$
for every nonempty Borel set $A\subset S$, where
$A^\varepsilon := \{x\in S \mid d_S(x,A)<\varepsilon\}$ and
$d_S(x,A) := \inf_{a\in A}d_S(x,a)$ is the distance from $x$ to $A$.
On a complete separable metric space, this distance metrizes weak
convergence of probability measures
\cite[Definition~2.12 and the following paragraph]{ozawa2015limit}.
Write $\operatorname{Prob}(S)$ for the set of Borel probability measures
on $S$.
For $N\geq1$ and $R>0$, equip $[-R,R]^N$ with the maximum metric $\|\cdot\|_\infty$ and set
\[
 \Meas(\mathcal P;N,R)\coloneqq
 \{\nu\in\operatorname{Prob}([-R,R]^N)\mid
 ([-R,R]^N,\norm{\cdot}_\infty,\nu)\in\mathcal P\},
\]
which is called the \emph{$(N,R)$-measurement} of $\mathcal P$.
This is compact in the Prokhorov metric $d_{\mathrm P}$.
For nonempty sets $A, B$ in a metric
space $(S,d_S)$, their \emph{Hausdorff distance} is
\[
 (d_S)_{\mathrm H}(A,B)
 :=\max\left\{\sup_{a\in A}\inf_{b\in B}d_S(a,b),
               \sup_{b\in B}\inf_{a\in A}d_S(a,b)\right\}.
\]
The measurement criterion \cite[Lemma~3.6]{ozawa2015limit} states that the
weak convergence of $\mathcal P_n$ to $\mathcal P$ is equivalent to the
following convergence: for every fixed $N\geq1$ and $R>0$,
\[
 (d_{\mathrm P})_{\mathrm H}\bigl(\Meas(\mathcal P_n;N,R),\Meas(\mathcal P;N,R)\bigr)\longrightarrow0
 \qquad(n\to\infty).
\]
\begin{lemma}\label{lem:measurement-inclusion}
Let $\mathcal P$ and $\mathcal P'$ be pyramids. Then
\begin{equation}\label{eq:measurement-inclusion}
 \mathcal P\subset\mathcal P'
 \quad\Longleftrightarrow\quad
 \Meas(\mathcal P;N,R)\subset\Meas(\mathcal P';N,R)
 \quad\text{for all $N\geq1$ and $R>0$}.
\end{equation}
\end{lemma}

\begin{proof}
The implication $\Rightarrow$ is obvious by the definition.

For the reverse implication $\Leftarrow$, take $X\in\mathcal P$.
By \cite[Lemma~6.17 and its proof]{ShioyaMMG},
there exist mm-spaces
\[
 X_j:=([-R_j,R_j]^{N_j},\|\cdot\|_\infty,\nu_j)\prec X
\]
such that $\Box(X_j,X)\to0$.
Since $X_j\in\mathcal P$, the assumed measurement
inclusion implies $X_j\in\mathcal P'$.
The box closedness of $\mathcal P'$ yields
$X\in\mathcal P'$, as required.
\end{proof}

We next fix the matrix models and Frobenius
metrics of the classical groups, starting with the
quaternionic conventions needed for $\Sp(n)$.

Write $\HH:=\C+\C\mathbf j$ for the quaternion algebra.
Every element has a unique expression $a+b\mathbf j$ with
$a,b\in\C$, where $\mathbf j^2=-1$ and
$\mathbf j z=\overline z\mathbf j$ for $z\in\C$.
Let $\mathbf i$ denote the standard imaginary unit of $\C$, and put
$\mathbf k:=\mathbf i\mathbf j$.
Addition is componentwise, and multiplication is given by
\[
 (a+b\mathbf j)(c+d\mathbf j)
 :=(ac-b\overline d)+(ad+b\overline c)\mathbf j
 \qquad(a,b,c,d\in\C).
\]
Quaternionic conjugation, real part, and absolute value are
given by
\[
 \overline{a+b\mathbf j}:=\overline a-b\mathbf j,\qquad
 \operatorname{Re}(a+b\mathbf j):=\operatorname{Re}a,\qquad
 \abs{a+b\mathbf j}^2:=\abs a^2+\abs b^2.
\]

For $\mathbb K\in\{\R,\C,\HH\}$, let $M_n(\mathbb K)$
be the space of $n\times n$ matrices over $\mathbb K$,
and let $I_n$ be the identity matrix.
Set $r_{\mathbb K}:=\dim_{\R}\mathbb K$, so that
$(r_{\R},r_{\C},r_{\HH})=(1,2,4)$.
For $A\in M_n(\mathbb K)$, let $A^*$ denote its
transpose or conjugate transpose, given by
$(A^*)_{ij}:=\overline{A_{ji}}$, and put
$\Tr_{\mathbb K}A:=\sum_{i=1}^n A_{ii}$.

The three classical matrix groups are
\begin{align*}
 G_{\R}(n):=\SO(n)
 &=\{U\in M_n(\R)\mid
     U^{\mathsf T}U=I_n,\ \det U=1\},\\
 G_{\C}(n):=\SU(n)
 &=\{U\in M_n(\C)\mid
     U^*U=I_n,\ \det U=1\},\\
 G_{\HH}(n):=\Sp(n)
 &=\{U\in M_n(\HH)\mid U^*U=I_n\}.
\end{align*}
The full orthogonal and unitary groups are
\[
 \OO(n):=\{U\in M_n(\R)\mid U^{\mathsf T}U=I_n\},
 \qquad
 \UU(n):=\{U\in M_n(\C)\mid U^*U=I_n\}.
\]
For each of these groups $G$, let $\mu_G$ denote its
normalized Haar probability measure.

The Lie algebras of the three classical groups
$G_{\mathbb K}(n)$ are
\[
 \mathfrak g_{\mathbb K}(n)
 :=\{A\in M_n(\mathbb K)\mid A^*=-A,\
 \Tr_{\C}A=0\text{ if }\mathbb K=\C\}.
\]
Thus they are $\mathfrak{so}(n)$, $\mathfrak{su}(n)$,
and $\mathfrak{sp}(n)$, respectively.

For $A,B\in M_n(\mathbb K)$, define the \emph{Frobenius inner product}
and \emph{Frobenius norm} by
\[
 \ip{A}{B}_{\mathrm F,\mathbb K}
 :=\operatorname{Re}\Tr_{\mathbb K}(A^*B),
 \qquad
 \norm{A}_{\mathrm F,\mathbb K}^2
 :=\ip{A}{A}_{\mathrm F,\mathbb K}.
\]
In particular,
\[
 \norm{A}_{\mathrm F,\mathbb K}^2
 =\sum_{i,j=1}^n\abs{A_{ij}}^2.
\]
For $U\in G_{\mathbb K}(n)$, identify
$T_UG_{\mathbb K}(n)$ with
$U\mathfrak g_{\mathbb K}(n)$ by left translation.
The restriction of the Frobenius inner product
defines the \emph{bi-invariant Riemannian metric}
\[
 (g_{\mathrm F,\mathbb K})_U(UA,UB)
 :=\ip{A}{B}_{\mathrm F,\mathbb K},
 \qquad A,B\in\mathfrak g_{\mathbb K}(n).
\]
For quaternionic matrices $A,B$, the identity
$\operatorname{Re}\Tr_{\HH}(AB)=\operatorname{Re}\Tr_{\HH}(BA)$ follows
by summing $\operatorname{Re}(ab)=\operatorname{Re}(ba)$ over the
entries.  Thus the Frobenius inner product is
invariant under $A\mapsto UAU^{-1}$ for $U\in G_{\mathbb K}(n)$ in all
three field cases.
Its left-invariant extension is therefore also right-invariant.
Let $d_{\mathrm F,\mathbb K}$ denote the corresponding
geodesic distance on $G_{\mathbb K}(n)$.
When regarded as an mm-space, $G_{\mathbb K}(n)$
is equipped with $d_{\mathrm F,\mathbb K}$
and $\mu_{G_{\mathbb K}(n)}$.

For $\mathbb K\in\{\R,\C,\HH\}$, define the
\emph{Frobenius chordal distance} by
\[
 d_{\mathrm{ch},\mathbb K}(U,V)
 :=\norm{U-V}_{\mathrm F,\mathbb K},
 \qquad U,V\in M_n(\mathbb K).
\]
This is the distance induced from the ambient matrix
space, not the geodesic distance of the group.
We define the \emph{chordal mm-space}
\[
 G_{\mathbb K}(n)_{\mathrm{ch}}
 :=(G_{\mathbb K}(n),d_{\mathrm{ch},\mathbb K},
 \mu_{G_{\mathbb K}(n)}).
\]
In particular, we write
\[
 \SO(n)_{\mathrm{ch}}=G_{\R}(n)_{\mathrm{ch}},\qquad
 \SU(n)_{\mathrm{ch}}=G_{\C}(n)_{\mathrm{ch}},\qquad
 \Sp(n)_{\mathrm{ch}}=G_{\HH}(n)_{\mathrm{ch}}.
\]
For the full orthogonal group, set
\[
 \OO(n)_{\mathrm{ch}}
 :=(\OO(n),d_{\mathrm{ch},\R},\mu_{\OO(n)}).
\]

For $n\geq2$, let $\mathrm{Cl}_n$ be the real Clifford
algebra of $\R^n$ with the relations
\[
 vw+wv=-2\langle v,w\rangle
 \qquad(v,w\in\R^n).
\]
The \emph{spin group} $\Spin(n)$ is the subgroup of
$\mathrm{Cl}_n$ consisting of products of an even
number of unit vectors:
\[
 \Spin(n)
 :=\{v_1\cdots v_{2k}\mid
 k\ge0,\ v_i\in S^{n-1}(1)\}.
\]
There is the standard two-fold covering
homomorphism $\pi_n:\Spin(n) \to \SO(n)$
whose kernel is $\{1,-1\}$
\cite[Theorem~6.3.5 and Section~6.4.3]{GoodmanWallach}.
Equip $\Spin(n)$ with the pullback Riemannian metric
$\widetilde g_{\mathrm F,n} :=\pi_n^*g_{\mathrm F,\R}$.
Let $\widetilde d_{\mathrm F,n}$ be its geodesic
distance and $\mu_{\Spin(n)}$ the normalized Haar
probability measure.
When regarded as an mm-space, $\Spin(n)$ means
$(\Spin(n),\widetilde d_{\mathrm F,n},
\mu_{\Spin(n)})$.

Every quaternionic matrix is uniquely $A+B\mathbf j$ with
$A,B\in M_n(\C)$.  Define
\begin{equation}\label{eq:quaternionic-complex-embedding}
 \iota_{\HH,n}(A+B\mathbf j)
 \coloneqq
 \begin{pmatrix}A&B\\-\overline B&\overline A\end{pmatrix}
 \in M_{2n}(\C).
\end{equation}
The map $\iota_{\HH,n}$ is a real algebra homomorphism.  Thus
$\iota_{\HH,n}(PQ)=\iota_{\HH,n}(P)\iota_{\HH,n}(Q)$ for
$P,Q\in M_n(\HH)$.  Direct multiplication also gives
\[
 \Tr_{\C}\iota_{\HH,n}(Q)=2\operatorname{Re}\Tr_{\HH}(Q),
 \qquad
 \operatorname{Re}\Tr_{\C}\!\left(\iota_{\HH,n}(P)^*
 \iota_{\HH,n}(Q)\right)
 =2\operatorname{Re}\Tr_{\HH}(P^*Q).
\]
This identity shows that the pullback of the complex
Frobenius inner product under $\iota_{\HH,n}$ is twice the quaternionic
Frobenius inner product.  Thus $\iota_{\HH,n}$ is not an isometry.

\section{The Gaussian lower inclusion}\label{sec:lower-inclusion}

For each $\mathbb K\in\{\R,\C,\HH\}$, we show that every weak
subsequential limit of the pyramids
$\Pyr\bigl(\sqrt{r_{\mathbb K}n/2}\,G_{\mathbb K}(n)_{\mathrm{ch}}\bigr)$
as $n\to\infty$ contains $\Gamma^\infty$.
We obtain a direct chordal Lipschitz estimate for radially truncated
first-column maps. By letting the truncation radius grow with $n$,
we obtain Gaussian limits of their Haar distributions.

Regard $\mathbb K^m$ as a real Euclidean space with
\[
 \ip{v}{w}_{\mathbb K,\R}\coloneqq\operatorname{Re}\sum_{j=1}^m\overline{v_j}w_j,
 \qquad \norm{v}_{\mathbb K,\R}^2\coloneqq\sum_{j=1}^m\abs{v_j}^2.
\]
For a natural number $m\geq1$, fix the real-linear isometry
\[
 \iota_{\mathbb K,m}^{\mathrm{vec}}\colon\R^{r_{\mathbb K}m}\longrightarrow\mathbb K^m
\]
as follows.
Set $b_1:=1$ for $\mathbb K=\R$,
$(b_1,b_2):=(1,\mathbf i)$ for $\mathbb K=\C$,
and $(b_1,b_2,b_3,b_4):=(1,\mathbf i,\mathbf j,\mathbf k)$
for $\mathbb K=\HH$.
For $x=(x_1,\ldots,x_{r_{\mathbb K}m})$, set
\[
 \bigl(\iota_{\mathbb K,m}^{\mathrm{vec}}(x)\bigr)_j
 :=\sum_{\ell=1}^{r_{\mathbb K}}
 x_{r_{\mathbb K}(j-1)+\ell}b_\ell
 \qquad(1\leq j\leq m).
\]
In particular, $\norm{\iota_{\mathbb K,m}^{\mathrm{vec}}(x)}_{\mathbb K,\R}=\norm x_2$.
The standard
Gaussian measure on $\mathbb K^m$ used below is
$(\iota_{\mathbb K,m}^{\mathrm{vec}})_*\gamma^{r_{\mathbb K}m}$.
For a natural number $m$ with $1\leq m\leq n$, define
\[
 Y_{n,m}^{\mathbb K}\colon G_{\mathbb K}(n)\longrightarrow\mathbb K^m,
 \qquad Y_{n,m}^{\mathbb K}(U)\coloneqq\sqrt{r_{\mathbb K}n}\,(U_{11},\ldots,U_{m1}).
\]

\begin{lemma}\label{lem:first-column-law}
For every $\mathbb K\in\{\R,\C,\HH\}$ and every natural number $m\geq1$,
as $n\geq\max\{2,m\}$ tends to infinity,
\[
 (Y_{n,m}^{\mathbb K})_*\mu_{G_{\mathbb K}(n)}
 \Rightarrow (\iota_{\mathbb K,m}^{\mathrm{vec}})_*
 \gamma^{r_{\mathbb K}m}.
\]
\end{lemma}

\begin{proof}
Let $p_n\colon G_{\mathbb K}(n)\to\mathbb K^n$ be given by
$p_n(U):=Ue_1$, where $e_1:=(1,0,\ldots,0)$.  For
$V,U\in G_{\mathbb K}(n)$, we have $p_n(VU)=Vp_n(U)$.
Left invariance of Haar measure implies that
$(p_n)_*\mu_{G_{\mathbb K}(n)}$ is invariant under the group action on the
unit sphere.  This action is transitive, and its unique invariant
probability measure is normalized spherical measure.

By the Maxwell--Boltzmann distribution law
\cite[Proposition~8.5.1]{ShioyaSphere}, for each fixed $k$, the first
$k$ coordinates of a uniformly distributed point on the sphere of radius
$\sqrt{d-1}$ in $\R^d$ converge in distribution to $\gamma^k$ as
$d\to\infty$.  The same holds for radius $\sqrt d$, since
$\sqrt{d/(d-1)}\to1$.
Applying this with $d=r_{\mathbb K}n$ and $k=r_{\mathbb K}m$,
and using the coordinate isometry $\iota_{\mathbb K,m}^{\mathrm{vec}}$,
proves the assertion.
\end{proof}

We next construct Lipschitz maps by radial truncation.
For $R>0$, let $\Phi_R\colon\mathbb K^m\to\mathbb K^m$ be given by
\[
 \Phi_R(y):=\begin{cases}
 y,&\norm y\leq R,\\
 Ry/\norm y,&\norm y>R,
 \end{cases}
\]
and define
\[
 F_{n,m,R}^{\mathbb K}
 :=\frac{\Phi_R\circ Y_{n,m}^{\mathbb K}}
 {\sqrt{1+R^2/(r_{\mathbb K}n)}}.
\]
We use the real Euclidean norm on $\mathbb K^m$.

\begin{lemma}\label{lem:clipped-column}
For $\mathbb K\in\{\R,\C,\HH\}$, $n\geq2$, $1\leq m\leq n$,
and $R>0$, the map $F_{n,m,R}^{\mathbb K}$ is $1$-Lipschitz from
$\sqrt{r_{\mathbb K}n/2}\,G_{\mathbb K}(n)_{\mathrm{ch}}$
to $(\mathbb K^m,\norm{\cdot}_{\mathbb K,\R})$.
\end{lemma}

\begin{proof}
Fix $U,V\in G_{\mathbb K}(n)$, put
$c:=R/\sqrt{r_{\mathbb K}n}$, $u:=Ue_1$, and $v:=Ve_1$,
and let $P\colon\mathbb K^n\to\mathbb K^m$ be the projection onto the
first $m$ coordinates.
Set
\[
 \alpha:=\max\{1,\norm{Pu}/c\},\qquad
 \beta:=\max\{1,\norm{Pv}/c\},\qquad
 x:=Pu/\alpha,\quad y:=Pv/\beta,
\]
and extend $x-y$ by zero to $h:=P^*(x-y)\in\mathbb K^n$.
Thus $x=\Phi_c(Pu)$, $y=\Phi_c(Pv)$, and
$\norm h=\norm{x-y}$.
The definitions give
\[
 2\operatorname{Re}h^*(u-v)-(\alpha+\beta)\norm h^2
 =(\alpha-\beta)(\norm x^2-\norm y^2)\geq0.
\]
Indeed, if $\alpha>\beta$, then $\alpha>1$ and
$\norm x=c\geq\norm y$; the other ordering is analogous.

To estimate $2\operatorname{Re}h^*(u-v)$ in terms of
$\norm{U-V}_{\mathrm F,\mathbb K}$, we express it as a Frobenius inner
product with $\Delta:=U-V$.  Set $M:=he_1^*-vh^*U$.
Unitarity gives $\Delta^*v=-U^*\Delta e_1$, and hence
\[
 \ip{M}{\Delta}_{\mathrm F,\mathbb K}
 =2\operatorname{Re}h^*(u-v).
\]
Since $\abs{h^*u}\leq\alpha c\norm h$ and
$\abs{h^*v}\leq\beta c\norm h$, we also have
\[
 \norm M_{\mathrm F,\mathbb K}^2
 =2\norm h^2-2\operatorname{Re}\bigl((h^*v)(h^*u)\bigr)
 \leq2(1+\alpha\beta c^2)\norm h^2.
\]
These calculations use the real part of the trace and apply equally
to quaternionic matrices. If $h\ne0$, the Cauchy--Schwarz inequality gives
\[
 \norm{x-y}^2
 \leq\frac{2(1+\alpha\beta c^2)}{(\alpha+\beta)^2}
       \norm{U-V}_{\mathrm F,\mathbb K}^2
 \leq\frac{1+c^2}{2}\norm{U-V}_{\mathrm F,\mathbb K}^2,
\]
since $\alpha+\beta\geq2$ and
$4\alpha\beta\leq(\alpha+\beta)^2$. The same bound holds when $h=0$.
Since $\Phi_R(Y_{n,m}^{\mathbb K}(U))=\sqrt{r_{\mathbb K}n}\,x$
and similarly for $V$, it follows that
\[
 \norm{F_{n,m,R}^{\mathbb K}(U)-F_{n,m,R}^{\mathbb K}(V)}
 \leq\sqrt{r_{\mathbb K}n/2}\,\norm{U-V}_{\mathrm F,\mathbb K}.
\]
This proves the assertion.
\end{proof}

Allowing the truncation radius to grow with $n$, we obtain the
Gaussian lower inclusion for the chordal distance.

\begin{theorem}\label{thm:lower-inclusion}
Fix $\mathbb K\in\{\R,\C,\HH\}$.
Every weak subsequential limit $\mathcal Q$ as $n\to\infty$
of the sequence
\[
 \Pyr\bigl(\sqrt{r_{\mathbb K}n/2}\,G_{\mathbb K}(n)_{\mathrm{ch}}\bigr)
\]
contains $\Gamma^\infty$.
\end{theorem}

\begin{proof}
Fix a subsequence $n_k\to\infty$ along which the pyramids
in the statement converge to $\mathcal Q$.
Fix $m\geq1$. For $n\geq\max\{2,m\}$, set
$R_n:=n^{1/4}$.
By \Cref{lem:first-column-law}, the laws of $Y_{n,m}^{\mathbb K}$
converge and are therefore tight. Since $R_n\to\infty$,
\[
 \mu_{G_{\mathbb K}(n)}
 \bigl(\norm{Y_{n,m}^{\mathbb K}}>R_n\bigr)\longrightarrow0.
\]
Thus radial truncation changes $Y_{n,m}^{\mathbb K}$ only on a set
whose measure tends to zero. Moreover,
$\sqrt{1+R_n^2/(r_{\mathbb K}n)}\to1$, so
\[
 \nu_n:=(F_{n,m,R_n}^{\mathbb K})_*\mu_{G_{\mathbb K}(n)}
 \Rightarrow
 (\iota_{\mathbb K,m}^{\mathrm{vec}})_*\gamma^{r_{\mathbb K}m}.
\]
By \cite[Proposition~4.12]{ShioyaMMG}, this weak convergence on the
fixed Euclidean space implies box convergence of
$(\mathbb K^m,\norm{\cdot}_{\mathbb K,\R},\nu_n)$
to $\Gamma^{r_{\mathbb K}m}$.
By \Cref{lem:clipped-column}, these mm-spaces belong to the
corresponding group pyramids. Their box limit along $n_k$
therefore belongs to $\mathcal Q$.
For each integer $d\geq1$, choose $m$ with $d\leq r_{\mathbb K}m$.
The projection onto the first $d$ coordinates is $1$-Lipschitz and
pushes $\gamma^{r_{\mathbb K}m}$ forward to $\gamma^d$.
Thus $\Gamma^d\prec\Gamma^{r_{\mathbb K}m}$, so downward closedness gives
$\Pyr(\Gamma^d)\subset\mathcal Q$ for every $d\geq1$.
Taking the box closure of their union gives $\Gamma^\infty\subset\mathcal Q$.
\end{proof}

\section{The Gaussian upper inclusion}\label{sec:upper-inclusion}

Fix $\mathbb K\in\{\R,\C,\HH\}$.
We prove that every weak subsequential limit $\mathcal Q$
of the pyramids associated with
$\sqrt{r_{\mathbb K}n/2}\,G_{\mathbb K}(n)$ satisfies
\[
 \mathcal Q\subset\Gamma^\infty.
\]

By \Cref{lem:measurement-inclusion}, it suffices, for each $N\geq1$
and $R>0$, to approximate every $\nu\in\Meas(\mathcal Q;N,R)$ weakly
by the laws of $1$-Lipschitz maps from finite-dimensional standard
Gaussian spaces into $([-R,R]^N,\norm{\cdot}_\infty)$.
The main difficulty is that fixed-degree Haar--Gaussian comparison
alone does not control arbitrary Lipschitz measurements.

The proof proceeds in three steps.
First, \Cref{thm:moment-transfer,prop:fixed-degree-calculus}
compare matrix coefficients of fixed physical degree
with Gaussian chaoses.
Second, \Cref{thm:fock-reconstruction,lem:ordinary-product-recovery,thm:heat-packet-compactness}
assemble their limits in a common Fock space and
establish joint convergence for bounded heat-regularized
observables.
Finally, \Cref{thm:gradient-transfer,thm:gaussian-absorption}
transfer gradient bounds through semigroup variances
and realize the limiting laws as Gaussian measurements.
The proof of \Cref{thm:upper-inclusion} then removes
the heat regularization.

\subsection{Finite-degree Haar--Gaussian transfer}\label{sec:finite-degree-transfer}

For each $n$, let
\[
 V_{\R,n}:=\R^n,\qquad V_{\C,n}:=\C^n,\qquad V_{\HH,n}:=\C^{2n}.
\]
The groups $\SO(n)$ and $\SU(n)$ act on $V_{\R,n}$ and $V_{\C,n}$,
respectively, by matrix multiplication.  An element $U\in\Sp(n)$ acts on
$V_{\HH,n}$ by $v\mapsto\iota_{\HH,n}(U)v$, where $\iota_{\HH,n}$ is
the embedding defined in \eqref{eq:quaternionic-complex-embedding}.
For the real group, put
\[
 V_{\R,n}^{\C}\coloneqq V_{\R,n}\otimes_{\R}\C.
\]
A \emph{finite-dimensional complex representation of $G_{\mathbb K}(n)$} is a
continuous homomorphism $\pi\colon G_{\mathbb K}(n)\to \UU(H_\pi)$ for a
finite-dimensional complex Hilbert space $H_\pi$, where $\UU(H_\pi)$ is
the group of unitary linear operators on $H_\pi$.  The complex inner
product is linear in the first argument.  A nonzero representation is said to be
\emph{irreducible} if its only closed invariant complex subspaces are $\{0\}$ and
$H_\pi$.  
We say that a representation $\pi$ of $G_{\mathbb K}(n)$ \emph{occurs in} a representation
$\rho\colon G_{\mathbb K}(n)\to\UU(H)$
if there exists an injective complex-linear map
$T\colon H_\pi\to H$ such that
$T\pi(g)=\rho(g)T$ for every
$g\in G_{\mathbb K}(n)$.
For a representation $\pi$ of $G_{\mathbb K}(n)$, define its
\emph{matrix-coefficient space} by
\[
 \mathcal C_\pi
 :=\operatorname{span}_{\C}\bigl\{
 U\mapsto\ip{\pi(U)v}{w}_{H_\pi}\mid v,w\in H_\pi\bigr\}
 \subset L^2(G_{\mathbb K}(n),\mu_{G_{\mathbb K}(n)};\C).
\]

For an irreducible representation $\pi$ of $G_{\mathbb K}(n)$, we define the \emph{physical degree}
$\deg_{\mathbb K,n}(\pi)$ to be the number of standard or
conjugate-standard tensor factors needed to obtain $\pi$.
More precisely, it is the least integer $q\geq0$ for
which $\pi$ occurs in $(V_{\R,n}^{\C})^{\otimes_{\C}q}$ when
$\mathbb K=\R$, and in $V_{\HH,n}^{\otimes_{\C}q}$ when
$\mathbb K=\HH$.  For $\mathbb K=\C$, it is the least $a+b$ for which
$\pi$ occurs in
$V_{\C,n}^{\otimes_{\C}a}\otimes_{\C}
 \overline V_{\C,n}^{\otimes_{\C}b}$.
On each conjugate factor $\overline V_{\C,n}$, a matrix $U\in\SU(n)$ acts
by its entrywise complex conjugate $\overline U$ in the conjugate basis.
The physical degree is finite for every irreducible $\pi$:
the defining representations are faithful, and those of
$\SO(n)$ and $\Sp(n)$ are isomorphic to their complex
conjugates \cite[Chapter~III, Theorem~(4.4)]{BrockerTomDieck}.
 
We use the following maximal torus $T$ in each group.
In $\SO(n)$, its elements act by rotations through angles
$\theta_1,\ldots,\theta_m$ in the successive coordinate planes, where
$m=\lfloor n/2\rfloor$, and fix the last coordinate if $n$ is odd.
In the complex matrix model of $\SU(n)$ and the quaternionic matrix model
of $\Sp(n)$, take the diagonal matrices
$\operatorname{diag}(e^{i\theta_1},\ldots,e^{i\theta_n})$.
For $\SU(n)$ the phases satisfy $\prod_{j=1}^n e^{i\theta_j}=1$.
A character of $T$ is a continuous homomorphism $T\to\UU(1)$.
In each case the $j$th coordinate character is $\varepsilon_j(t)=e^{i\theta_j}$
for the element $t\in T$ with the angles specified above.
A \emph{weight} of a representation $\pi$ of $G_{\mathbb K}(n)$ is a character
$\chi$ for which some nonzero
$v\in H_\pi$ satisfies $\pi(t)v=\chi(t)v$
for every $t\in T$.
We write the character group additively, so addition of weights
corresponds to multiplication of characters.

The torus $T$ acts on the complexified Lie algebra of $G_{\mathbb K}(n)$
by conjugation, $X\mapsto tXt^{-1}$ for $t\in T$.  The nonzero weights
of this action are called \emph{roots}.  The roots occur in pairs
$\alpha,-\alpha$.  In terms of the coordinate characters $\varepsilon_i$
defined above, we choose the following positive roots:
\[
\begin{array}{lll}
 \text{Group} & \text{Type} & \text{Positive roots}\\[2pt]
 \SU(n) & A_{n-1}
 & \varepsilon_i-\varepsilon_j\quad(1\leq i<j\leq n)\\
 \SO(2m+1) & B_m
 & \varepsilon_i\pm\varepsilon_j\quad(1\leq i<j\leq m),\quad
   \varepsilon_i\quad(1\leq i\leq m)\\
 \Sp(n) & C_n
 & \varepsilon_i\pm\varepsilon_j\quad(1\leq i<j\leq n),\quad
   2\varepsilon_i\quad(1\leq i\leq n)\\
 \SO(2m),\ m\geq2 & D_m
 & \varepsilon_i\pm\varepsilon_j\quad(1\leq i<j\leq m).
\end{array}
\]
For $\SO(2)$, conjugation is trivial, so there are no roots.
For $\SU(n)$, weights are classes in
$\mathbb Z^n/\mathbb Z(1,\ldots,1)$.
Among the weights of an irreducible representation, the highest weight
$\Lambda$ is characterized by the following property for the chosen
positive roots: for every weight $\nu$, the difference $\Lambda-\nu$ is
a nonnegative integral combination of positive roots.  A nonzero vector
of weight $\Lambda$ is a \emph{highest-weight vector}.
For $\SU(n)$ and $\Sp(n)$, the relevant fundamental weights are
$\omega_r:=\varepsilon_1+\cdots+\varepsilon_r$
for $1\leq r<n$ in the unitary case and $1\leq r\leq n$ in the
symplectic case \cite[Proposition~2.1.3, Sections~2.4.3 and~3.1.3,
Corollary~3.2.3, and Definition~3.2.4]{GoodmanWallach}.
In orthogonal and symplectic coordinates $(\lambda_1,\ldots,\lambda_d)$
denotes $\sum_{i=1}^d\lambda_i\varepsilon_i$.
For a natural number $m$ and an irreducible representation $\pi$ of
$\SO(2m+1)$, write its highest weight in the standard orthogonal coordinates as
$\lambda_1\geq\cdots\geq\lambda_m\geq0$, with integer coordinates.
For a natural number $m\geq2$ and an irreducible representation $\pi$ of
$\SO(2m)$, write its highest weight in the standard orthogonal coordinates as
$\lambda_1\geq\cdots\geq\lambda_{m-1}\geq\abs{\lambda_m}$, again with integer coordinates.  For
$\SU(n)$, write $\Lambda:=\sum_{r=1}^{n-1}m_r\omega_r$, where
$m_r\geq0$ is an integer, and for $\Sp(n)$ write
$\lambda_1\geq\cdots\geq\lambda_n\geq0$, with integer coordinates.  Then
\begin{equation}\label{eq:physical-degree}
 \begin{aligned}
 \deg_{\R,2m+1}(\pi)&=\sum_{i=1}^m\lambda_i,&
 \deg_{\R,2m}(\pi)&=\sum_{i=1}^{m-1}\lambda_i+\abs{\lambda_m},\\
 \deg_{\C,n}(\pi)&=\sum_{r=1}^{n-1}m_r\min\{r,n-r\},&
 \deg_{\HH,n}(\pi)&=\sum_{i=1}^n\lambda_i.
 \end{aligned}
\end{equation}
For $\SO(2)$, a character of weight $k$ has degree $\abs k$.
These formulas are proved in Appendix~\ref{app:physical-degree}.

Set $g_{\mathbb K,n}\coloneqq (r_{\mathbb K}n/2)g_{\mathrm{F},\mathbb K}$.  Take real local coordinates
$x=(x^1,\ldots,x^d)$ on $G_{\mathbb K}(n)$, where
$d:=\dim G_{\mathbb K}(n)$, and write
$g_{ab}\coloneqq g_{\mathbb K,n}(\partial_{x^a},\partial_{x^b})$,
$(g^{ab})\coloneqq(g_{ab})^{-1}$, and $|g|\coloneqq\det(g_{ab})$.  Define
the \emph{Laplace--Beltrami operator $\Delta_{g_{\mathbb K,n}}$} by
\[
 \Delta_{g_{\mathbb K,n}}f\coloneqq
 \frac{1}{\sqrt{|g|}}\sum_{a,b=1}^d
 \frac{\partial}{\partial x^a}\left(\sqrt{|g|}g^{ab}
 \frac{\partial f}{\partial x^b}\right),
 \qquad f\in C^\infty(G_{\mathbb K}(n);\R).
\]
This operator is nonpositive by integration by parts.
We extend it complex-linearly to $C^\infty(G_{\mathbb K}(n);\C)$.
For smooth complex-valued $f,h$, Green's identity is
\[
 \langle-\Delta_{g_{\mathbb K,n}}f,h\rangle_{L^2}
 =\int_{G_{\mathbb K}(n)}\sum_{a,b=1}^d
 g^{ab}\frac{\partial f}{\partial x^a}
 \overline{\frac{\partial h}{\partial x^b}}\,\dd\mu_{G_{\mathbb K}(n)},
\]
where the integrand is evaluated in any real chart and is globally defined.
Thus $-\Delta_{g_{\mathbb K,n}}$ is symmetric on smooth real-valued
functions and on smooth complex-valued functions.  Taking $h=f$ gives
$\langle-\Delta f,f\rangle_{L^2}\geq0$.
Since $G_{\mathbb K}(n)$ is compact, the
Laplace--Beltrami operator on smooth real-valued
functions is essentially self-adjoint
\cite[Corollary~3.2.2]{bakry-gentil-ledoux2014}.
Let $A_{\mathbb K,n}$ be the nonnegative
self-adjoint closure of
$-\Delta_{g_{\mathbb K,n}}$ on real $L^2$.
We use the same notation for its complexification
on complex $L^2$, which coincides with the
closure of $-\Delta_{g_{\mathbb K,n}}$ on smooth
complex-valued functions.

For an irreducible representation $\pi$ of
$G_{\mathbb K}(n)$, denote by
$\alpha_{\mathbb K,n}(\pi)$ the eigenvalue
of $A_{\mathbb K,n}$ on the matrix-coefficient
space of $\pi$; see
\Cref{prop:peter-weyl-casimir-bridge}.

For a nonnegative integer $q$, a \emph{partition of $q$} is a finite
sequence $\lambda=(\lambda_1,\ldots,\lambda_s)$ of nonnegative integers
satisfying
$\lambda_1\geq\cdots\geq\lambda_s\geq0$ and
$\sum_{i=1}^s\lambda_i=q$.
Two such sequences are identified if they differ only by zeros appended
at the end. We write $\lambda\vdash q$ to mean that $\lambda$ is a
partition of $q$. The unique partition of $0$ is the empty sequence.

\begin{proposition}\label{prop:casimir-degree}
For an irreducible representation $\pi$ of $G_{\mathbb K}(n)$, set
$q:=\deg_{\mathbb K,n}(\pi)$.  Then
\[
 \alpha_{\mathbb K,n}(\pi)\geq\frac q2.
\]
If $n>2q$, then
\begin{equation}\label{eq:casimir-fixed-degree}
 \abs{\alpha_{\mathbb K,n}(\pi)-q}\leq\frac{3q^2}{n}.
\end{equation}
In particular, for every $L\geq0$, $\alpha_{\mathbb K,n}(\pi)\leq L$ implies $q\leq2L$.
\end{proposition}

\begin{proof}
For $\mathbb K=\R$ and $n=2m$ with $m\geq2$, put
$\ell_i:=\lambda_i$ for $i<m$ and
$\ell_m:=\abs{\lambda_m}$.  For $\SO(2)$, take $\ell_1:=|k|$ for
the character of weight $k$, whose eigenvalue is $k^2/2$ by \Cref{app:casimir}.
For $\mathbb K=\R$ and $n=2m+1$, or for
$\mathbb K=\HH$, put $\ell_i:=\lambda_i$.
Let $\ell:=(\ell_1,\ldots,\ell_s)$ be the
partition defined by these integers, where
$s:=m$ in the orthogonal case and $s:=n$
in the symplectic case.
The Casimir formulas in \Cref{app:casimir} are written using the row
lengths of the highest-weight partition.  
For each integer $j\geq1$, define
\[
 b_j:=\#\{i\in\{1,\ldots,s\}\mid\ell_i\geq j\}.
\]
Thus $b_j$ is the number of rows of the Young
diagram of $\ell$ having length at least $j$, and
$b_j=0$ for $j>\ell_1$. Hence $\sum_{j\geq1} b_j=q$.
The
row--column identities
\[
 \sum_{i=1}^{s}\ell_i^2=\sum_{j\geq1}(2j-1)b_j,
 \qquad
 2\sum_{i=1}^{s} i\ell_i=\sum_{j\geq1}b_j^2+q
\]
give the equivalent column forms
\[
 n\alpha_{\R,n}=\sum_{j\geq1}b_j(n+2j-2-b_j),\qquad
 2n\alpha_{\HH,n}=\sum_{j\geq1}b_j(2n+2j-b_j).
\]
Thus the formulas used here are the same Casimir eigenvalues, expressed in
the notation suited to the lower bound.
Since $b_j\leq n/2$ in the real case and $b_j\leq n$ in the
quaternionic case, the factors in parentheses are at least $n/2$ and
$n$, respectively.  This proves the lower bounds.
For the comparison with the physical degree, the same identities and
the bounds $\sum_{i=1}^{s}\ell_i^2\leq q^2$ and $\sum_{j\geq1}b_j^2\leq q^2$ give
the following differences:
\[
 \alpha_{\R,n}-q
 =\frac{\sum_{i=1}^{s}\ell_i^2-\sum_{j\geq1}b_j^2-q}{n},\qquad
 \alpha_{\HH,n}-q
 =\frac{\sum_{i=1}^{s}\ell_i^2-\sum_{j\geq1}b_j^2+q}{2n}.
\]
For $q\geq1$, the absolute values are at most $3q^2/n$.
For $q=0$, both sides of \Cref{eq:casimir-fixed-degree} vanish.

For $\SU(n)$, set $s_r:=\min\{r,n-r\}$, so that
$q=\sum_{r=1}^{n-1}m_rs_r$.  We identify the weight class of
$a=(a_1,\ldots,a_n)\in\mathbb Z^n$ with its orthogonal projection
$a-\frac{1}{n}\bigl(\sum_{i=1}^n a_i\bigr)(1,\ldots,1)$
onto the hyperplane of coordinate sum zero in $\R^n$ and use the
Euclidean norm on this hyperplane.  The type-$A$ fundamental-weight pairings in
\Cref{app:casimir} give
$\norm{\omega_r}^2=r(n-r)/n\leq s_r$.  Thus
\[
 \norm\Lambda\leq\sum_{r=1}^{n-1} m_r\sqrt{s_r}\leq q,\qquad
 \sum_{r=1}^{n-1} m_rs_r^2\leq q^2.
\]
The Casimir formula can be written as
\[
 \alpha_{\C,n}
 =q+\frac{\norm\Lambda^2-\sum_{r=1}^{n-1} m_rs_r^2}{n}.
\]
Its difference from $q$ has absolute value at most $2q^2/n$.
For the lower bound, use $s_r=\min\{r,n-r\}\leq n/2$ to obtain
\[
 \alpha_{\C,n}
 =\frac{\norm{\Lambda}^2}{n}
  +\sum_{r=1}^{n-1}m_rs_r\left(1-\frac{s_r}{n}\right)
 \geq\frac12\sum_{r=1}^{n-1}m_rs_r=\frac q2.
\]
Finally, the degree bound for an eigenvalue at most $L$ follows from
$\alpha_{\mathbb K,n}(\pi)\geq q/2$.
This completes the proof.
\end{proof}

The metric $g_{\mathbb K,n}=(r_{\mathbb K}/2)(n g_{\mathrm{F},\mathbb K})$
rescales lengths by $\sqrt{r_{\mathbb K}/2}$ relative to
$n g_{\mathrm{F},\mathbb K}$.  Positive Laplacian eigenvalues therefore
scale by $2/r_{\mathbb K}$ when passing to $g_{\mathbb K,n}$.
For each fixed physical degree $q$, \Cref{eq:casimir-fixed-degree}
shows that $\alpha_{\mathbb K,n}(\pi)$ converges uniformly to $q$
over all irreducible representations $\pi$ of $G_{\mathbb K}(n)$
of physical degree $q$ as $n\to\infty$.
For the metric $n g_{\mathrm{F},\mathbb K}$, the corresponding eigenvalues
converge uniformly to $(r_{\mathbb K}/2)q$.
For $g_{\mathbb K,n}$, the heat semigroup acts on the matrix-coefficient
space of $\pi$ by multiplication by $e^{-t\alpha_{\mathbb K,n}(\pi)}$.
For fixed $t\geq0$ and $q$, this multiplier tends to $e^{-tq}$ as
$n\to\infty$, uniformly over $\pi$ of physical degree $q$.

Let $\widehat{G_{\mathbb K}(n)}$ denote the set of equivalence classes of
irreducible unitary representations.
For $\pi\in\widehat{G_{\mathbb K}(n)}$, the space $\mathcal C_\pi$
is finite-dimensional, of dimension at most $(\dim H_\pi)^2$,
and hence is closed.  By Schur's orthogonality relations \cite[Corollary~4.10, pp.~241--243, and Theorem~4.20,
pp.~245--246]{Knapp}, these spaces are mutually orthogonal in
$L^2(G_{\mathbb K}(n),\mu_{G_{\mathbb K}(n)};\C)$.
For mutually orthogonal Hilbert subspaces of a fixed ambient Hilbert space,
a hat over their direct sum denotes the closure there of their algebraic
direct sum; equivalently, it is their $\ell^2$ Hilbert sum under the summation
map.  We identify $L^2(G_{\mathbb K}(n),\mu_{G_{\mathbb K}(n)};\R)$ with its
closed real subspace of this complex Hilbert space.
Write $Jf:=\overline f$.  For a complex Hilbert space $H$, write
$\overline H$ for its conjugate Hilbert space.
For a finite-dimensional unitary representation
$\pi\colon G_{\mathbb K}(n)\to\UU(H_\pi)$,
define its \emph{conjugate representation}
$\overline\pi\colon G_{\mathbb K}(n)\to
\UU(\overline{H_\pi})$ by
\[
 \overline\pi(g)\overline v
 :=\overline{\pi(g)v}.
\]
Conjugating an equivariant injection preserves occurrence and
irreducibility.  Conjugating the matrix coefficient gives
\[
 J\ip{\pi(\cdot)v}{w}_{H_\pi}
 =\ip{\overline\pi(\cdot)\overline v}{\overline w}_{\overline{H_\pi}};
 \qquad J\mathcal C_\pi=\mathcal C_{\overline\pi}.
\]
The physical degree is invariant under conjugation.
To see this in the quaternionic case, define
\[
 j\colon\C^n\oplus\C^n\longrightarrow\C^n\oplus\C^n,
 \qquad j(z,w):=(\overline w,-\overline z).
\]
This map is antilinear and satisfies $j^2=-\mathrm{id}$.
By \Cref{eq:quaternionic-complex-embedding},
\[
 j\bigl(\iota_{\HH,n}(U)v\bigr)
 =\iota_{\HH,n}(U)jv
 \qquad
 (U\in G_{\HH}(n),\ v\in\C^{2n}).
\]
Thus $\overline v\mapsto jv$ is a complex-linear intertwiner from the
conjugate of the quaternionic defining representation to the defining
representation.  For the orthogonal group, put $V=\C^n$.  The
intertwiner $\overline V\to V$ sends the element of $\overline V$
represented by $v=(z_1,\ldots,z_n)$ to
$(\overline{z_1},\ldots,\overline{z_n})$.
For $\mathbb K=\C$, take $V=V_{\C,n}$ with its defining $\SU(n)$ action.
Conjugation sends an occurrence in
$V^{\otimes a}\otimes\overline V^{\otimes b}$ to one in
$\overline V^{\otimes a}\otimes V^{\otimes b}$; permuting the factors,
and then conjugating once more, gives equality of the two least values of
$a+b$.  Hence
\(\deg_{\mathbb K,n}(\overline\pi)=\deg_{\mathbb K,n}(\pi)\).  For each
integer $q\geq0$, put
\[
 \mathcal C_{n,q}^{\mathbb K}
 :=\widehat{\bigoplus}_{\deg_{\mathbb K,n}(\pi)=q}\mathcal C_\pi.
\]
This is a closed $J$-invariant complex subspace.  Define
\begin{equation}\label{eq:real-physical-sector}
 \mathscr R_{n,q}^{\mathbb K}
 :=L^2(G_{\mathbb K}(n),\mu_{G_{\mathbb K}(n)};\R)
 \cap\mathcal C_{n,q}^{\mathbb K}.
\end{equation}
It is the closed real subspace fixed by $J$ in
\(\mathcal C_{n,q}^{\mathbb K}\).  Thus it has a unique orthogonal
projection, denoted by
\[
 \operatorname{pr}_{n,q}^{\mathrm{phys},\mathbb K}\colon
 L^2(G_{\mathbb K}(n),\mu_{G_{\mathbb K}(n)};\R)
 \longrightarrow\mathscr R_{n,q}^{\mathbb K}.
\]
The spaces $\mathscr R_{n,q}^{\mathbb K}$ are pairwise orthogonal, so for
$D\geq0$ their finite sum has orthogonal projection
\[
 \operatorname{pr}_{n,\leq D}^{\mathrm{phys},\mathbb K}
 :=\sum_{q=0}^D\operatorname{pr}_{n,q}^{\mathrm{phys},\mathbb K}.
\]
We refer to
$\operatorname{pr}_{n,q}^{\mathrm{phys},\mathbb K}$
and
$\operatorname{pr}_{n,\leq D}^{\mathrm{phys},\mathbb K}$
as the \emph{physical-degree projections}.
We say that a real-valued function has \emph{physical degree at most $D$} if it
belongs to
the range of $\operatorname{pr}_{n,\leq D}^{\mathrm{phys},\mathbb K}$.
For fixed $p$, the defining tensor products of degree at most $p$ contain
only finitely many irreducible summands, each finite-dimensional.
Every function of physical degree at most $p$ is therefore a finite
linear combination of their matrix coefficients.  The product of a
coefficient of $\pi$ and one of $\rho$ is a coefficient of
$\pi\otimes\rho$.  Hence multiplying functions of physical degrees at
most $p$ and $q$ gives a function of physical degree at most $p+q$.
For $t\geq0$, set
$P_{\mathbb K,n,t}:=e^{-tA_{\mathbb K,n}}$.

\begin{proposition}\label{prop:peter-weyl-casimir-bridge}
The following orthogonal decompositions hold:
\begin{align}\label{eq:complex-peter-weyl-sum}
 L^2(G_{\mathbb K}(n),\mu_{G_{\mathbb K}(n)};\C)
 &=\widehat{\bigoplus}_{\pi\in\widehat{G_{\mathbb K}(n)}}\mathcal C_\pi,\\
 L^2(G_{\mathbb K}(n),\mu_{G_{\mathbb K}(n)};\R)
 &=\widehat{\bigoplus}_{q\geq0}\mathscr R_{n,q}^{\mathbb K}.
 \label{eq:real-peter-weyl-sum}
\end{align}
The operator $A_{\mathbb K,n}$ acts on $\mathcal C_\pi$ by
$\alpha_{\mathbb K,n}(\pi)$.  
For all $q,D\in\mathbb Z_{\geq0}$ and $t\geq0$, the physical-degree projections
$\operatorname{pr}_{n,q}^{\mathrm{phys},\mathbb K}$
and
$\operatorname{pr}_{n,\leq D}^{\mathrm{phys},\mathbb K}$
map $\operatorname{Dom}(A_{\mathbb K,n})$
into itself and commute with $A_{\mathbb K,n}$
on this domain and with $P_{\mathbb K,n,t}$ on $L^2$.
For a real-valued function $f=\sum_{\pi\in\widehat{G_{\mathbb K}(n)}} f_\pi \in L^2(G_{\mathbb K}(n),\mu_{G_{\mathbb K}(n)};\C)$ decomposed according to
\Cref{eq:complex-peter-weyl-sum}, we have
\begin{align}
 \norm{P_{\mathbb K,n,t}f}_2^2
 &=\sum_{\pi\in\widehat{G_{\mathbb K}(n)}} e^{-2t\alpha_{\mathbb K,n}(\pi)}\norm{f_\pi}_2^2,
 \label{eq:full-heat-spectral-sum}\\
 \norm{\operatorname{pr}_{n,q}^{\mathrm{phys},\mathbb K}
 P_{\mathbb K,n,t}f-e^{-tq}
 \operatorname{pr}_{n,q}^{\mathrm{phys},\mathbb K}f}_2^2
 &=\sum_{\deg_{\mathbb K,n}(\pi)=q}
 \abs{e^{-t\alpha_{\mathbb K,n}(\pi)}-e^{-tq}}^2
 \norm{f_\pi}_2^2,
 \label{eq:fixed-degree-heat-spectral-sum}\\
 \norm{(I-\operatorname{pr}_{n,\leq D}^{\mathrm{phys},\mathbb K})
 P_{\mathbb K,n,t/2}f}_2^2
 &=\sum_{\deg_{\mathbb K,n}(\pi)>D}
 e^{-t\alpha_{\mathbb K,n}(\pi)}\norm{f_\pi}_2^2.
 \label{eq:heat-tail-spectral-sum}
\end{align}
\end{proposition}

\begin{proof}
The complex Hilbert sum and its completeness are the Peter--Weyl theorem
\cite[Corollary~4.10, pp.~241--243, and Theorem~4.20,
pp.~245--246]{Knapp}.  The preceding conjugation discussion identifies the
degree-$q$ subspace fixed by $J$ with \Cref{eq:real-physical-sector}.  Let $Q_q$
be the complex orthogonal projection onto $\mathcal C_{n,q}^{\mathbb K}$.
Since $J$ is isometric and preserves this subspace, $Q_qJ=JQ_q$.
Consequently, if $f=Jf$, then $Q_qf\in\mathscr R_{n,q}^{\mathbb K}$; the
orthogonal norm identity for the complex Peter--Weyl sum gives
$f=\sum_{q\geq0}Q_qf$ in the real Hilbert space.  This proves
\eqref{eq:real-peter-weyl-sum}.  On real-valued functions, $Q_q$ agrees
with $\operatorname{pr}_{n,q}^{\mathrm{phys},\mathbb K}$.  In terms of the
components $f_\pi$ in \eqref{eq:complex-peter-weyl-sum}, we therefore have,
for every $D\in\mathbb Z_{\geq0}$,
\[
 \operatorname{pr}_{n,\leq D}^{\mathrm{phys},\mathbb K}f
 =\sum_{q=0}^D Q_qf
 =\sum_{\substack{\pi\in\widehat{G_{\mathbb K}(n)}\\
                   \deg_{\mathbb K,n}(\pi)\leq D}} f_\pi.
\]

For a bi-invariant metric, the positive Laplacian is the
quadratic Casimir; on the coefficient space of an irreducible representation
it acts by the scalar prescribed by the Casimir eigenvalue
\cite[Lemma~3.3.8, pp.~166--169]{GoodmanWallach}.  Orthogonal spectral calculus gives the stated
commutation relations and the identities
\eqref{eq:full-heat-spectral-sum},
\eqref{eq:fixed-degree-heat-spectral-sum}, and
\eqref{eq:heat-tail-spectral-sum}.  Notice that the
scalar may vary among irreducible coefficient spaces within one physical
degree.  This completes the proof.
\end{proof}

We use the following real Hilbert spaces of matrices.  Symmetric tensors
over these spaces will parametrize polynomial functions on $G_{\mathbb K}(n)$.
The notation
$M_n(\C)_{\R}$ or $M_n(\HH)_{\R}$ means that scalars are restricted to
$\R$.  For each field, $W_{\mathbb K,n}$ is the real vector space and
$N_{\mathbb K,n}$ is the dimension parameter specified in the following
table.  The last column gives the restrictions on $n,q$ under which the
harmonic restriction map introduced below is an isomorphism.
\begin{equation}\label{eq:coefficient-spaces}
\begin{array}{c|c|c|c}
 \mathbb K&W_{\mathbb K,n}&N_{\mathbb K,n}&\text{stable range}\\ \hline
 \R&M_n(\R)&n&2q<n\\
 \C&M_n(\C)_{\R}&n&2q<n\\
 \HH&M_n(\HH)_{\R}&2n&q\leq n.
\end{array}
\end{equation}
For $A,B\in W_{\mathbb K,n}$, the real inner products are
$\Tr_{\R}(A^*B)$, $2\operatorname{Re}\Tr_{\C}(A^*B)$, and
$2\operatorname{Re}\Tr_{\HH}(A^*B)$, respectively.  The left--right
action is
\[
 (g,h)A\coloneqq gAh^{-1}
 \qquad(g,h\in G_{\mathbb K}(n),\ A\in W_{\mathbb K,n}).
\]

Let $H$ be a real or complex Hilbert space
and $p\geq1$ an integer.
Let $\mathfrak S_p$ be the permutation group
of $\{1,\ldots,p\}$.
Define the \emph{symmetrization operator}
$\Sym_p\colon H^{\otimes p}\to H^{\otimes p}$ by
\[
 \Sym_p(x_1\otimes\cdots\otimes x_p)
 :=\frac1{p!}\sum_{\sigma\in\mathfrak S_p}
 x_{\sigma(1)}\otimes\cdots\otimes x_{\sigma(p)}.
\]
The operator $\Sym_p$ is an orthogonal projection.
Define
\[
 H^{\odot p}:=\Sym_p(H^{\otimes p}),
\]
equipped with the Hilbert norm inherited from $H^{\otimes p}$.
For $p=0$, put $H^{\odot0}:=\mathbb F$,
where $\mathbb F$ is the scalar field of $H$,
and let $\Sym_0$ be the identity on $\mathbb F$.
We omit the subscript on $\Sym$ when
the number of factors is specified by its argument.

For a real Hilbert space $H$, integers $p,q\geq0$,
and $0\leq a\leq\min\{p,q\}$, define the
continuous bilinear \emph{contraction}
$\otimes_a\colon H^{\odot p}\times H^{\odot q}\to
H^{\otimes(p+q-2a)}$ as the restriction of the continuous
bilinear map on $H^{\otimes p}\times H^{\otimes q}$ determined by
the following rule on pure tensors:
\[
 \begin{split}
 (x_1\otimes\cdots\otimes x_p)\otimes_a
 (y_1\otimes\cdots\otimes y_q)
 &=\left(\prod_{j=1}^a\ip{x_{p-a+j}}{y_j}_H\right)\!\\[-2pt]
 &\qquad\cdot(x_1\otimes\cdots\otimes x_{p-a}\otimes
 y_{a+1}\otimes\cdots\otimes y_q).
 \end{split}
\]
For $S\in H^{\odot p}$ and $T\in H^{\odot q}$, put
$S\widetilde\otimes_aT:=\Sym_{p+q-2a}(S\otimes_aT)$.  Thus
$S\widetilde\otimes_0T=\Sym(S\otimes T)$ and
$S\widetilde\otimes_pT=\ip{S}{T}$ when $p=q=a$.  If $a=q\leq p$, then
$S\otimes_qT\in H^{\odot(p-q)}$.

To state the Wiener--It\^o product formula,
let $H$ be a real Hilbert space and take a probability space
$(\Omega_H,\mathcal F_H,\mathbb P_H)$ and a linear map
$X^H\colon H\to L^2(\Omega_H,\mathcal F_H,\mathbb P_H;\R)$
such that, for every integer $m\geq1$ and
all $h_1,\ldots,h_m\in H$,
the random vector $(X^H(h_1),\ldots,X^H(h_m))$
is centered jointly Gaussian and $\E[X^H(h)X^H(k)]=\ip{h}{k}_H$ for all $h,k\in H$.
Such a family is called an \emph{isonormal Gaussian process} over $H$.  The \emph{normalized Wiener--It\^o map}
$I_r^H\colon H^{\odot r}\to
L^2(\Omega_H,\mathcal F_H,\mathbb P_H)$ is
the continuous linear map characterized, for $r\geq1$
and $h\ne0$, by
\[
I_r^H(h^{\otimes r})=\norm{h}_H^r
\mathrm{He}_r(X^H(h)/\norm{h}_H),
\]
with $I_r^H(0)=0$, where $\mathrm{He}_r$ is the \emph{probabilist's Hermite polynomial} specified by
\[
\mathrm{He}_0(x):=1, \quad \mathrm{He}_1(x):=x, \quad
\mathrm{He}_{r+1}(x):=x\mathrm{He}_r(x)-r\mathrm{He}_{r-1}(x).
\]
The range of $I_r^H$ is called the $r$th \emph{Wiener chaos}.  These
ranges are closed subspaces of $L^2(\Omega_H,\mathcal F_H,\mathbb P_H)$, and
ranges of distinct orders are orthogonal \cite[Theorem~4.1]{JansonGaussian}.
The first identity holds for all $p\geq0$ and
$S,T\in H^{\odot p}$; the second holds for all $p,q\geq0$,
$S\in H^{\odot p}$, and $T\in H^{\odot q}$:
\begin{align}
 \E[I_p^H(S)I_p^H(T)]&=p!\ip{S}{T},
 \label{eq:wiener-isometry-general}\\
 I_p^H(S)I_q^H(T)&=\sum_{a=0}^{\min\{p,q\}}a!\binom pa\binom qa
 I_{p+q-2a}^H(S\widetilde\otimes_aT).
 \label{eq:wiener-product-general}
\end{align}
Here $I_0^H(c)=c$; see \cite[Equation~(7.30)]{JansonGaussian}.

We now specify the subspaces of tensors used in the comparison.
For $\mathbb K=\R,\HH$, let
\[
 W_{\mathbb K,n}^{\C}
 :=W_{\mathbb K,n}\otimes_{\R}\C
\]
be the complexification of the real vector space
$W_{\mathbb K,n}=M_n(\mathbb K)$.

For $\mathbb K=\R$, the natural identification
$W_{\R,n}^{\C}\cong M_n(\C)$ gives a complex-linear
isomorphism
\[
 \Phi_{\R,n}\colon
 \C^n\otimes_{\C}\C^n
 \longrightarrow W_{\R,n}^{\C},
 \qquad
 x\otimes y\longmapsto xy^{\mathsf T}.
\]

For $\mathbb K=\HH$, the embedding
$\iota_{\HH,n}$ defined in
\Cref{eq:quaternionic-complex-embedding}
extends by complex linearity to an isomorphism
$\iota_{\HH,n}^{\C}\colon
 W_{\HH,n}^{\C}\longrightarrow M_{2n}(\C)$.
Put
\[
 \mathsf J_n:=
 \begin{pmatrix}0&I_n\\-I_n&0\end{pmatrix}.
\]
The map
\[
 \Psi_{\HH,n}\colon
 \C^{2n}\otimes_{\C}\C^{2n}
 \longrightarrow M_{2n}(\C),
 \qquad
 x\otimes y\longmapsto xy^{\mathsf T}\mathsf J_n
\]
is also a complex-linear isomorphism.
We identify $W_{\HH,n}^{\C}$ with
$\C^{2n}\otimes_{\C}\C^{2n}$ through
$\Psi_{\HH,n}^{-1}\circ\iota_{\HH,n}^{\C}$.

For $\mathbb K=\C$, recall that the complexification
of the underlying real vector space of a complex vector
space $V$ is naturally isomorphic to $V\oplus\overline V$
(see \cite[\S\S~2 and~8]{OnishchikRealSemisimple}).
The map
\[
 V_{\C,n}\otimes_{\C}\overline V_{\C,n}
 \longrightarrow M_n(\C),\qquad
 x\otimes\overline y\longmapsto xy^*
\]
is a complex-linear isomorphism, where $y^*$ denotes
the conjugate transpose of $y$.
Consequently,
\[
 W_{\C,n}\otimes_{\R}\C
 \cong
 (V_{\C,n}\otimes_{\C}\overline V_{\C,n})
 \oplus
 (\overline V_{\C,n}\otimes_{\C}V_{\C,n}).
\]
Write $W_{\C,n}^{+}$ and $W_{\C,n}^{-}$ for the respective
$+i$ and $-i$ eigenspaces of the complexification of
$A\mapsto iA$ on $W_{\C,n}$.
Under the preceding isomorphism, $W_{\C,n}^{+}$ and
$W_{\C,n}^{-}$ correspond to the first and second summands,
respectively.
A tensor has \emph{bidegree $(a,b)$} if it has $a$ matrix factors
from the first summand and $b$ from the second.

Under these identifications, we call the first and second
tensor factors of each matrix factor its \emph{row factor}
and \emph{column factor}, respectively.

For $\R$ and $\HH$, we use the bilinear forms
\[
 \beta_n^{\R}(x,y):=x^{\mathsf T}y,
 \qquad
 \omega_n(x,y):=x^{\mathsf T}\mathsf J_ny,
\]
respectively.  For $\C$, we use the complex-bilinear
pairings between $V_{\C,n}$ and $\overline V_{\C,n}$
given by
\[
 x\otimes\overline y\longmapsto y^*x,
 \qquad
 \overline y\otimes x\longmapsto y^*x.
\]

A \emph{row contraction} of two distinct matrix factors
replaces their row factors by the value of the corresponding
bilinear form, leaving their column factors and all other
factors unchanged.  A \emph{column contraction} is defined
analogously using the column factors.

For each $q\geq0$ and $T\in W_{\mathbb K,n}^{\odot q}$, write
$T^{\C}:=T\otimes_{\R}1\in
W_{\mathbb K,n}^{\odot q}\otimes_{\R}\C$.
Let $C_{rs}^{\mathbb K,\mathrm L}$ and
$C_{rs}^{\mathbb K,\mathrm R}$ denote the row and column
contraction maps defined in \Cref{app:harmonic-realization}.
For $\mathbb K=\R,\HH$, define
\[
 \mathscr T_{n,q}^{\mathbb K}:=
 \left\{T\in W_{\mathbb K,n}^{\odot q}\ \middle|\
 T^{\C}\in\bigcap_{1\leq r<s\leq q}
 \bigl(\ker C_{rs}^{\mathbb K,\mathrm L}
 \cap\ker C_{rs}^{\mathbb K,\mathrm R}\bigr)\right\}.
\]
For $\mathbb K=\C$ and $a,b\geq0$, put
\[
 \mathcal B_{n;a,b}^{\C}
 :=(W_{\C,n}^{+})^{\odot a}\otimes_{\C}(W_{\C,n}^{-})^{\odot b}
\]
and define the \emph{bidegree embedding}
\[
 j_{a,b}\colon\mathcal B_{n;a,b}^{\C}
 \longrightarrow (W_{\C,n}\otimes_{\R}\C)^{\odot(a+b)},\qquad
 j_{a,b}(S\otimes T):=\Sym_{a+b}(S\otimes T).
\]
For $T\in W_{\C,n}^{\odot q}$ write
$T^{\C}=\sum_{a+b=q}j_{a,b}(T^{a,b})$, with
$T^{a,b}\in\mathcal B_{n;a,b}^{\C}$.  These components are unique.  Set
\[
 \mathscr T_{n,q}^{\C}:=
 \left\{T\in W_{\C,n}^{\odot q}\ \middle|\
 T^{a,b}\in
 \bigcap_{\substack{1\leq r\leq a\\1\leq s\leq b}}
 \bigl(\ker C_{rs}^{\C,\mathrm L}
 \cap\ker C_{rs}^{\C,\mathrm R}\bigr)
 \quad\text{for every }a+b=q\right\}.
\]
We call a real symmetric tensor \emph{harmonic} if all the row and column
contractions in the definition for its field vanish.  For $\mathbb K=\C$,
each such contraction pairs one plus slot with one minus slot in a
bidegree component.  Thus $\mathscr T_{n,q}^{\mathbb K}$ is the space of
harmonic tensors of degree $q$.
An intersection over an empty index set means the entire
corresponding tensor space.  In particular,
$\mathscr T_{n,0}^{\mathbb K}=\R$ and
$\mathscr T_{n,1}^{\mathbb K}=W_{\mathbb K,n}$.

On a Gaussian probability space $(\Omega_{\mathbb K,n},\mathcal F_{\mathbb K,n},
\mathbb P_{\mathbb K,n})$, let $Z_{\mathbb K,n}\colon\Omega_{\mathbb K,n}
\to W_{\mathbb K,n}$ be a centered Gaussian vector whose covariance
operator is the identity with respect to the real inner product
specified immediately after \Cref{eq:coefficient-spaces}.
We write
$\E_{G_{\mathbb K}(n)}$ for integration against $\mu_{G_{\mathbb K}(n)}$ and
$\E_{\mathbb P_{\mathbb K,n}}$ for integration against
$\mathbb P_{\mathbb K,n}$.
For $h\in W_{\mathbb K,n}$, set
$X_{\mathbb K,n}(h):=\ip{Z_{\mathbb K,n}}{h}$.
Then, for all $h,k\in W_{\mathbb K,n}$,
$\E[X_{\mathbb K,n}(h)X_{\mathbb K,n}(k)]
 =\ip{h}{k}$.
Thus $X_{\mathbb K,n}$ is an isonormal Gaussian process
over the real Hilbert space $W_{\mathbb K,n}$.
For it, set
$I_{n,q}^{\mathbb K}\coloneqq I_q^{W_{\mathbb K,n}}\colon
W_{\mathbb K,n}^{\odot q} \to
L^2(\Omega_{\mathbb K,n},\mathcal F_{\mathbb K,n},
\mathbb P_{\mathbb K,n};\R)$.
It is normalized by
\[
 \E_{\mathbb P_{\mathbb K,n}}
 [I_{n,q}^{\mathbb K}(T)I_{n,q}^{\mathbb K}(S)]=q!\ip{T}{S}.
\]
For $T,S\in W_{\mathbb K,n}^{\odot q}$, the inner product on the right is the
symmetric tensor inner product.  With $H=W_{\mathbb K,n}$,
\Cref{eq:wiener-product-general} gives, for
$S\in W_{\mathbb K,n}^{\odot p}$ and
$T\in W_{\mathbb K,n}^{\odot q}$,
\begin{equation}\label{eq:matrix-wiener-product}
 I_{n,p}^{\mathbb K}(S)I_{n,q}^{\mathbb K}(T)
 =\sum_{a=0}^{\min\{p,q\}}a!\binom pa\binom qa
 I_{n,p+q-2a}^{\mathbb K}(S\widetilde\otimes_aT).
\end{equation}
Define the degree-$q$ harmonic restriction map by
\[
 \begin{aligned}
 \operatorname{Res}_{n,q}^{\mathbb K}
 &\colon\mathscr T_{n,q}^{\mathbb K}
 \longrightarrow L^2(G_{\mathbb K}(n),\mu_{G_{\mathbb K}(n)};\R),\\
 (\operatorname{Res}_{n,q}^{\mathbb K}T)(U)
 &\coloneqq\ip{T}{(\sqrt{N_{\mathbb K,n}}U)^{\otimes q}},
 \qquad T \in \mathscr T_{n,q}^{\mathbb K},\ U \in G_{\mathbb K}(n).
 \end{aligned}
\]

\begin{proposition}\label{prop:harmonic-input}
For every $\mathbb K\in\{\R,\C,\HH\}$, $q\geq0$, and $n$ satisfying the
stable-range condition in \eqref{eq:coefficient-spaces}, $\operatorname{Res}_{n,q}^{\mathbb K}$
is a real-linear isomorphism from $\mathscr T_{n,q}^{\mathbb K}$
onto $\mathscr R_{n,q}^{\mathbb K}$.  For all $T,S\in\mathscr T_{n,q}^{\mathbb K}$,
\[
 \ip{T}{Z_{\mathbb K,n}^{\otimes q}}=I_{n,q}^{\mathbb K}(T),
 \qquad
 \E_{\mathbb P_{\mathbb K,n}}[I_{n,q}^{\mathbb K}(T)I_{n,q}^{\mathbb K}(S)]
 =q!\ip{T}{S}.
\]
\end{proposition}

In the first identity, harmonicity ensures that the polynomial
$\ip{T}{Z_{\mathbb K,n}^{\otimes q}}$ lies in the $q$th Wiener chaos.
The second identity is \eqref{eq:wiener-isometry-general} with
$H=W_{\mathbb K,n}$ and holds for all $T,S\in W_{\mathbb K,n}^{\odot q}$.
The proof is given in \Cref{app:harmonic-realization}.

\begin{theorem}\label{thm:moment-transfer}
Fix a natural number $m\geq1$ and nonnegative integers $q_1,\ldots,q_m$, and set $d:=\sum_{a=1}^m q_a$.  There are $n_d\in\N$ and $C_d^{\mathrm{mom}}>0$, depending only on $d$, such that the following holds for every $n\geq n_d$ and every family $T_{a,n}\in\mathscr T_{n,q_a}^{\mathbb K}$, $1\leq a\leq m$.  If $d$ is even, then
\begin{equation}\label{eq:moment-transfer}
 \left| \E_{G_{\mathbb K}(n)}\prod_{a=1}^m\operatorname{Res}_{n,q_a}^{\mathbb K}T_{a,n}
 -\E_{\mathbb P_{\mathbb K,n}}\prod_{a=1}^m I_{n,q_a}^{\mathbb K}(T_{a,n}) \right|
 \leq\frac{C_d^{\mathrm{mom}}}{N_{\mathbb K,n}}
 \prod_{a=1}^m\norm{T_{a,n}}.
\end{equation}
If $d$ is odd, both expectations on the left-hand side of \eqref{eq:moment-transfer} vanish.
\end{theorem}

\begin{proof}
For $d=0$, all factors are constants and the two moments agree.
Choose $n_d$ so that every degree $q_a$ is in the stable range,
$d<n$ for $\mathbb K=\R,\C$, and
\Cref{prop:normalized-weingarten} applies when $d$ is even.

We prove the theorem using the Weingarten formulas
\eqref{eq:weingarten-real}--\eqref{eq:weingarten-quaternionic},
which apply to $\OO(n)$, $\UU(n)$, and $\Sp(n)$, respectively.
Since the theorem concerns $\SO(n)$, $\SU(n)$, and $\Sp(n)$,
we first show that the relevant Haar integrals over $\SO(n)$ and
$\SU(n)$ agree with those over $\OO(n)$ and $\UU(n)$,
respectively.

Consider the polynomial
\[
 P_n(U):=\prod_{a=1}^m
 (\operatorname{Res}_{n,q_a}^{\mathbb K}T_{a,n})(U).
\]
By the definition of $\operatorname{Res}_{n,q}^{\mathbb K}$,
$P_n$ is homogeneous of degree
$d=\sum_{a=1}^m q_a$ in the real coordinates of the matrix entries.

For $\mathbb K=\R$, every monomial in the expansion of $P_n$
is a scalar multiple of
\[
 U_{i_1j_1}\cdots U_{i_dj_d}.
\]
Since $d<n$, this monomial uses fewer than $n$ row indices.
Multiplying $U$ on the left by the diagonal matrix which changes
the sign of an unused row leaves the monomial unchanged and exchanges
the two components of $\OO(n)$.
Consequently, the Haar integrals of this monomial over $\SO(n)$
and $\OO(n)$ coincide. By linearity, the same holds for $P_n$.

For $\mathbb K=\C$, we use the same polynomial
expression to extend $P_n$ from $\SU(n)$ to
$\UU(n)$. Each monomial in its expansion
is a scalar multiple of
\[
 M(U):=
 \prod_{\ell=1}^r U_{i_\ell j_\ell}
 \prod_{\ell=1}^s
 \overline{U_{i'_\ell j'_\ell}},
 \qquad r,s\geq0,\quad r+s=d.
\]
We call $(r,s)$ the bidegree of $M$, counting ordinary and conjugate
entries, respectively.  Under evaluation, a tensor of bidegree $(a,b)$
gives a polynomial of bidegree $(b,a)$, as the entry formulas below show.

Put $\zeta:=e^{2\pi i/n}$.  Since $\zeta I_n\in\SU(n)$ and
$M(\zeta U)=\zeta^{r-s}M(U)$, Haar invariance implies that the
integral of $M$ over $\SU(n)$ vanishes unless $n$ divides $r-s$.
Since $|r-s|\leq d<n$, this integral is zero whenever $r\ne s$.

The surjective homomorphism
$\UU(1)\times\SU(n)\to\UU(n)$, $(z,V)\mapsto zV$,
pushes product Haar probability measure to Haar probability measure.
Hence
\[
 \begin{aligned}
 &\int_{\UU(n)}M(U)\,\dd\mu_{\UU(n)}(U)\\
 &\qquad=\left(\int_{\UU(1)}z^{r-s}\,\dd\mu_{\UU(1)}(z)\right)
  \int_{\SU(n)}M(V)\,\dd\mu_{\SU(n)}(V).
 \end{aligned}
\]
For $r=s$, the circle integral equals one; for $r\ne s$, both
group integrals vanish.  Thus the Haar integrals of $M$ over
$\SU(n)$ and $\UU(n)$ agree, and linearity gives the same conclusion
for $P_n$.

For $\mathbb K=\HH$, no reduction is needed because the
Weingarten formula applies directly to $\Sp(n)$.

For odd $d$, both expectations in \Cref{eq:moment-transfer} vanish.
Indeed, after the preceding reductions, the Haar integrals are over
$\OO(n)$, $\UU(n)$, or $\Sp(n)$, all of which contain $-I$.
The Gaussian distribution is invariant under $Z\mapsto-Z$, and each
$q$th Wiener chaos changes sign by the factor $(-1)^q$ under this map.
Thus both integrands change sign by $(-1)^d=-1$.

Let $d=2k>0$.  Put
\[
 T_n:=T_{1,n}\otimes\cdots\otimes T_{m,n}
 \in W_{\mathbb K,n}^{\otimes d},
 \qquad \norm{T_n}=\prod_{a=1}^m\norm{T_{a,n}}.
\]
For $1\leq a\leq m$, put
\[
 B_a:=
 \left\{1+\sum_{b=1}^{a-1}q_b,\ldots,
             \sum_{b=1}^{a}q_b\right\}
 \subset\{1,\ldots,d\},
\]
where $B_a=\emptyset$ if $q_a=0$.
Thus $B_a$ indexes the tensor factors
belonging to $T_{a,n}$.
By the definition of $\operatorname{Res}_{n,q}^{\mathbb K}$
and the pure-chaos identity in \Cref{prop:harmonic-input},
the difference in \Cref{eq:moment-transfer} is
\begin{equation}\label{eq:moment-transfer-common-polynomial}
 \begin{aligned}
 D_n
 &:=\E_{G_{\mathbb K}(n)}P_n
   -\E_{\mathbb P_{\mathbb K,n}}
      \prod_{a=1}^m I_{n,q_a}^{\mathbb K}(T_{a,n})\\
 &=\E_{G_{\mathbb K}(n)}
   \ip{T_n}{(\sqrt{N_{\mathbb K,n}}U)^{\otimes d}}
  -\E_{\mathbb P_{\mathbb K,n}}
   \ip{T_n}{Z_{\mathbb K,n}^{\otimes d}}.
 \end{aligned}
\end{equation}
Thus we evaluate the same degree-$d$ polynomial, with the same
coefficient tensor $T_n$, on a scaled Haar matrix and on a Gaussian
matrix.
For centered jointly Gaussian variables $Y_1,\ldots,Y_{2k}$, Wick's
formula expresses $\E[Y_1\cdots Y_{2k}]$ as a sum over all pairings
of the factors.  The term for a pairing is the product of
$\E[Y_uY_v]$ over its pairs $\{u,v\}$.
We will express $D_n$ as a sum of complete contractions, each multiplied
by the difference between its normalized Weingarten coefficient and its
coefficient in this Gaussian moment formula.  It suffices to show that
these differences are $O_d(N_{\mathbb K,n}^{-1})$ and that each
surviving contraction is bounded by
$C_d\prod_{a=1}^m\norm{T_{a,n}}$, with $C_d$ depending only on $d$.
For the contraction bound, we use harmonicity to eliminate
pairings within a single tensor.

For $\mathbb K\in\{\R,\C,\HH\}$, write
$\mathsf B_{\mathbb K,n}$ for the complex-bilinear extension of
the real inner product on $W_{\mathbb K,n}$.

First suppose $\mathbb K\in\{\R,\HH\}$ and write $\mathbb F=\mathbb K$.  Put
$h_{\R}:=n$, $h_{\HH}:=2n$,
$X^{\R}:=X$, and $X^{\HH}:=\iota_{\HH,n}(X)$.
For the standard matrix units $E_{ij}$, set
\[
 e_{ij}^{\R}:=E_{ij},\qquad
 e_{ij}^{\HH}:=(\iota_{\HH,n}^{\C})^{-1}(E_{ij}),
 \qquad 1\leq i,j\leq h_{\mathbb F}.
\]
For $\mathbb F=\HH$, we use the real inner product
$2\operatorname{Re}\Tr_{\HH}(A^*B)$ on $W_{\HH,n}$.
With this normalization, $\iota_{\HH,n}^{\C}$ is a
unitary identification with the Hilbert--Schmidt space
$M_{2n}(\C)$; in particular, the $e_{ij}^{\mathbb F}$ form
an orthonormal basis of the corresponding complexification.

For each $a\in\{1,\ldots,m\}$, and multi-indices
$\bm i,\bm j\in\{1,\ldots,h_{\mathbb F}\}^{q_a}$,
define
\[
 t_{a,n}^{\mathbb F}(\bm i,\bm j)
 :=\mathsf B_{\mathbb F,n}^{\otimes q_a}
 \left(T_{a,n}^{\C},
   \bigotimes_{\ell=1}^{q_a}e_{i_\ell j_\ell}^{\mathbb F}\right).
\]
For $q_a=0$, the tensor products are empty and the right side
means the scalar $T_{a,n}$. For $\bm i,\bm j$ indexed by
$\{1,\ldots,d\}$, set
\[
 t_{\bm i,\bm j}^{\mathbb F}
 :=\prod_{a=1}^m
 t_{a,n}^{\mathbb F}(\bm i_{B_a},\bm j_{B_a}).
\]
Here
$\bm i_{B_a}:=(i_b)_{b\in B_a}$ and
$\bm j_{B_a}:=(j_b)_{b\in B_a}$,
with the indices $b$ taken in increasing order.
On the complexification, the canonical conjugation
satisfies $\mathsf B(S,T)=\langle S,\overline T\rangle$,
with the Hermitian inner product linear in its first argument.
Since the conjugates of the $e_{ij}^{\mathbb F}$ form an
orthonormal basis, Parseval's identity gives
\[
 \sum_{\bm i,\bm j\in\{1,\ldots,h_{\mathbb F}\}^{q_a}}
 |t_{a,n}^{\mathbb F}(\bm i,\bm j)|^2
 =\norm{T_{a,n}}^2.
\]
Expanding $X\otimes 1$ in the matrix-unit basis
$\{e_{ij}^{\mathbb F}\}_{1\leq i,j\leq h_{\mathbb F}}$ and using
multilinearity gives
\[
 \ip{T_n}{X^{\otimes d}}
 =\sum_{\bm i,\bm j\in\{1,\ldots,h_{\mathbb F}\}^d}
 t_{\bm i,\bm j}^{\mathbb F}
 \prod_{\ell=1}^d(X^{\mathbb F})_{i_\ell j_\ell}.
\]
In particular, $t_{\bm i,\bm j}^{\HH}$ depends only on
$T_n$ and the fixed matrix identification, not on any pairing
$p$ or $q$ from the Weingarten expansion.
A \emph{pair partition} of $\{1,\ldots,d\}$ is a collection
of two-element subsets of $\{1,\ldots,d\}$ such that every
element belongs to exactly one of these subsets.
Let $\mathcal P_2(d)$ denote the set of all such pair partitions.
For $p\in\mathcal P_2(d)$, put
\[
 \delta_{\bm i}^{p}
 :=\prod_{\{u,v\}\in p}\mathbf1_{\{i_u=i_v\}},
 \qquad
 \Delta_{\bm i}^{p}
 :=\prod_{\{u,v\}\in p,\ u<v}(\mathsf J_n)_{i_ui_v}.
\]
For $p\in\mathcal P_2(2k)$, write
\[
 p=\bigl\{\{a_1,b_1\},\ldots,\{a_k,b_k\}\bigr\},
 \qquad a_r<b_r\ (1\le r\le k),\quad a_1<\cdots<a_k.
\]
Define $\varepsilon_p$ to be the sign of the permutation
$(a_1,b_1,\ldots,a_k,b_k)$ of $\{1,\ldots,2k\}$.
Define
\[
 K_p^{\R}(\bm i):=\delta_{\bm i}^{p},
 \qquad
 K_p^{\HH}(\bm i):=\varepsilon_p\Delta_{\bm i}^{p}.
\]
These are precisely the row and column pairing factors in
\Cref{eq:weingarten-real,eq:weingarten-quaternionic}.
For $\mathbb F\in\{\R,\HH\}$ and $p,q\in\mathcal P_2(d)$, define
\[
 \widehat G_{n,k}^{\mathbb F}(p,q)
 :=N_{\mathbb F,n}^{-k}
   \sum_{\bm a\in\{1,\ldots,h_{\mathbb F}\}^{d}}
   K_p^{\mathbb F}(\bm a)K_q^{\mathbb F}(\bm a),
 \qquad
 \widehat\Wg_{n,k}^{\mathbb F}
 :=(\widehat G_{n,k}^{\mathbb F})^{-1}.
\]
The inverse exists for all sufficiently large $n$;
see \Cref{prop:normalized-weingarten}.
For $p,q\in\mathcal P_2(d)$, put
\[
 \mathcal C_{p,q,n}^{\mathbb F}
 :=\sum_{\bm i,\bm j\in\{1,\ldots,h_{\mathbb F}\}^d}
 t_{\bm i,\bm j}^{\mathbb F}
 K_p^{\mathbb F}(\bm i)K_q^{\mathbb F}(\bm j).
\]
This is the complete contraction of the row indices according
to $p$ and the column indices according to $q$.
Applying the Haar and Gaussian moment formulas in
\Cref{lem:fieldwise-haar-wick} for $\mathbb F\in\{\R,\HH\}$ gives
\begin{equation}\label{eq:moment-transfer-pairing-comparison}
 D_n=\sum_{p,q\in\mathcal P_2(d)}
 \bigl(\widehat\Wg_{n,k}^{\mathbb F}(p,q)
       -\mathbf1_{\{p=q\}}\bigr)
 \mathcal C_{p,q,n}^{\mathbb F}.
\end{equation}
The coefficient of $\mathcal C_{p,q,n}^{\mathbb F}$ in the Haar moment
is $\widehat\Wg_{n,k}^{\mathbb F}(p,q)$.  In the Gaussian moment, each
pairing of matrix entries pairs their row indices and their column
indices in the same way, so the coefficient is $\mathbf1_{\{p=q\}}$.

We verify that the row and column pairings in the Weingarten formulas
correspond to the defining harmonic contractions by examining two matrix factors.
In the real case, $x\otimes y$ corresponds to $xy^{\mathsf T}$,
whose $(i,j)$-entry is $x_i y_j$.
Under $\iota_{\HH,n}^{\C}$, the canonical conjugation on the
complexification of $W_{\HH,n}$ becomes
$\rho(A):=\mathsf J_n\overline A\mathsf J_n^{-1}$ on $M_{2n}(\C)$.
Since $e_{ij}^{\HH}$ corresponds to $E_{ij}$, the Hilbert--Schmidt
inner product gives, for $A\in M_{2n}(\C)$,
\[
 \mathsf B_{\HH,n}\bigl((\iota_{\HH,n}^{\C})^{-1}(A),e_{ij}^{\HH}\bigr)
 =\ip{A}{\rho(E_{ij})}_{\mathrm{HS}}
 =-(\mathsf J_n A\mathsf J_n)_{ij}.
\]
Substituting $A=xy^{\mathsf T}\mathsf J_n$ gives
\[
 \mathsf B_{\HH,n}\left(
 (\iota_{\HH,n}^{\C})^{-1}
 (xy^{\mathsf T}\mathsf J_n),e_{ij}^{\HH}\right)
 =(\mathsf J_nx)_i y_j.
\]
Since $\mathsf J_n^{\mathsf T}=-\mathsf J_n$ and
$\mathsf J_n^2=-I_{2n}$,
\[
 (\mathsf J_nx)^{\mathsf T}\mathsf J_n
 (\mathsf J_nx')=x^{\mathsf T}\mathsf J_nx'.
\]
For column slots the pairing is explicitly
$\omega_n(y,y')=y^{\mathsf T}\mathsf J_ny'$;
a column contraction of $x\otimes y$ and $x'\otimes y'$
therefore pairs their second factors $y,y'$ by this form.
Thus the row and column pairings in the coefficient arrays are
the defining harmonic contractions, up to fixed unitary changes of
basis. The signs $\varepsilon_p$ in $K_p^{\HH}$ depend on the
pair partition $p$; they are not part of the coefficient array
$t^{\HH}$ and do not affect its norm.

If a pair in $p$ joins two slots of one $B_a$, then
$\mathcal C_{p,q,n}^{\mathbb F}=0$ by the row harmonic
condition; an internal pair in $q$ likewise gives zero by
the column condition. Every surviving complete contraction
therefore joins different tensors $T_{a,n}$ and has no
self-edges. The real evaluation and the quaternionic
symplectic pairing satisfy norm-one estimates for two input
vectors (for the latter, $\mathsf J_n$ is unitary).
\Cref{lem:network} bounds this contraction by the product of the
$\ell^2$ norms of the coefficient arrays $t_{a,n}^{\mathbb F}$.
By Parseval's identity above, the $a$th array has norm $\norm{T_{a,n}}$.
This gives
\begin{equation}\label{eq:moment-transfer-contraction-bound}
 |\mathcal C_{p,q,n}^{\mathbb F}|
 \leq\prod_{a=1}^m\norm{T_{a,n}}.
\end{equation}

For $\mathbb K=\C$, recall
$W_{\C,n}\otimes_{\R}\C=W_{\C,n}^+\oplus W_{\C,n}^-$.
The standard matrix units $E_{ij}$, together with $iE_{ij}$,
form a real basis of $W_{\C,n}=M_n(\C)_{\R}$.
Here multiplication by $i$ is the original complex structure
$A\mapsto iA$ on $M_n(\C)$.
We write $i_{\mathrm c}$ for scalar multiplication by the imaginary
unit in the complexification $W_{\C,n}\otimes_{\R}\C$, to distinguish
these two operations.
The projections of $E_{ij}\otimes1$ onto the $+i_{\mathrm c}$ and
$-i_{\mathrm c}$ eigenspaces of the complexified operator
$A\mapsto iA$ are, respectively,
\[
 e_{ij}^{\pm}:=\tfrac12\bigl(E_{ij}\otimes1
 \mp(iE_{ij})\otimes i_{\mathrm c}\bigr).
\]
The $e_{ij}^{\pm}$ form orthonormal bases of
$W_{\C,n}^{\pm}$ for the Hermitian inner product induced by the real
inner product $2\operatorname{Re}\Tr_{\C}(A^*B)$.  For the
complex-bilinear extension $\mathsf B_{\C,n}$, direct calculation gives
\[
 \mathsf B_{\C,n}(e_{ij}^-,X)=X_{ij},\qquad
 \mathsf B_{\C,n}(e_{ij}^+,X)=\overline{X_{ij}}
 \quad(X\in M_n(\C)).
\]
Thus a minus factor produces an ordinary matrix entry and a
plus factor a conjugate entry.

For each $a$, use the previously defined bidegree decomposition
\[
 T_{a,n}^{\C}=
 \sum_{u+v=q_a}j_{u,v}(T_{a,n}^{u,v}),\qquad
 T_{a,n}^{u,v}\in
 (W_{\C,n}^+)^{\odot u}\otimes(W_{\C,n}^-)^{\odot v}.
\]
The averaged symmetrizer $j_{u,v}$ does not change evaluation
at $X^{\otimes q_a}$, so it introduces no binomial factor in
the polynomial.
For $z\in\UU(1)$, multiplication $X\mapsto zX$
preserves Haar measure on $\UU(n)$ (to which the $\SU(n)$
integrals were reduced above) and the isotropic complex
Gaussian law of $Z_{\C,n}$.  A term with bidegrees
$((u_a,v_a))_{a=1}^m$ is multiplied by
$z^{\sum_{a=1}^m(v_a-u_a)}$, because a plus factor gives a
conjugate matrix entry and a minus factor an ordinary entry.
Its Haar and Gaussian expectations therefore vanish unless
$\sum_{a=1}^m u_a=\sum_{a=1}^m v_a$.
Only the bidegree choices
\[
 \mathcal V:=\left\{\nu=((u_a,v_a))_{a=1}^m\ \middle|\
 u_a+v_a=q_a,\ \sum_{a=1}^m u_a=\sum_{a=1}^m v_a=k\right\}
\]
contribute to either expectation.
For $\nu\in\mathcal V$, let $R_\nu$ permute the tensor
slots, placing all $W_{\C,n}^-$ factors first and all
$W_{\C,n}^+$ factors second, preserving the relative
order within each family. Put
\[
 S_{\nu,n}:=R_\nu\left(\bigotimes_{a=1}^m
 T_{a,n}^{u_a,v_a}\right)
 \in(W_{\C,n}^-)^{\otimes k}\otimes(W_{\C,n}^+)^{\otimes k}.
\]
For multi-indices
$\bm i,\bm j,\bm i',\bm j'\in\{1,\ldots,n\}^k$,
define
\[
 c_{\nu,n}(\bm i,\bm j;\bm i',\bm j')
 :=\Bigl\langle S_{\nu,n},
 \Bigl(\bigotimes_{\ell=1}^k e_{i_\ell j_\ell}^-\Bigr)
 \otimes\Bigl(\bigotimes_{\ell=1}^k e_{i'_\ell j'_\ell}^+\Bigr)\Bigr\rangle.
\]
The inner product is complex Hermitian, linear in its first
argument. By the preceding bilinear evaluations, the
polynomial contribution of $\nu$ is
\[
 \sum_{\bm i,\bm j,\bm i',\bm j'\in\{1,\ldots,n\}^k}
 c_{\nu,n}(\bm i,\bm j;\bm i',\bm j')
 \prod_{\ell=1}^k X_{i_\ell j_\ell}
 \prod_{\ell=1}^k\overline{X_{i'_\ell j'_\ell}}.
\]
The permutation $R_\nu$ is unitary, so
$\norm{S_{\nu,n}}=\prod_{a=1}^{m}\norm{T_{a,n}^{u_a,v_a}}$.
For $\sigma,\tau\in\mathfrak S_k$, define
\[
 \mathcal C_{\sigma,\tau,n}^{\nu}
 :=\sum_{\bm i,\bm j,\bm i',\bm j'\in\{1,\ldots,n\}^k}
 c_{\nu,n}(\bm i,\bm j;\bm i',\bm j')
 \cdot\prod_{\ell=1}^k
 \mathbf1_{\{i_\ell=i'_{\sigma(\ell)}\}}
 \mathbf1_{\{j_\ell=j'_{\tau(\ell)}\}},
\]
and put
$\mathcal C_{\sigma,\tau,n}^{\C}:=
 \sum_{\nu\in\mathcal V}\mathcal C_{\sigma,\tau,n}^{\nu}$.
For $\sigma,\tau\in\mathfrak S_k$, let
$c(\sigma^{-1}\tau)$ be the number of cycles, including fixed points,
of the permutation $\sigma^{-1}\tau$, and define
\[
 \widehat G_{n,k}^{\C}(\sigma,\tau)
 :=n^{c(\sigma^{-1}\tau)-k},
 \qquad
 \widehat\Wg_{n,k}^{\C}
 :=(\widehat G_{n,k}^{\C})^{-1}.
\]
The inverse exists for all sufficiently large $n$ by
\Cref{prop:normalized-weingarten}.
Applying the balanced complex Haar and Gaussian moment formulas in
\Cref{lem:fieldwise-haar-wick} gives
\begin{equation}\label{eq:moment-transfer-complex-comparison}
 D_n=\sum_{\sigma,\tau\in\mathfrak S_k}
 \bigl(\widehat\Wg_{n,k}^{\C}(\sigma,\tau)
       -\mathbf1_{\{\sigma=\tau\}}\bigr)
 \mathcal C_{\sigma,\tau,n}^{\C}.
\end{equation}

For each $\nu$, an internal row or column pairing within one
$T_{a,n}^{u_a,v_a}$ vanishes by its defining harmonic
contraction condition. Hence each surviving complete contraction
has no self-edges. Every complex row or column edge uses the
bilinear evaluation $\overline y\otimes x\mapsto y^*x$,
whose value is bounded by $\norm y\norm x$.
This is a two-input estimate, not a claim that the same
evaluation is norm one as a linear map on the Hilbert tensor
product. Thus \Cref{lem:network} gives
\[
 |\mathcal C_{\sigma,\tau,n}^{\nu}|
 \leq\prod_{a=1}^m\norm{T_{a,n}^{u_a,v_a}}.
\]
The orthogonality of $W_{\C,n}^+$ and $W_{\C,n}^-$ and
normalization of $j_{u,v}$ give
\[
 \norm{j_{u,v}S}^2
 =\binom{u+v}{u}^{-1}\norm S^2,
 \qquad
 \norm{T_{a,n}^{u_a,v_a}}
 \leq2^{q_a/2}\norm{T_{a,n}}.
\]
There are at most
$\prod_{a=1}^{m}(q_a+1)\leq2^d$ choices of $\nu$.
Consequently,
\[
 |\mathcal C_{\sigma,\tau,n}^{\C}|
 \leq2^{3d/2}\prod_{a=1}^m\norm{T_{a,n}}.
\]

Finally, \Cref{prop:normalized-weingarten} gives a constant
$C_d^{\mathrm W}>0$, depending only on $d=2k$, such that
for all indices $\alpha,\beta$ of the corresponding
Weingarten matrix,
\[
 \left|\widehat\Wg_{n,k}^{\mathbb K}(\alpha,\beta)
       -\mathbf1_{\{\alpha=\beta\}}\right|
 \leq\frac{C_d^{\mathrm W}}{N_{\mathbb K,n}}.
\]
For fixed $d=2k$, the indexing sets $\mathcal P_2(d)$ and
$\mathfrak S_k$ have $(d-1)!!$ and $k!$ elements, respectively.
Together with the contraction bounds above, this proves
\Cref{eq:moment-transfer} with a constant independent of
$n$, $m$, and the tensors.
This completes the proof.
\end{proof}

For $D\in\mathbb Z_{\geq0}$, define
\[
 \operatorname{Gauss}_{n,\leq D}^{\mathbb K}\colon
 \bigoplus_{q=0}^D\mathscr R_{n,q}^{\mathbb K}
 \longrightarrow
 L^2(\Omega_{\mathbb K,n},\mathbb P_{\mathbb K,n})
\]
For each $0\le q\le D$, define $\operatorname{Gauss}_{n,\le D}^{\mathbb K}$
on $\mathscr R_{n,q}^{\mathbb K}$ as
$I_{n,q}^{\mathbb K}\circ(\operatorname{Res}_{n,q}^{\mathbb K})^{-1}$
when $(n,q)$ lies in the stable range, and as the zero map otherwise.
Extend it linearly to the direct sum.
For fixed $D$, all degrees $q\le D$ lie in the stable range
for sufficiently large $n$.

\begin{proposition}\label{prop:fixed-degree-calculus}
Fix $s\geq1$, degree bounds $D_1,\ldots,D_s\in\mathbb Z_{\geq0}$,
$p\geq1$, and $q,D\in\mathbb Z_{\geq0}$.
Then the following assertions hold for all sufficiently large $n$.
\begin{enumerate}[font=\upshape]
 \item For $1\leq a\leq s$, let
 \[
  f_{a,n}:=\sum_{q=0}^{D_a}\operatorname{Res}_{n,q}^{\mathbb K}T_{a,n,q},
  \qquad T_{a,n,q}\in\mathscr T_{n,q}^{\mathbb K}.
 \]
 There is a constant $C_{D_1,\ldots,D_s}^{\mathrm{mix}}>0$, independent of
 $n$ and the tensors, such that
 \[
 \left|\E_{G_{\mathbb K}(n)}\prod_{a=1}^sf_{a,n}
 -\E_{\mathbb P_{\mathbb K,n}}\prod_{a=1}^s
   \operatorname{Gauss}_{n,\leq D_a}^{\mathbb K}f_{a,n}\right|
 \leq\frac{C_{D_1,\ldots,D_s}^{\mathrm{mix}}}{N_{\mathbb K,n}}
 \prod_{a=1}^s\sum_{q=0}^{D_a}\norm{T_{a,n,q}}.
 \]
 \item For $T,S\in\mathscr T_{n,q}^{\mathbb K}$,
 \[
 \abs{\ip{\operatorname{Res}_{n,q}^{\mathbb K}T}{\operatorname{Res}_{n,q}^{\mathbb K}S}_{L^2(\mu_{G_{\mathbb K}(n)})}-q!\ip{T}{S}}
 \leq\frac{C_{2q}^{\mathrm{mom}}}{N_{\mathbb K,n}}\norm T\norm S.
 \]
 \item For $0\leq q\leq D$, let $T_q\in\mathscr T_{n,q}^{\mathbb K}$,
 and set $f=\sum_{q=0}^D\operatorname{Res}_{n,q}^{\mathbb K}T_q$.  Then
 \[
 \sum_{q=0}^Dq!\norm{T_q}^2\leq2\norm f_2^2,
 \qquad \sum_{q=0}^D\norm{T_q}\leq\sqrt{2(D+1)}\norm f_2.
 \]
 \item There is $C_{D,p}>0$, independent of $n$, such that
 for every real-valued $f\in\bigoplus_{q=0}^D\mathscr R_{n,q}^{\mathbb K}$,
 \[
 \norm f_{L^p(\mu_{G_{\mathbb K}(n)})}\leq C_{D,p}
 \norm f_{L^2(\mu_{G_{\mathbb K}(n)})}.
 \]
 \item If real-valued $f_n,g_n\in\bigoplus_{q=0}^D
 \mathscr R_{n,q}^{\mathbb K}$ are uniformly bounded in
 $L^2(\mu_{G_{\mathbb K}(n)})$, then
 \[
 \norm{\operatorname{Gauss}_{n,\leq D}^{\mathbb K}f_n}_2^2-\norm{f_n}_2^2\longrightarrow0
 \]
and
 \begin{equation}\label{eq:gauss-product-approximation}
 \norm{\operatorname{Gauss}_{n,\leq2D}^{\mathbb K}(f_ng_n)
 -(\operatorname{Gauss}_{n,\leq D}^{\mathbb K}f_n)
  (\operatorname{Gauss}_{n,\leq D}^{\mathbb K}g_n)}_2\longrightarrow0
 \end{equation}
as $n\to\infty$.  In the first display the norms are taken with respect
to $\mathbb P_{\mathbb K,n}$ and Haar probability $\mu_{G_{\mathbb K}(n)}$,
respectively.  The norm in \eqref{eq:gauss-product-approximation} is taken with respect to
$\mathbb P_{\mathbb K,n}$.
\end{enumerate}
\end{proposition}

\begin{proof}
Expansion by exact degree and \Cref{thm:moment-transfer} give (1).
Taking $m=2$ and $q_1=q_2=q$ in \Cref{thm:moment-transfer} and applying
the inner product identity \eqref{eq:wiener-isometry-general} gives (2).  Orthogonality and (2) with $S=T$ give
\[
 \frac12\sum_{q=0}^Dq!\norm{T_q}^2\leq\norm f_2^2.
\]
The Cauchy--Schwarz inequality and $q!\geq1$ give (3).

For (4), take $p=2r$ with $r\in\N$ and put
$F=\operatorname{Gauss}_{n,\leq D}^{\mathbb K}f$.
Gaussian hypercontractivity \cite[Theorem~5.1]{JansonGaussian} gives
\[
 \norm F_{2r}\leq(2r-1)^{D/2}\norm F_2.
\]
Applying (1) to $2r$ copies of $f$, and using (2)--(3) to control
the coefficient norms, yields an $L^{2r}$ bound for $f$
with a constant independent of $n$.
Probability-space monotonicity extends the bound to every $p\geq1$.

For (5), sum (2) over exact degrees.  Set
$F_n:=\operatorname{Gauss}_{n,\le D}^{\mathbb K}f_n$
and
$G_n:=\operatorname{Gauss}_{n,\le D}^{\mathbb K}g_n$.
Also set
$H_n:=\operatorname{Gauss}_{n,\le 2D}^{\mathbb K}(f_ng_n)$.
By (4) with $p=4$, the sequences $f_n$ and $g_n$
are uniformly bounded in $L^4$, so the products $f_ng_n$
are uniformly bounded in $L^2$.
We use (1) to compare the three Gaussian moments in the
following identity with the Haar expectation of $f_n^2g_n^2$:
\[
 \norm{H_n-F_nG_n}_2^2
 =\E[H_n^2]-2\E[H_nF_nG_n]+\E[F_n^2G_n^2].
\]
Apply (1) to $(f_ng_n,f_ng_n)$, $(f_ng_n,f_n,g_n)$, and
$(f_n,f_n,g_n,g_n)$.  Part (3) bounds the sums of coefficient norms
uniformly, including that of $f_ng_n$ because of its $L^2$ bound.
By (1), each of the three Gaussian expectations on the right-hand side
of the preceding identity equals the Haar expectation of
$f_n^2g_n^2$, up to an error tending to zero as $n\to\infty$.
The coefficients $1,-2,1$ cancel, so
$\norm{H_n-F_nG_n}_2^2\to0$.
This completes the proof.
\end{proof}

\subsection{Fock reconstruction and heat compactness}\label{sec:fock-reconstruction}

\leavevmode
Proposition 4.5(5) compares products with their finite-dimensional Gaussian counterparts, but does not identify their limits as products in a common Gaussian space.
To recover joint laws, we construct a common Fock space,
recover the lower-degree contributions to pointwise
products, and control heat tails.
We begin with Hilbert ultraproducts \cite{Heinrich1980}.

Fix an infinite set $I\subset\N$ and
a free ultrafilter $\mathcal U$ on $I$.  Thus $\mathcal U$ is a proper
filter: it contains $I$, is closed under finite intersections and
supersets in $I$, and omits the empty set.  For every $A\subset I$ it
contains either $A$ or $I\setminus A$.  Freeness means that it contains
no finite set, so it contains every cofinite set.  For a bounded real sequence
$\{x_n\}_{n\in I}$, its ultralimit
$\lim_{\mathcal U}x_n=x$ is characterized by
$\{n\in I\mid |x_n-x|<\varepsilon\}\in\mathcal U$ for every $\varepsilon>0$.
In \Cref{thm:heat-packet-compactness}, we extract an ordinary subsequence
from the resulting limits.  For
$q\geq1$, let
\begin{align*}
 \mathscr B_q^{\mathbb K}
 &:=\left\{\{T_n\}_{n\in I}\ \middle|\ T_n\in\mathscr T_{n,q}^{\mathbb K},\
 \sup_{n\in I}\sqrt{q!}\norm{T_n}<\infty\right\},\\
 \mathscr N_q^{\mathbb K}
 &:=\left\{\{T_n\}_{n\in I}\in\mathscr B_q^{\mathbb K}\ \middle|\
 \lim_{\mathcal U}\sqrt{q!}\norm{T_n}=0\right\}.
\end{align*}
The \emph{Hilbert ultraproduct} is
\[
 \mathscr H_q^{\mathbb K}
 :=\mathscr B_q^{\mathbb K}/\mathscr N_q^{\mathbb K},\qquad
 \norm{[T_n]_{\mathcal U}}^2
 =\lim_{\mathcal U}q!\norm{T_n}^2,
\]
with inner product obtained by polarization.  Put
$\mathscr H_0^{\mathbb K}:=\R$.  For a bounded scalar sequence
$\{c_n\}_{n\in I}$ we write $[c_n]_{\mathcal U}:=\lim_{\mathcal U}c_n$.
\begin{proposition}
\label{prop:graded-algebra}
Let $p,q\geq0$, let
$\xi:=[S_n]_{\mathcal U}\in\mathscr H_p^{\mathbb K}$ and
$\eta:=[T_n]_{\mathcal U}\in\mathscr H_q^{\mathbb K}$.
For $n \in I$ in the stable range for $p+q$, define $R_n\in\mathscr T_{n,p+q}^{\mathbb K}$ uniquely by
\[
 \operatorname{Res}_{n,p+q}^{\mathbb K}R_n
 =\operatorname{pr}_{n,p+q}^{\mathrm{phys},\mathbb K}
 \left((\operatorname{Res}_{n,p}^{\mathbb K}S_n)
 (\operatorname{Res}_{n,q}^{\mathbb K}T_n)\right),
\]
and set $R_n:=0$ outside this stable range.  Then $\{R_n\}_{n\in I}$ is a bounded
coefficient sequence, and
\[
 \xi\diamond\eta\coloneqq[R_n]_{\mathcal U}
 \in\mathscr H_{p+q}^{\mathbb K}
\]
is independent of the representatives.  Moreover,
\begin{equation}\label{eq:graded-product}
 \lim_{\mathcal U}\sqrt{(p+q)!}
 \norm{R_n-\Sym(S_n\otimes T_n)}=0,
 \qquad
 \norm{\xi\diamond\eta}
 \leq\binom{p+q}{p}^{1/2}\norm\xi\norm\eta.
\end{equation}
Thus $\bigoplus_{q\geq0}\mathscr H_q^{\mathbb K}$, with the algebraic
direct sum understood, is a commutative associative graded algebra with
unit $1\in\mathscr H_0^{\mathbb K}$.
\end{proposition}

\begin{proof}
Put $f_n:=\operatorname{Res}_{n,p}^{\mathbb K}S_n$ and
$g_n:=\operatorname{Res}_{n,q}^{\mathbb K}T_n$.
By the $L^2$-contractivity of the physical-degree projection,
H\"older's inequality, and \Cref{prop:fixed-degree-calculus}(4), we have
\[
 \norm{\operatorname{pr}_{n,p+q}^{\mathrm{phys},\mathbb K}(f_ng_n)}_2
 \leq C_{p,4}C_{q,4}\norm{f_n}_2\norm{g_n}_2.
\]
\Cref{prop:fixed-degree-calculus}(2), applied in degrees $p$, $q$, and
$p+q$, then shows that $\{R_n\}$ is bounded.  Applying the same estimates
to differences of products shows that $[R_n]_{\mathcal U}$ is independent
of the representatives of $\xi$ and $\eta$.

In \eqref{eq:gauss-product-approximation}, take $D=\max\{p,q\}$ and
project the difference inside the $L^2$ norm onto the $(p+q)$th
Wiener chaos over $W_{\mathbb K,n}$.  In \Cref{eq:matrix-wiener-product}, the term
indexed by $a$ has chaos order $p+q-2a$.  Orthogonality of distinct orders
therefore removes every term with $a>0$ and retains the $a=0$ term,
$I_{n,p+q}^{\mathbb K}(\Sym(S_n\otimes T_n))$.  The projected difference
therefore has the form $I_{n,p+q}^{\mathbb K}(V_n)$, where
$V_n=R_n-\Sym(S_n\otimes T_n)$.  By \eqref{eq:wiener-isometry-general}
with both arguments equal to $V_n$, its $L^2$ norm is
$\sqrt{(p+q)!}\norm{V_n}$.  The projected difference tends to zero in
$L^2$ by \eqref{eq:gauss-product-approximation} and the contractivity
of the projection, proving the first assertion
of \eqref{eq:graded-product}.  Since $\Sym$ is an orthogonal projection,
\[
 \sqrt{(p+q)!}\norm{\Sym(S_n\otimes T_n)}
 \leq\binom{p+q}{p}^{1/2}
 \sqrt{p!}\norm{S_n}\sqrt{q!}\norm{T_n},
\]
which yields the norm bound.  Commutativity follows from pointwise
multiplication; either parenthesization in degrees $p,q,r$ is the
physical-degree-$(p+q+r)$ part of the same triple product, since discarded
terms have smaller degree.  Constants give the unit.
This completes the proof.
\end{proof}

The product $\diamond$ keeps only the component whose physical degree is
the sum of the two input degrees.  The lower-degree components of the
ordinary pointwise product will be recovered from contractions below.

For $q\geq2$, set
\[
 \operatorname{Dec}_q^{\mathbb K}\coloneqq
 \overline{\operatorname{span}}
 \{\xi\diamond\eta\mid\xi\in\mathscr H_p^{\mathbb K},
 \eta\in\mathscr H_{q-p}^{\mathbb K},\ 1\leq p<q\},
 \qquad
 E_q^{\mathbb K}\coloneqq(\operatorname{Dec}_q^{\mathbb K})^\perp.
\]
Set $E_1^{\mathbb K}:=\mathscr H_1^{\mathbb K}$.  Put
\[
 E^{\mathbb K}:=\widehat{\bigoplus}_{s\geq1}E_s^{\mathbb K}.
\]
A vector in $E_s^{\mathbb K}$ has \emph{weight} $s$.
For $q\geq1$, we call an element of $E_q^{\mathbb K}$
\emph{primitive}. We call a sequence
$\{K_n\}_{n\in I}\in\mathscr B_q^{\mathbb K}$ a
\emph{primitive coefficient sequence} if
$[K_n]_{\mathcal U}\in E_q^{\mathbb K}$.

For $K\in W_{\mathbb K,n}^{\odot q}$ and $1\leq r<q$, let
\[
 L_{K,r}\colon W_{\mathbb K,n}^{\odot r}\longrightarrow
 W_{\mathbb K,n}^{\odot (q-r)},\qquad L_{K,r}u:=K\otimes_r u,
\]
where the contraction pairs the last $r$ slots of $K$ with all slots of $u$.
Since $K$ is symmetric in its $q$ factors, contraction with $u$ leaves a
symmetric tensor in the $q-r$ uncontracted factors.
Let
$\operatorname{Har}_{n,a}^{\mathbb K}\colon W_{\mathbb K,n}^{\odot a}
\to\mathscr T_{n,a}^{\mathbb K}$ be the orthogonal projection.
We prove the following in \Cref{app:primitive}.

\begin{lemma}\label{lem:contraction-stability}
If $K\in\mathscr T_{n,q}^{\mathbb K}$ and $1\leq r<q$, then
\begin{align}
 \notag &\operatorname{ran}L_{K,r}\subset\mathscr T_{n,q-r}^{\mathbb K},
 \qquad
 \operatorname{ran}L_{K,r}^*\subset\mathscr T_{n,r}^{\mathbb K},\\
\label{eq:flattening-factorization}
 & L_{K,r}=\operatorname{Har}_{n,q-r}^{\mathbb K}L_{K,r}
 \operatorname{Har}_{n,r}^{\mathbb K},
 \qquad
 \norm{L_{K,r}}_{\mathrm{op}}
 =\norm{L_{K,r}|_{\mathscr T_{n,r}^{\mathbb K}}}_{\mathrm{op}}.
\end{align}
\end{lemma}

The proof in \Cref{app:primitive} uses partial contractions in the real
Hilbert space $W_{\mathbb K,n}$, so it applies to all three fields.
For $q\geq1$ and $\{K_n\}_{n\in I}\in\mathscr B_q^{\mathbb K}$, that
appendix also proves the criterion
\begin{equation}\label{eq:primitive-criterion}
 [K_n]_{\mathcal U}\in E_q^{\mathbb K}
 \quad\Longleftrightarrow\quad
 \lim_{\mathcal U}\norm{L_{K_n,r}}_{\mathrm{op}}=0
 \quad(1\leq r<q).
\end{equation}
Equivalently, $\norm{K_n\otimes_rK_n}\to0$ along $\mathcal U$ for
every $1\leq r<q$.  For $q=1$, the condition has no indices and every
class is primitive.  If $\{S_n\}_{n\in I}$ and $\{T_n\}_{n\in I}$ are primitive coefficient
sequences of weights $p$ and $q$, respectively, then the coefficient tensor $S_n\otimes_aT_n$ of their contraction
of order $a$, where $1\leq a\leq\min\{p,q\}$, tends to zero in norm along
$\mathcal U$ unless $a=p=q$.
The order-zero operation is a tensor product and is not included in
this assertion.

Let
\[
 \mathcal W(E^{\mathbb K})
 :=\R\widehat\oplus\widehat{\bigoplus}_{r\geq1}
 ((E^{\mathbb K})^{\odot r},r!\ip{\cdot}{\cdot})
\]
be the \emph{Wiener-normalized symmetric Fock space}.  For $r\geq1$,
the \emph{$r$-particle sector} is the summand $(E^{\mathbb K})^{\odot r}$
with the inner product displayed above.  The zero-particle sector
consists of the constants.  For a finite-support
sequence $\bm m=\{m_s\}_{s\geq1}$ of nonnegative integers, put
\[
 \abs{\bm m}\coloneqq\sum_{s\geq1}m_s,
 \qquad \operatorname{wt}(\bm m)\coloneqq\sum_{s\geq1}sm_s,
\]
and let the \emph{occupation sector}
$\mathcal W_{\bm m}(E^{\mathbb K})$ be the closure, in the
$\abs{\bm m}$-particle sector, of
\[
 \Sym\left(\widehat{\bigotimes}_{s:m_s>0}
 (E_s^{\mathbb K})^{\odot m_s}\right).
\]
The \emph{physical-weight sector} is the finite orthogonal sum
\begin{equation}\label{eq:weighted-fock-sector}
 \mathcal W_q(E^{\mathbb K})
 :=\widehat{\bigoplus}_{\operatorname{wt}(\bm m)=q}
 \mathcal W_{\bm m}(E^{\mathbb K}),
 \qquad
 \mathcal W(E^{\mathbb K})
 =\widehat{\bigoplus}_{q\geq0}\mathcal W_q(E^{\mathbb K}).
\end{equation}
Only finitely many $\bm m$ occur for fixed $q$.
On the sector with occupation numbers $\bm m$, the Gaussian chaos degree
is $|\bm m|$ and the physical weight is $\operatorname{wt}(\bm m)$.
For example, a vector of $E_2^{\mathbb K}$ belongs to the one-particle
sector and has physical weight two.
In the decomposition \eqref{eq:weighted-fock-sector}, the orthogonal
projection onto $\mathcal W_q(E^{\mathbb K})$ selects the component
of physical weight $q$.
If $x\in(E^{\mathbb K})^{\odot r}$ and
$y\in(E^{\mathbb K})^{\odot t}$ have fixed particle numbers $r,t$, define
their \emph{Fock product} by
\[
 x\odot_{\mathrm W}y\coloneqq\Sym(x\otimes y),\qquad
 \norm{x\odot_{\mathrm W}y}
 \leq\binom{r+t}{r}^{1/2}\norm x\norm y.
\]
It extends bilinearly and continuously to each pair of fixed-weight sectors,
because each fixed weight contains only finitely many particle-number and
occupation sectors.

Fix finitely many primitive classes
$\kappa_i=[K_{n,i}]_{\mathcal U}\in
 E_{s_i}^{\mathbb K}$, $i\in A$.  For
$\beta=(i_1,\ldots,i_r)\in A^r$, put
\[
 \operatorname{wt}(\beta)\coloneqq\sum_{a=1}^rs_{i_a},
 \qquad
 \widetilde B_{n,\beta}
 \coloneqq\Sym(K_{n,i_1}\otimes\cdots\otimes K_{n,i_r}).
\]
For $n\in I$ in the stable range for degree
$\operatorname{wt}(\beta)$, define
$B_{n,\beta}\in\mathscr T_{n,\operatorname{wt}(\beta)}^{\mathbb K}$
uniquely by
\begin{equation}\label{eq:primitive-coefficient-projection}
 \operatorname{Res}_{n,\operatorname{wt}(\beta)}^{\mathbb K}B_{n,\beta}
 =\operatorname{pr}_{n,\operatorname{wt}(\beta)}^{
 \mathrm{phys},\mathbb K}
 \prod_{a=1}^r\operatorname{Res}_{n,s_{i_a}}^{\mathbb K}K_{n,i_a}.
\end{equation}
For indices $n\in I$ outside this stable range,
set $B_{n,\beta}:=0$.  Repeated application of
\Cref{prop:graded-algebra} makes $\{B_{n,\beta}\}_{n\in I}$ a bounded coefficient
sequence and identifies its class with
$\kappa_{i_1}\diamond\cdots\diamond\kappa_{i_r}$.
We prove the following in \Cref{app:primitive}.

\begin{proposition}
\label{prop:primitive-block-gram}
If $\beta=(i_1,\ldots,i_r)$ and
$\gamma=(j_1,\ldots,j_t)$ have the same physical weight $q$, then
\begin{equation}\label{eq:primitive-block-gram}
 \lim_{\mathcal U}q!\ip{B_{n,\beta}}{B_{n,\gamma}}
 =\begin{cases}
 \displaystyle\sum_{\sigma\in\mathfrak S_r}
 \prod_{a=1}^r\ip{\kappa_{i_a}}{\kappa_{j_{\sigma(a)}}},&r=t,\\
 0,&r\ne t.
 \end{cases}
\end{equation}
\end{proposition}

We now use \Cref{prop:primitive-block-gram} to identify each Fock sector
$\mathcal W_q(E^{\mathbb K})$ with the coefficient ultraproduct
$\mathscr H_q^{\mathbb K}$.

\begin{theorem}\label{thm:fock-reconstruction}
There is a family of unitary maps
 $\mathbb U_q^{\mathbb K}\colon\mathcal W_q(E^{\mathbb K}) \to \mathscr H_q^{\mathbb K}$,
 $q\geq0$, with $\mathbb U_0^{\mathbb K}=\operatorname{id}_{\R}$.
For every $q\geq1$ and $\kappa\in E_q^{\mathbb K}$,
$\mathbb U_q^{\mathbb K}(\kappa)=\kappa$, where $\kappa$ is viewed
as a one-particle vector on the left and as an element of
$\mathscr H_q^{\mathbb K}$ on the right.
For all $p,q\geq0$ and all Fock vectors $x$ and $y$ of weights $p$ and
$q$, respectively, these maps satisfy
\begin{equation}\label{eq:fock-intertwining}
 \mathbb U_{p+q}^{\mathbb K}(x\odot_{\mathrm W}y)
 =\mathbb U_p^{\mathbb K}(x)\diamond\mathbb U_q^{\mathbb K}(y).
\end{equation}
\end{theorem}

\begin{proof}
Set $\mathbb U_0^{\mathbb K}=\operatorname{id}_{\R}$.  Fix $q\geq1$.
Let $s_1,\ldots,s_r$ be positive integers with $r\geq1$ and
$\sum_{i=1}^r s_i=q$.  For primitive vectors
$\kappa_i=[K_{n,i}]_{\mathcal U}\in E_{s_i}^{\mathbb K}$
($1\leq i\leq r$), define
\[
 \mathbb U_q^{\mathbb K}
 \bigl(\kappa_1\odot_{\mathrm W}\cdots\odot_{\mathrm W}\kappa_r\bigr)
 :=\kappa_1\diamond\cdots\diamond\kappa_r
 =[B_{n,(1,\ldots,r)}]_{\mathcal U}\in\mathscr H_q^{\mathbb K}.
\]
These monomials span a dense subspace of $\mathcal W_q(E^{\mathbb K})$
by \eqref{eq:weighted-fock-sector} and the definition of its occupation sectors.
For two such monomials with $r$ factors, symmetrization averages over the
$r!$ permutations.  The factor $r!$ in the Fock inner product gives
\[
 r!\left\langle
 \Sym\Bigl(\bigotimes_{i=1}^r\kappa_i\Bigr),
 \Sym\Bigl(\bigotimes_{i=1}^r\eta_i\Bigr)\right\rangle
 =\sum_{\sigma\in\mathfrak S_r}\prod_{i=1}^r
       \ip{\kappa_i}{\eta_{\sigma(i)}},
\]
where the brackets on the left denote the ordinary tensor inner product.
This agrees with the inner product of the images in
\eqref{eq:primitive-block-gram}.  Monomials with different numbers of
factors are orthogonal on both sides.  Thus each finite linear
combination of the prescribed images has the same norm as the
corresponding combination of monomials.  This makes the linear map on
their span well defined.  Its unique continuous extension to
$\mathcal W_q(E^{\mathbb K})$ is the isometry $\mathbb U_q^{\mathbb K}$.
For monomials $x,y$ of weights $p,q$, the Fock product
$x\odot_{\mathrm W}y$ symmetrizes the combined list of their primitive
factors.  On this monomial $\mathbb U_{p+q}^{\mathbb K}$ takes the
$\diamond$-product of those factors, which by associativity is
$\mathbb U_p^{\mathbb K}(x)\diamond\mathbb U_q^{\mathbb K}(y)$.
The scalar case follows from $\mathbb U_0^{\mathbb K}=\operatorname{id}_{\R}$.
Bilinearity and continuity extend \eqref{eq:fock-intertwining} from the
dense spans of monomials to each pair of weight sectors.

It remains to prove surjectivity.  On a monomial consisting of a single
primitive factor $\kappa\in E_q^{\mathbb K}$, the $\diamond$-product
consists of $\kappa$ alone, so $\mathbb U_q^{\mathbb K}(\kappa)=\kappa$.
In particular, $\mathbb U_1^{\mathbb K}$ is onto because
$E_1^{\mathbb K}=\mathscr H_1^{\mathbb K}$.  Suppose now that $q\geq2$
and that the maps in all smaller weights are onto.
For $1\leq p<q$, let $\xi\in\mathscr H_p^{\mathbb K}$ and
$\eta\in\mathscr H_{q-p}^{\mathbb K}$.
By the induction hypothesis, they lie in the ranges of
$\mathbb U_p^{\mathbb K}$ and $\mathbb U_{q-p}^{\mathbb K}$,
respectively.  By \eqref{eq:fock-intertwining}, $\xi\diamond\eta$ lies
in the range of $\mathbb U_q^{\mathbb K}$.  The range is closed because
$\mathbb U_q^{\mathbb K}$ is an isometry, so it contains
$\operatorname{Dec}_q^{\mathbb K}$.  Together with $E_q^{\mathbb K}$,
this gives all of $\mathscr H_q^{\mathbb K}$.
\end{proof}

\begin{definition}[\emph{Gaussian realization of $E^{\mathbb K}$}]
\label{def:concrete-fock-realization}
Fix a probability space $(\Omega,\mathcal F^{\mathbb K},\mathbb P)$ and a
real-linear isonormal process
$W^{\mathbb K}\colon E^{\mathbb K}\to
 L^2(\Omega,\mathcal F^{\mathbb K},\mathbb P;\R)$.
Thus every finite family is centered jointly Gaussian and
\[
 \E_{\mathbb P}[W^{\mathbb K}(h)W^{\mathbb K}(k)]
 =\ip{h}{k}_{E^{\mathbb K}}
 \qquad(h,k\in E^{\mathbb K}).
\]
Take $\mathcal F^{\mathbb K}$ to be the completion of
$\sigma(W^{\mathbb K}(h)\mid h\in E^{\mathbb K})$ and write $W:=W^{\mathbb K}$.
\end{definition}

For $r\geq0$, let
$I_r^{E^{\mathbb K}}\colon((E^{\mathbb K})^{\odot r},r!\ip{\cdot}{\cdot})
 \to L^2(\Omega,\mathcal F^{\mathbb K},\mathbb P;\R)$
be the normalized $r$-fold Wiener--It\^o integral, with constants at $r=0$.
The Wiener--It\^o chaos theorem
\cite[Example~1.22 and Theorem~4.1]{JansonGaussian} states that
\begin{equation}\label{eq:wiener-ito-unitary}
 \widehat{\bigoplus}_{r\geq0}I_r^{E^{\mathbb K}}\colon
 \mathcal W(E^{\mathbb K})\longrightarrow
 L^2(\Omega,\mathcal F^{\mathbb K},\mathbb P;\R)
\end{equation}
is unitary.  We use this map to identify Fock vectors with their
real-valued random variables on the Gaussian probability space
throughout the remainder of the paper.  Products and absolute values below
are pointwise for measurable representatives, and conditional expectations
use the indicated completed sigma-algebras.

If $\bm m=\{m_s\}_{s\geq1}$ indexes an occupation sector, its particle number satisfies
$|\bm m|=\sum_{s\geq1}m_s\leq\sum_{s\geq1}s m_s=\operatorname{wt}(\bm m)$.
It follows from \eqref{eq:weighted-fock-sector} that every vector of
physical weight at most $M$ belongs to the sum of the Wiener chaoses
of orders $0,\ldots,M$.  Under \eqref{eq:wiener-ito-unitary}, let
$\Pi_q^{\mathbb K}$ denote the orthogonal projection onto the image of
the weight sector $\mathcal W_q(E^{\mathbb K})$ in Gaussian
$L^2$ and put
$\Pi_{\leq D}^{\mathbb K}:=\sum_{q=0}^D\Pi_q^{\mathbb K}$.

For $x\in(E^{\mathbb K})^{\odot p}$ and
$y\in(E^{\mathbb K})^{\odot q}$, \Cref{eq:wiener-product-general} becomes
\begin{equation}\label{eq:fock-wiener-product}
 I_p^{E^{\mathbb K}}(x)I_q^{E^{\mathbb K}}(y)
 =\sum_{a=0}^{\min\{p,q\}}a!\binom pa\binom qa
 I_{p+q-2a}^{E^{\mathbb K}}(x\widetilde\otimes_ay).
\end{equation}
The terms with $a\geq1$ involve contractions and lie in chaoses of
orders strictly less than $p+q$.  The orthogonal projection of
$I_p^{E^{\mathbb K}}(x)I_q^{E^{\mathbb K}}(y)$ onto the $(p+q)$th Gaussian
chaos is therefore the $a=0$ term, $I_{p+q}^{E^{\mathbb K}}(x\odot_{\mathrm W}y)$.

\begin{definition}[Fock representative]\label{def:fock-representative}
Fix $q\geq0$.  Let $\{f_n\}_{n\in I}$ be a uniformly
$L^2$-bounded sequence with $f_n\in\mathscr R_{n,q}^{\mathbb K}$.
For $n$ in the stable range, let $T_n$ be the unique tensor satisfying
$f_n=\operatorname{Res}_{n,q}^{\mathbb K}T_n$, and set $T_n=0$ at the
remaining indices.  By \Cref{prop:fixed-degree-calculus}(3),
$\sup_{n\in I}\sqrt{q!}\norm{T_n}<\infty$.  We call
$(\mathbb U_q^{\mathbb K})^{-1}[T_n]_{\mathcal U}
 \in\mathcal W_q(E^{\mathbb K})$
the \emph{Fock representative} of $\{f_n\}_{n\in I}$.  For a finite sum
of sequences of exact physical degree, first add all terms of the same
degree.  The Fock representative of the sum is the orthogonal sum of the
representatives of the resulting distinct degree components.
\end{definition}

If $\{f_n\}_{n\in I}$ is uniformly bounded in $L^2$, has physical degree
at most a fixed $D$, and has Fock representative $F$, then
\begin{equation}\label{eq:fock-representative-norm}
 \norm{F}_2^2=\lim_{\mathcal U}\norm{f_n}_2^2.
\end{equation}
Indeed, let $T_{n,q}$ be the coefficient tensor of the degree-$q$
component of $f_n$, as in \Cref{def:fock-representative}.
\Cref{prop:fixed-degree-calculus}(3) bounds $\norm{T_{n,q}}$ uniformly
in $n$.  By part~(2) with $S=T=T_{n,q}$, the squared $L^2$ norm of
this component differs from $q!\norm{T_{n,q}}^2$ by at most
$C_{2q}^{\mathrm{mom}}\norm{T_{n,q}}^2/N_{\mathbb K,n}$,
which tends to zero as $n\to\infty$.  By the ultraproduct norm and the
unitarity of $\mathbb U_q^{\mathbb K}$,
$\lim_{\mathcal U}q!\norm{T_{n,q}}^2=\norm{\Pi_q^{\mathbb K}F}_2^2$.
Summing over $0\leq q\leq D$ and using orthogonality on both sides
gives \eqref{eq:fock-representative-norm}.

We now extend \Cref{def:fock-representative} to any uniformly $L^2$-bounded
sequence $\{b_n\}_{n\in I}$ with
$b_n\in L^2(G_{\mathbb K}(n),\mu_{G_{\mathbb K}(n)};\R)$, keeping $I$ and
$\mathcal U$ fixed.  For each $q\geq0$, let $B_q\in\mathcal W_q(E^{\mathbb K})$
be the Fock representative of
$\{\operatorname{pr}_{n,q}^{\mathrm{phys},\mathbb K}b_n\}_{n\in I}$.
For every integer $D\geq0$, the truncation at degree $D$ has representative
$\sum_{q=0}^D B_q$.  By orthogonality and \eqref{eq:fock-representative-norm},
\[
 \sum_{q=0}^D\norm{B_q}_2^2
 =\lim_{\mathcal U}\norm{\operatorname{pr}_{n,\leq D}^{\mathrm{phys},\mathbb K}b_n}_2^2
 \leq\lim_{\mathcal U}\norm{b_n}_2^2.
\]
Thus the orthogonal series converges in $\mathcal W(E^{\mathbb K})$.
We call its sum $B$ the \emph{Fock representative} of $\{b_n\}_{n\in I}$:
\begin{equation}\label{eq:general-fock-representative}
 B:=\sum_{q=0}^{\infty}B_q,\qquad
 \norm B_2\leq\lim_{\mathcal U}\norm{b_n}_2.
\end{equation}
For sequences of uniformly bounded physical degree this agrees with
\Cref{def:fock-representative}.  The assignment is linear because each
degree component depends linearly on the sequence.

For $\kappa_j\in E_{s_j}^{\mathbb K}$
($1\leq j\leq r$), a \emph{primitive Wick monomial} is
$I_r^{E^{\mathbb K}}(\Sym(\kappa_1\otimes\cdots\otimes\kappa_r))$,
with $1$ for $r=0$.  A \emph{primitive polynomial} is a finite
linear combination of these monomials.

\begin{lemma}\label{lem:ordinary-product-recovery}
Let $D,L\geq0$.  Let $\{f_n\}_{n\in I}$ and $\{g_n\}_{n\in I}$ be
sequences of real-valued functions with
$f_n,g_n\in L^2(G_{\mathbb K}(n),\mu_{G_{\mathbb K}(n)};\R)$,
of physical degree at most $D$ and $L$, respectively, with Fock
representatives $F$ and $G$ in the sense of \Cref{def:fock-representative}
degree by degree.  Assume that both sequences are
uniformly bounded in $L^2$.
Then $\{f_ng_n\}_{n\in I}$ has physical degree at most $D+L$ and Fock
representative $FG$.
\end{lemma}

\begin{proof}
The product $f_ng_n$ has physical degree at most $D+L$, since a product
of matrix coefficients is a coefficient of the tensor product representation.
By H\"older's inequality and \Cref{prop:fixed-degree-calculus}(4),
$\norm{f_ng_n}_2\leq C_{D,4}C_{L,4}\norm{f_n}_2\norm{g_n}_2$
for all sufficiently large $n$.  In particular, the products are uniformly
bounded in $L^2$, and \eqref{eq:fock-representative-norm} gives
\[
 \lim_{\mathcal U}\norm{f_ng_n}_2
 \leq C_{D,4}C_{L,4}\norm F_2\norm G_2.
\]
If another sequence $\{f'_n\}_{n\in I}$ of degree at most $D$ has the
same representative $F$, then $\{f_n-f'_n\}_{n\in I}$ represents zero.
The displayed bound applied to $(f_n-f'_n)g_n$ shows that its representative
is zero as well.  The same argument applies to a change of $g_n$.
Thus the Fock representative of $\{f_ng_n\}_{n\in I}$ depends
bilinearly on $F$ and $G$, with the bound above.

Conversely, let $V$ be any Fock vector of physical weight at most $D$.
For $0\leq q\leq D$, choose a bounded sequence
$\{T_{n,q}\}_{n\in I}$ with $T_{n,q}\in\mathscr T_{n,q}^{\mathbb K}$ and
$[T_{n,q}]_{\mathcal U}=\mathbb U_q^{\mathbb K}\Pi_q^{\mathbb K}V$.
For $q=0$ take the constant sequence with value $\Pi_0^{\mathbb K}V$.
For $n\in I$ in the stable range for $D$, define
\[
 h_n:G_{\mathbb K}(n)\to\R,\qquad
 h_n:=\sum_{q=0}^D\operatorname{Res}_{n,q}^{\mathbb K}T_{n,q}.
\]
Set $h_n=0$ at the finitely many remaining indices.
Each $h_n$ has physical degree at most $D$, and
\Cref{prop:fixed-degree-calculus}(2) applied in each degree gives
$\sup_{n\in I}\norm{h_n}_2<\infty$.
By \Cref{def:fock-representative}, the Fock representative of
$\{h_n\}_{n\in I}$ is $\sum_{q=0}^D\Pi_q^{\mathbb K}V=V$.
The same construction applies with $L$ in place of $D$.
Pointwise multiplication on the Gaussian side is also continuous from
these spaces to $L^2(\mathbb P)$, by Gaussian hypercontractivity
\cite[Theorem~5.1]{JansonGaussian} and H\"older's inequality.

We first prove the assertion for primitive Wick monomials. Write
\[
 F:=I_r^{E^{\mathbb K}}
   (\Sym(\kappa_1\otimes\cdots\otimes\kappa_r)),\qquad
 G:=I_t^{E^{\mathbb K}}
   (\Sym(\eta_1\otimes\cdots\otimes\eta_t)),
\]
where $\kappa_i\in E_{s_i}^{\mathbb K}$
and $\eta_j\in E_{u_j}^{\mathbb K}$.

For two single primitive vectors, the Wiener product formula gives
\[
 W(\kappa_1)W(\eta_1)
 =I_2^{E^{\mathbb K}}(\Sym(\kappa_1\otimes\eta_1))
  +\ip{\kappa_1}{\eta_1}.
\]
The first term belongs to the second Gaussian chaos.  The second term
pairs the two vectors and is a scalar. Since the spaces $E_s^{\mathbb K}$
are mutually orthogonal, the second term vanishes unless $s_1=u_1$.

For general $r,t$, let $\mathfrak M_{r,t}$ be the set of \emph{partial
matchings} between $\{1,\ldots,r\}$ and $\{1,\ldots,t\}$: each
matching is a set of pairs $(i,j)$ in which no index occurs more
than once. For $M\in\mathfrak M_{r,t}$, define
\[
 \begin{aligned}
 \operatorname{dom}M
 &:=\{i\in\{1,\ldots,r\}\mid \exists j\in\{1,\ldots,t\},\ (i,j)\in M\},\\
 \operatorname{ran}M
 &:=\{j\in\{1,\ldots,t\}\mid \exists i\in\{1,\ldots,r\},\ (i,j)\in M\},
 \end{aligned}
\]
and set
\[
 x_M:=\Sym\left(
 \bigotimes_{i\in\{1,\ldots,r\}\setminus\operatorname{dom}M}\kappa_i
 \otimes
 \bigotimes_{j\in\{1,\ldots,t\}\setminus\operatorname{ran}M}\eta_j
 \right),
\]
with $x_M:=1$ when no factors remain. The Wiener product formula
\Cref{eq:fock-wiener-product} becomes
\begin{equation}\label{eq:primitive-wick-product}
 FG=\sum_{M\in\mathfrak M_{r,t}}
 \left(\prod_{(i,j)\in M}\ip{\kappa_i}{\eta_j}\right)
 I_{r+t-2|M|}^{E^{\mathbb K}}(x_M).
\end{equation}
To form a matching with $a$ pairs, choose $a$ of the $r$ positions on the
left, $a$ of the $t$ positions on the right, and a bijection between them.
Symmetrizing the two input tensors averages over these
$a!\binom ra\binom ta$ matchings.  The factor $a!\binom ra\binom ta$
in \eqref{eq:fock-wiener-product} cancels the denominator of this
average, so each labelled matching contributes once.
The empty matching gives the term of Gaussian chaos order $r+t$.

We now derive this expansion from the sequences of harmonic tensors
representing the primitive vectors $\kappa_i$ and $\eta_j$.
Use distinct labels $1,\ldots,r+t$ for the primitive vectors,
assigning label $i$ to $\kappa_i$ and label $r+j$ to $\eta_j$.
Put
\[
 \beta:=(1,\ldots,r),\qquad
 \gamma:=(r+1,\ldots,r+t),\qquad
 p:=\sum_{i=1}^r s_i,\qquad q:=\sum_{j=1}^t u_j.
\]
For each $i$, choose a bounded sequence $\{K_{n,i}\}_{n\in I}$ with
$K_{n,i}\in\mathscr T_{n,s_i}^{\mathbb K}$ and
$[K_{n,i}]_{\mathcal U}=\kappa_i$.
Likewise, for each $j$, choose a bounded sequence $\{L_{n,j}\}_{n\in I}$
with $L_{n,j}\in\mathscr T_{n,u_j}^{\mathbb K}$ and
$[L_{n,j}]_{\mathcal U}=\eta_j$.
Define the symmetrized tensors by
\[
 \widetilde B_{n,\beta}
 :=\Sym(K_{n,1}\otimes\cdots\otimes K_{n,r}),\qquad
 \widetilde B_{n,\gamma}
 :=\Sym(L_{n,1}\otimes\cdots\otimes L_{n,t}).
\]
Equation~\eqref{eq:primitive-coefficient-projection} determines the harmonic
coefficients $B_{n,\beta}$ and $B_{n,\gamma}$ in the stable ranges for degrees
$p$ and $q$, respectively.  For $\beta$ use $K_{n,i}$ at label $i$,
and for $\gamma$ use $L_{n,j}$ at label $r+j$.  Outside the stable range
for its degree, set the coefficient of a nonempty tuple to zero.
For any subtuple of $(1,\ldots,r+t)$, use the same two constructions
with the corresponding factors.  For the empty tuple, set
$B_{n,\emptyset}=\widetilde B_{n,\emptyset}:=1$.

For a matching $M$, obtain $\delta_M$ from $(1,\ldots,r+t)$ by deleting
the labels $i$ and $r+j$ for each $(i,j)\in M$.  Let $h(M)$ be the sum
of the weights of the remaining labels.  Thus $x_M$ has physical weight $h(M)$.
Only the matchings in
\[
 \mathfrak M_{r,t}^{=}
 :=\{M\in\mathfrak M_{r,t}\mid s_i=u_j\text{ for every }(i,j)\in M\}
\]
contribute to \eqref{eq:primitive-wick-product}, by orthogonality of the
primitive spaces of different weights.  For these matchings,
$h(M)=p+q-2\sum_{(i,j)\in M}s_i$.

By \eqref{eq:matrix-gaussian-matching-limit} in \Cref{app:primitive},
the product of the real-valued Wiener integrals
$I_{n,p}^{\mathbb K}(\widetilde B_{n,\beta})I_{n,q}^{\mathbb K}(\widetilde B_{n,\gamma})$
is approximated by a sum over $M\in\mathfrak M_{r,t}^{=}$.
The $L^2(\mathbb P_{\mathbb K,n})$ norm of the error tends to zero along $\mathcal U$.
For each $(i,j)\in M$, all $s_i=u_j$ slots of $K_{n,i}$ are contracted
with those of $L_{n,j}$, and the unpaired tensors form $\widetilde B_{n,\delta_M}$.
The term indexed by $M$ is $c_{n,M}I_{n,h(M)}^{\mathbb K}(\widetilde B_{n,\delta_M})$, where
\[
 c_{n,M}:=\prod_{(i,j)\in M}s_i!\ip{K_{n,i}}{L_{n,j}}.
\]
We may replace the symmetrized tensors by their harmonic coefficients in
this $L^2$ approximation.  Indeed, for any of the tuples $\alpha=\beta,\gamma,\delta_M$,
with $d=\operatorname{wt}(\alpha)$, repeated application of
\eqref{eq:graded-product} gives
$\lim_{\mathcal U}\sqrt{d!}\norm{B_{n,\alpha}-\widetilde B_{n,\alpha}}=0$.
For $T\in W_{\mathbb K,n}^{\odot d}$, Gaussian hypercontractivity and
\eqref{eq:wiener-isometry-general} give
\[
 \norm{I_{n,d}^{\mathbb K}(T)}_4
 \leq 3^{d/2}\norm{I_{n,d}^{\mathbb K}(T)}_2
 =3^{d/2}\sqrt{d!}\norm T.
\]
In the product in \eqref{eq:matrix-gaussian-matching-limit}, replacing
$\widetilde B_{n,\beta}$ and $\widetilde B_{n,\gamma}$ by $B_{n,\beta}$
and $B_{n,\gamma}$, respectively, changes each factor by a quantity tending
to zero in $L^4$ along $\mathcal U$.  Since the factors are uniformly
bounded in $L^4$, H\"older's inequality shows that the difference between
the original product and the resulting product tends to zero in $L^2$
along $\mathcal U$.  The sum over $M$ has finitely many
terms and bounded coefficients $c_{n,M}$, so the replacements give
\begin{equation}\label{eq:harmonic-gaussian-matching-limit}
 \lim_{\mathcal U}\Bigl\|
 I_{n,p}^{\mathbb K}(B_{n,\beta})I_{n,q}^{\mathbb K}(B_{n,\gamma})
 -\sum_{M\in\mathfrak M_{r,t}^{=}}c_{n,M}
 I_{n,h(M)}^{\mathbb K}(B_{n,\delta_M})\Bigr\|_2=0.
\end{equation}

For $n\in I$ in the stable range for degree $p+q$, define two functions
on $G_{\mathbb K}(n)$ by
\[
 f_{n,\beta}:=\operatorname{Res}_{n,p}^{\mathbb K}B_{n,\beta},
 \qquad
 g_{n,\gamma}:=\operatorname{Res}_{n,q}^{\mathbb K}B_{n,\gamma}.
\]
Set both functions to zero at the remaining finitely many indices.
Since $\mathbb U_p^{\mathbb K}F=[B_{n,\beta}]_{\mathcal U}$ and
$\mathbb U_q^{\mathbb K}G=[B_{n,\gamma}]_{\mathcal U}$ by
\Cref{thm:fock-reconstruction}, the sequences $\{f_{n,\beta}\}_{n\in I}$
and $\{g_{n,\gamma}\}_{n\in I}$ have Fock representatives $F$ and $G$,
respectively, by \Cref{def:fock-representative}.
The pointwise product $f_{n,\beta}g_{n,\gamma}$ has physical degree at most
$p+q$.  In the stable range for degree $p+q$ and for $0\leq h\leq p+q$,
define $R_{n,h}\in\mathscr T_{n,h}^{\mathbb K}$ by
\[
 \operatorname{Res}_{n,h}^{\mathbb K}R_{n,h}
 :=\operatorname{pr}_{n,h}^{\mathrm{phys},\mathbb K}
   (f_{n,\beta}g_{n,\gamma}).
\]
Outside the stable range, set $R_{n,h}:=0$ for $0\leq h\leq p+q$.
Put $D_0:=\max\{p,q\}$.  Applying
\eqref{eq:gauss-product-approximation} with $D=D_0$ and
using $p+q\leq2D_0$ gives
\[
\lim_{\mathcal U}\Bigl\|
 \sum_{h=0}^{p+q}I_{n,h}^{\mathbb K}(R_{n,h})
-I_{n,p}^{\mathbb K}(B_{n,\beta})
  I_{n,q}^{\mathbb K}(B_{n,\gamma})\Bigr\|_2=0.
\]
Combining this limit with \eqref{eq:harmonic-gaussian-matching-limit} and
projecting orthogonally onto the range of $I_{n,h}^{\mathbb K}$ keeps exactly the terms
with $h(M)=h$.  The identity
$\norm{I_{n,h}^{\mathbb K}(T)}_2=\sqrt{h!}\norm T$ therefore gives
\[
 \lim_{\mathcal U}\sqrt{h!}\left\|
 R_{n,h}-\sum_{\substack{M\in\mathfrak M_{r,t}^{=}\\ h(M)=h}}
 c_{n,M}B_{n,\delta_M}\right\|=0.
\]
Here the coefficient sum is understood to be zero when it is empty.
For each $(i,j)\in M$, the inner product in $\mathscr H_{s_i}^{\mathbb K}$
gives $\lim_{\mathcal U}s_i!\ip{K_{n,i}}{L_{n,j}}=\ip{\kappa_i}{\eta_j}$
since $s_i=u_j$.  Hence
\[
 \lim_{\mathcal U}c_{n,M}
 =\prod_{(i,j)\in M}\ip{\kappa_i}{\eta_j}.
\]
By the definition of $\mathbb U_h^{\mathbb K}$ in
\Cref{thm:fock-reconstruction},
\[
 [B_{n,\delta_M}]_{\mathcal U}
 =\mathbb U_{h(M)}^{\mathbb K}(x_M).
\]
Taking the ultraproduct of the degree-$h$ coefficients and applying
$(\mathbb U_h^{\mathbb K})^{-1}$ therefore gives the
physical-weight-$h$ part of \Cref{eq:primitive-wick-product}.
Summing over $h$ shows that the Fock representative of
$\{f_{n,\beta}g_{n,\gamma}\}$ is $FG$.

As shown at the start of the proof, the Fock representative of
$\{f_ng_n\}_{n\in I}$ depends only on $F$ and $G$.  Thus the monomial calculation
applies to any sequences with these representatives.  By linearity it
also gives the assertion for primitive polynomials.  Such polynomials
are dense in each space of bounded physical weight by
\eqref{eq:weighted-fock-sector}.  The continuity of both products
proved above gives the assertion for all $F$ and $G$.
\end{proof}

We now extend the finite-degree comparisons to heat regularizations
of uniformly bounded functions. To control the error from truncation
in physical degree uniformly in $n$, we first prepare the required
semigroup estimates.

Write $g_{\mathbb K,n}:=(r_{\mathbb K}n/2)g_{\mathrm{F},\mathbb K}$.  On
$C^\infty(G_{\mathbb K}(n);\R)$, integration by parts for the positive
Laplacian gives the symmetric form
\[
 f\longmapsto\int_{G_{\mathbb K}(n)}
 \norm{\nabla f}_{g_{\mathbb K,n}}^2\,\dd\mu_{G_{\mathbb K}(n)}.
\]
Its closure is a \emph{symmetric diffusion Dirichlet form},
and its \emph{carr\'e du champ} on the smooth core is
$\mathscr C_{\mathbb K,n}(f):=\norm{\nabla f}_{g_{\mathbb K,n}}^2$;
see \cite[Section~1.11 and~(1.11.9), pp.~42--48]{bakry-gentil-ledoux2014}.
This closed form is the quadratic form associated with the
nonnegative self-adjoint operator $A_{\mathbb K,n}$ defined above,
whose heat semigroup is $P_{\mathbb K,n,t}=e^{-tA_{\mathbb K,n}}$.
Its form domain is
$H^1_{\mathbb K,n}:=\operatorname{Dom}(A_{\mathbb K,n}^{1/2})$.
The gradient is closable from the smooth core,
and $\mathscr C_{\mathbb K,n}(f)$ denotes the squared norm of its weak
gradient for $f\in H^1_{\mathbb K,n}$.
For every $f\in H^1_{\mathbb K,n}$, the closed form satisfies
\[
 \mathcal E_{\mathbb K,n}(f)
 :=\norm{A_{\mathbb K,n}^{1/2}f}_2^2
 =\int_{G_{\mathbb K}(n)}\mathscr C_{\mathbb K,n}(f)\,\dd\mu_{G_{\mathbb K}(n)}.
\]
The semigroup $P_{\mathbb K,n,t}$ associated with this form is symmetric
and sub-Markovian \cite[Sections~3.1.4--3.1.6,
pp.~127--129]{bakry-gentil-ledoux2014}.  The latter means that
$0\leq f\leq1$ a.e.\ implies $0\leq P_{\mathbb K,n,t}f\leq1$ a.e.\
for every $t\geq0$.  Since
$A_{\mathbb K,n}1=0$, we have $P_{\mathbb K,n,t}1=1$ for every $t\geq0$.
For $f\in L^2(G_{\mathbb K}(n),\mu_{G_{\mathbb K}(n)})$, symmetry gives
\[
 \int_{G_{\mathbb K}(n)} P_{\mathbb K,n,t}f\,\dd\mu_{G_{\mathbb K}(n)}
 =\ip{P_{\mathbb K,n,t}f}{1}_2
 =\ip{f}{P_{\mathbb K,n,t}1}_2
 =\int_{G_{\mathbb K}(n)} f\,\dd\mu_{G_{\mathbb K}(n)}.
\]
Thus the normalized Haar measure $\mu_{G_{\mathbb K}(n)}$ is invariant, and
$P_{\mathbb K,n,t}$ acts contractively on
$L^p(G_{\mathbb K}(n),\mu_{G_{\mathbb K}(n)})$ for $1\leq p\leq\infty$; see
\cite[Section~1.2.1, pp.~9--10]{bakry-gentil-ledoux2014}.
For every $t>0$, ellipticity gives
\[
 P_{\mathbb K,n,t}\colon
 L^\infty(G_{\mathbb K}(n),\mu_{G_{\mathbb K}(n)})
 \longrightarrow C^\infty(G_{\mathbb K}(n));
\]
see \cite[Section~1.12, p.~51]{bakry-gentil-ledoux2014}.
For $f\in H^1_{\mathbb K,n}$, the spectral representation gives
\[
 \norm{A_{\mathbb K,n}^{1/2}f}_2^2
 =\int_{G_{\mathbb K}(n)}\mathscr C_{\mathbb K,n}(f)\,\dd\mu_{G_{\mathbb K}(n)}
 =\int_{[0,\infty)}\lambda\,\dd\rho_f(\lambda),
\]
Here $\rho_f$ is the finite positive measure defined by
$\rho_f(B):=\norm{\mathbf1_B(A_{\mathbb K,n})f}_2^2$ for Borel sets
$B\subset[0,\infty)$, where $\mathbf1_B(A_{\mathbb K,n})$ is the
spectral projection; see \Cref{eq:spectral-calculus-form} for the general
functional-calculus statement.
The Ricci tensor of the rescaled metric satisfies
\begin{equation}\label{eq:ricci-bound}
 \operatorname{Ric}_{\mathbb K,n}\geq\frac14g_{\mathbb K,n}
 \qquad(n\geq4).
\end{equation}
The three Ricci tensors are given in \Cref{lem:bi-invariant-ricci}.  Curvature supplies
the estimates below, while \Cref{eq:casimir-fixed-degree} shows that
$\alpha_{\mathbb K,n}(\pi)$ is asymptotically the physical degree.

\begin{proposition}\label{prop:group-hypercontractivity-gradient}
For $n\geq4$, the following estimates hold for the metric
$g_{\mathbb K,n}=(r_{\mathbb K}n/2)g_{\mathrm{F},\mathbb K}$ and its heat semigroup:
\begin{enumerate}[font=\upshape]
\item for every $1<p\leq q<\infty$, every $t\geq0$, and every
$f\in L^p(G_{\mathbb K}(n),\mu_{G_{\mathbb K}(n)})$, if
 $q-1\leq(p-1)e^{t/2}$,
then $\norm{P_{\mathbb K,n,t}f}_q\leq\norm f_p$;
\item for $f\in H^1_{\mathbb K,n}$ and $t\geq0$,
\[
 \mathscr C_{\mathbb K,n}(P_{\mathbb K,n,t}f)
 \leq e^{-t/2}
 P_{\mathbb K,n,t}\mathscr C_{\mathbb K,n}(f)
 \quad\text{a.e.}
\]
In particular, if $f\colon G_{\mathbb K}(n)\to\R$ is $L_0$-Lipschitz for the distance
$\sqrt{r_{\mathbb K}n/2}\,d_{\mathrm{F},\mathbb K}$, then $f\in H^1_{\mathbb K,n}$,
$\mathscr C_{\mathbb K,n}(f)\leq L_0^2$ a.e., and the same
bound holds for $P_{\mathbb K,n,t}f$.
\end{enumerate}
\end{proposition}

The proof, including the Lipschitz form-domain extension, is given in
\Cref{app:semigroup-domain}.

On
$L^2(\Omega,\mathcal F^{\mathbb K},\mathbb P;\R)
=\mathcal W(E^{\mathbb K})$, let $\mathcal N_s$ be
the nonnegative self-adjoint operator which acts on the occupation
subspace $\mathcal W_{\bm m}(E^{\mathbb K})$ by multiplication by $m_s$.
Thus it counts the factors belonging to $E_s^{\mathbb K}$.
Define
\[
 \mathcal A_{\mathrm w}^{\mathbb K}
 \coloneqq\overline{\sum_{s\geq1}s\mathcal N_s},
 \qquad Q_t^{\mathbb K}:=e^{-t\mathcal A_{\mathrm w}^{\mathbb K}}.
\]
The initial domain consists of polynomials in finitely many Gaussian
variables $W^{\mathbb K}(e)$, with each $e$ chosen from one of the
spaces $E_s^{\mathbb K}$, $s\geq1$.
On the physical-weight sector $\mathcal W_q(E^{\mathbb K})$ the
operator acts as $qI$.  Thus
\[
 \operatorname{Dom}(\mathcal A_{\mathrm w}^{\mathbb K})
 =\left\{H\in\mathcal W(E^{\mathbb K})\ \middle|\
 \sum_{q\geq0}q^2
 \norm{\Pi_q^{\mathbb K}H}_2^2<\infty\right\}.
\]
For a nonnegative self-adjoint operator $A$ on $L^2$, the \emph{form domain}
is $\operatorname{Dom}(A^{1/2})$, and the \emph{form norm} on this domain is
\[
 \norm{H}_{\mathrm{form},A}:=
 \bigl(\norm H_2^2+\norm{A^{1/2}H}_2^2\bigr)^{1/2}.
\]
For $A=\mathcal A_{\mathrm w}^{\mathbb K}$, the squared form norm on
$\operatorname{Dom}(A^{1/2})$ and the squared graph norm on $\operatorname{Dom}(A)$
are given by
\[
 \begin{aligned}
 \norm{H}_{\mathrm{form},A}^2
 &=\sum_{q=0}^{\infty}(1+q)\norm{\Pi_q^{\mathbb K}H}_2^2,\\
 \norm H_2^2+\norm{AH}_2^2
 &=\sum_{q=0}^{\infty}(1+q^2)\norm{\Pi_q^{\mathbb K}H}_2^2.
 \end{aligned}
\]
In either norm, first truncate the sum over $q$, then approximate each
retained component in $L^2$ by finite linear combinations of primitive
Wick monomials of weight $q$.  Each such linear combination is a
polynomial in finitely many of the Gaussian variables above.  Thus
these polynomials are dense in
$\operatorname{Dom}(\mathcal A_{\mathrm w}^{\mathbb K})$ in the graph
norm and in $\operatorname{Dom}((\mathcal A_{\mathrm w}^{\mathbb K})^{1/2})$
in the form norm.  This makes them an operator core and a form core,
respectively.

Let $V$ be a $d$-dimensional graded subspace of $E^{\mathbb K}$, meaning
that $V=\bigoplus_{s\geq1}(V\cap E_s^{\mathbb K})$.  Choose an
orthonormal basis $e_1,\ldots,e_d$ of $V$ such that each $e_i$ belongs to
$E_{s_i}^{\mathbb K}$, where $s_i$ is its weight.  Set
$X_i:=W^{\mathbb K}(e_i)$ for $1\leq i\leq d$.
By \Cref{def:concrete-fock-realization}, these random variables are jointly
Gaussian with mean zero and covariance
\[
 \E[X_iX_j]=\ip{e_i}{e_j}_{E^{\mathbb K}}=\delta_{ij}.
\]
Thus $X_1,\ldots,X_d$ are independent standard Gaussian random variables.

The vector $X=(X_1,\ldots,X_d)$ has law $\gamma^d$, so we identify the
cylinder function $F(X_1,\ldots,X_d)$ with the function $x\mapsto F(x)$ on
$(\R^d,\gamma^d)$.  For $F\in L^2(\R^d,\gamma^d;\R)$ and $t\geq0$,
we have, for $\gamma^d$-a.e.\ $x$,
\[
 (Q_t^{\mathbb K}F)(x)
 =\int_{\R^d}F\!\left(\bigl(e^{-ts_i}x_i
       +\sqrt{1-e^{-2ts_i}}\,y_i\bigr)_{i=1}^d\right)\dd\gamma^d(y).
\]
To verify the formula, substitute $F(x)=\prod_{i=1}^d\mathrm{He}_{k_i}(x_i)$,
with $k_1,\ldots,k_d\in\mathbb Z_{\geq0}$, into the right-hand side.
Since $\gamma^d$ is a product measure, the one-dimensional Mehler formula
\cite[Section~2.7.1, Eq.~(2.7.3), p.~104]{bakry-gentil-ledoux2014},
applied at time $ts_i$ in coordinate $i$, gives
\[
 \prod_{i=1}^d e^{-ts_i k_i}\mathrm{He}_{k_i}(x_i)
 = e^{-tq}F(x),\qquad q=\sum_{i=1}^d s_i k_i.
\]
Each $\mathrm{He}_{k_i}(X_i)$ equals
$I_{k_i}^{E^{\mathbb K}}(e_i^{\otimes k_i})$.  Since the $e_i$ are
orthonormal, all contractions between distinct directions vanish in
\eqref{eq:fock-wiener-product}.  Thus $F(X)$ has physical weight $q$,
and $Q_t^{\mathbb K}F=e^{-tq}F$ as well.
These Hermite products span a dense subspace of $L^2(\gamma^d)$.
If $Y$ is an independent copy of $X$, the vector
$\bigl(e^{-ts_i}X_i+\sqrt{1-e^{-2ts_i}}\,Y_i\bigr)_{i=1}^d$
again has law $\gamma^d$.  Jensen's inequality therefore bounds the
$L^2(\gamma^d)$ norm of the integral by $\norm F_{L^2(\gamma^d)}$,
so the formula extends by density.

The integral preserves constants and positivity and is contractive on
cylinder functions in every $L^p$, $1\leq p\leq\infty$.
For $1\leq p<\infty$, the contraction extends to all of $L^p$
since cylinder functions are dense in $L^p$.
The adjoint of the $L^1$ contraction is a contraction on
$L^\infty$ and agrees there with $Q_t^{\mathbb K}$ by symmetry on $L^2$.

Given a Hilbert space $H$ and a contraction $C\colon H\to H$
(i.e., $\norm{C}_{\mathrm{op}}\leq1$), the \emph{second quantization} of $C$
is the operator $\Gamma(C)$ on the symmetric Fock space over $H$ that
fixes constants and satisfies
\[
 \Gamma(C)(h_1\odot\cdots\odot h_m)=(Ch_1)\odot\cdots\odot(Ch_m).
\]
In our setting, define $C_t$ on $E^{\mathbb K}$ by $C_t h=e^{-ts}h$ for
$h\in E_s^{\mathbb K}$.  If $h_j\in E_{s_j}^{\mathbb K}$ for
$1\leq j\leq m$ and $q=\sum_{j=1}^m s_j$, then
\[
 \Gamma(C_t)(h_1\odot\cdots\odot h_m)
 =(e^{-ts_1}h_1)\odot\cdots\odot(e^{-ts_m}h_m)
 =e^{-tq}(h_1\odot\cdots\odot h_m).
\]
Since $q$ is the physical weight of this tensor, $\Gamma(C_t)$ agrees with $Q_t^{\mathbb K}$ on every weight sector under the
Wiener--It\^o identification \eqref{eq:wiener-ito-unitary}.
For $t\geq0$ and $1<p\leq q<\infty$ with $q-1\leq(p-1)e^{2t}$,
the bound $s\geq1$ gives
\[
 \norm{C_t}_{\mathrm{op}}\leq e^{-t}\leq\sqrt{\frac{p-1}{q-1}}.
\]
Gaussian hypercontractivity \cite[Theorem~5.1]{JansonGaussian}
therefore implies that every
$F\in L^p(\Omega,\mathcal F^{\mathbb K},\mathbb P)$ satisfies
\begin{equation}\label{eq:gaussian-hypercontractivity}
 \norm{Q_t^{\mathbb K}F}_q\leq\norm F_p.
\end{equation}

Whenever closed subspaces $E_s\subset E_s^{\mathbb K}$ are given, put
\[
 E:=\widehat{\bigoplus}_{s\geq1}E_s\subset E^{\mathbb K},
 \qquad
 \mathcal F_E:=\overline{\sigma(W(h)\mid h\in E)}^{\mathbb P},
 \qquad W_E:=W|_E.
\]
Here the overline denotes completion with respect to $\mathbb P$, obtained by
adjoining all subsets of sets of $\mathbb P$-measure zero in
$\sigma(W(h)\mid h\in E)$.
The Wiener--It\^o unitary identifies $\mathcal W(E)$ with
$L^2(\Omega,\mathcal F_E,\mathbb P;\R)$ as a closed subspace of
$\mathcal W(E^{\mathbb K})$.  It is invariant under the weighted generator
and semigroup.  Define
\begin{equation}\label{eq:restricted-weighted-semigroup}
 \mathcal A_{\mathrm w}^{\mathbb K,E}
 \coloneqq\mathcal A_{\mathrm w}^{\mathbb K}|_{\mathcal W(E)},
 \qquad
 Q_t^{\mathbb K,E}
 \coloneqq e^{-t\mathcal A_{\mathrm w}^{\mathbb K,E}}
 =Q_t^{\mathbb K}|_{\mathcal W(E)}.
\end{equation}
Here
$\operatorname{Dom}(\mathcal A_{\mathrm w}^{\mathbb K,E})
=\mathcal W(E)\cap
\operatorname{Dom}(\mathcal A_{\mathrm w}^{\mathbb K})$.
We suppress $E$ from this notation only in statements made entirely inside
the fixed restricted Gaussian space.  For $t\geq0$ and $1\leq p\leq\infty$, the $L^p$-contractivity
of the heat semigroup $Q_t^{\mathbb K}$ gives
\[
 \norm{Q_t^{\mathbb K,E}F}_p\leq\norm F_p
 \qquad(F\in L^p(\Omega,\mathcal F_E,\mathbb P)).
\]
For $1\leq p<2$, we extend $Q_t^{\mathbb K,E}$ from bounded
$\mathcal F_E$-measurable functions by $L^p$-continuity.
The hypercontractive estimate \eqref{eq:gaussian-hypercontractivity}
also holds for $Q_t^{\mathbb K,E}$ with the same exponents.

\begin{lemma}\label{lem:heat-tail}
Let $n\geq4$.  If $q\in\mathbb Z_{\geq0}$ satisfies $n>2q$ and
$f\in L^2(G_{\mathbb K}(n),\mu_{G_{\mathbb K}(n)};\R)$, then, for every $t\geq0$,
\[
 \norm{\operatorname{pr}_{n,q}^{\mathrm{phys},\mathbb K}P_{\mathbb K,n,t}f
 -e^{-tq}\operatorname{pr}_{n,q}^{\mathrm{phys},\mathbb K}f}_2
 \leq\frac{3tq^2}{n}\norm{\operatorname{pr}_{n,q}^{\mathrm{phys},\mathbb K}f}_2.
\]
For every fixed $n\geq4$, $t>0$, $D\in\mathbb Z_{\geq0}$, and $R\geq0$, if
$b_n\in L^\infty(G_{\mathbb K}(n),\mu_{G_{\mathbb K}(n)};\R)$ satisfies
$\abs{b_n}\leq R$ a.e., set
$u_{n,t}:=P_{\mathbb K,n,t}b_n$ and
$u_{n,t}^{(D)}:=\operatorname{pr}_{n,\leq D}^{\mathrm{phys},\mathbb K}u_{n,t}$.
Then
\[
 \norm{u_{n,t}-u_{n,t}^{(D)}}_{1+e^{t/4}}
 \leq Re^{-t(D+1)/4}.
\]
Moreover, for every $B\in\mathcal W(E^{\mathbb K})$ with $\norm B_2\leq R$,
\[
 \norm{Q_t^{\mathbb K}B-\Pi_{\leq D}^{\mathbb K}Q_t^{\mathbb K}B}_{1+e^{t/4}}
 \leq Re^{-t(D+1)/2}.
\]
\end{lemma}

\begin{proof}
Substituting \Cref{eq:casimir-fixed-degree} and
$\abs{e^{-tx}-e^{-ty}}\leq t\abs{x-y}$ into the exact sum
\Cref{eq:fixed-degree-heat-spectral-sum} and taking square roots gives the
first estimate.

To estimate $u_{n,t}-u_{n,t}^{(D)}$, fix $n,t,D,R$ and $b_n$ as in the statement.
By \Cref{prop:peter-weyl-casimir-bridge}, the projection
$\operatorname{pr}_{n,\leq D}^{\mathrm{phys},\mathbb K}$ commutes with
$P_{\mathbb K,n,t/2}$.  Splitting the heat time in half therefore gives
\[
 u_{n,t}-u_{n,t}^{(D)}
 =P_{\mathbb K,n,t/2}
  \bigl(I-\operatorname{pr}_{n,\leq D}^{\mathrm{phys},\mathbb K}\bigr)
  P_{\mathbb K,n,t/2}b_n.
\]
If $b_{n,q}$ is the physical-degree-$q$ part of $b_n$, then \Cref{prop:casimir-degree} and
$\alpha_{\mathbb K,n}(\pi)\geq\deg_{\mathbb K,n}(\pi)/2$ in
\Cref{eq:heat-tail-spectral-sum} give
\[
 \norm{(I-\operatorname{pr}_{n,\leq D}^{\mathrm{phys},\mathbb K})
 P_{\mathbb K,n,t/2}b_n}_2^2
 \leq\sum_{q>D}e^{-tq/2}\norm{b_{n,q}}_2^2
 \leq R^2e^{-t(D+1)/2}.
\]
By \Cref{prop:group-hypercontractivity-gradient}(1), the outer factor
$P_{\mathbb K,n,t/2}$ maps $L^2$ contractively into $L^{1+e^{t/4}}$.
Taking the square root of the preceding bound now gives the first tail estimate.

We next estimate $(I-\Pi_{\leq D}^{\mathbb K})Q_t^{\mathbb K}B$.
Set $F_D:=(I-\Pi_{\leq D}^{\mathbb K})Q_{t/2}^{\mathbb K}B$.
Since $Q_{t/2}^{\mathbb K}$ acts by $e^{-tk/2}$ on weight $k$,
orthogonality of the weight spaces gives
\[
 \norm{F_D}_2^2
 =\sum_{k=D+1}^{\infty}e^{-tk}\norm{\Pi_k^{\mathbb K}B}_2^2
 \leq R^2e^{-t(D+1)}.
\]
The same scalar action shows that $Q_{t/2}^{\mathbb K}$ commutes with
$\Pi_{\leq D}^{\mathbb K}$.  Thus the semigroup law gives
$Q_{t/2}^{\mathbb K}F_D=(I-\Pi_{\leq D}^{\mathbb K})Q_t^{\mathbb K}B$.
At time $t/2$, the exponents $p=2$ and $q=1+e^t$ satisfy
$q-1=(p-1)e^{2(t/2)}$, so \eqref{eq:gaussian-hypercontractivity}
gives $\norm{Q_{t/2}^{\mathbb K}F_D}_{1+e^t}\leq\norm{F_D}_2$.
Since $\mathbb P$ is a probability measure and $1+e^{t/4}\leq1+e^t$, we obtain
\[
 \begin{aligned}
 \norm{(I-\Pi_{\leq D}^{\mathbb K})Q_t^{\mathbb K}B}_{1+e^{t/4}}
 &=\norm{Q_{t/2}^{\mathbb K}F_D}_{1+e^{t/4}}\\
 &\leq\norm{Q_{t/2}^{\mathbb K}F_D}_{1+e^t}
 \leq\norm{F_D}_2\leq Re^{-t(D+1)/2}.
 \end{aligned}
\]
This completes the proof.
\end{proof}

By \Cref{lem:heat-tail}, for fixed $t>0$ and a fixed bound on the
inputs, the physical-degree truncation errors tend to zero
in $L^{1+e^{t/4}}$, uniformly in $n$, as $D\to\infty$.
At every fixed cutoff, \Cref{lem:ordinary-product-recovery} shows that the
Fock representative of the product of two approximating sequences is
the product of their Fock representatives.
Together these estimates yield mixed moments and hence joint distributions
for the heat-regularized functions
$u_{n,t}=P_{\mathbb K,n,t}b_n$.

\begin{lemma}\label{lem:bounded-multiplier-transfer}
Let $t>0$ and $R\geq0$.  For each $n\in I$, let
$b_n\in L^\infty(G_{\mathbb K}(n),\mu_{G_{\mathbb K}(n)};\R)$ satisfy
$\abs{b_n}\leq R$ a.e., and set $u_{n,t}:=P_{\mathbb K,n,t}b_n$.
Let $B$ be the Fock representative of $\{b_n\}_{n\in I}$ defined in
\eqref{eq:general-fock-representative}, and set
$H:=Q_t^{\mathbb K}B$.  Then $H$ is the Fock representative of
$\{u_{n,t}\}_{n\in I}$ and satisfies
\begin{equation}\label{eq:bounded-fock-image}
 \abs H\leq R\quad\text{a.e.}
\end{equation}
\end{lemma}

The proof is given in \Cref{app:semigroup-domain}.

\begin{definition}[Transportable pair]\label{def:transportable-pair}
Let $\{w_n\}_{n\in I}$ be uniformly bounded in
$L^2(G_{\mathbb K}(n),\mu_{G_{\mathbb K}(n)};\R)$ and let
$W_0\in\mathcal W(E^{\mathbb K})$.  The pair $(\{w_n\}_{n\in I},W_0)$ is
a \emph{transportable pair} if, for every $\delta>0$, there are an integer
$D\geq0$ and functions $a_n\in L^2(G_{\mathbb K}(n),\mu_{G_{\mathbb K}(n)};\R)$,
$n\in I$, each of physical degree at most $D$, such that
$\sup_{n\in I}\norm{a_n}_2<\infty$ and
\begin{equation}\label{eq:transportable-approximation}
 \lim_{\mathcal U}\norm{w_n-a_n}_2+\norm{W_0-A}_2<\delta,
\end{equation}
where $A$ is the Fock representative of $\{a_n\}_{n\in I}$.
\end{definition}

For a transportable pair, $W_0$ is the Fock representative of
$\{w_n\}_{n\in I}$.  Indeed, denote that representative by $B_w$.
Given $\delta>0$, choose $\{a_n\}_{n\in I}$ and $A$ as in
\eqref{eq:transportable-approximation}.  By linearity, $B_w-A$ is the
representative of $\{w_n-a_n\}_{n\in I}$.  Hence \eqref{eq:general-fock-representative}
gives
\[
 \norm{B_w-W_0}_2\leq\norm{B_w-A}_2+\norm{A-W_0}_2
 \leq\lim_{\mathcal U}\norm{w_n-a_n}_2+\norm{A-W_0}_2<\delta.
\]
Since $\delta>0$ was arbitrary, $B_w=W_0$.

Let $v_n:G_{\mathbb K}(n)\to\R$ be measurable for each $n\in I$, and let
$H\in\mathcal W(E^{\mathbb K})$.  We call $(\{v_n\}_{n\in I},H)$ a
\emph{bounded heat-packet pair} if there exist $t>0$, $R\geq0$, and
functions $b_n\in L^\infty(G_{\mathbb K}(n),\mu_{G_{\mathbb K}(n)};\R)$
with $|b_n|\leq R$ a.e.\ for each $n\in I$ such that
\[
 v_n=P_{\mathbb K,n,t}b_n\quad(n\in I),\qquad H=Q_t^{\mathbb K}B,
\]
where $B$ is the Fock representative of $\{b_n\}_{n\in I}$.
We then write $u_{n,t}:=v_n$ and
$u_{n,t}^{(D)}:=\operatorname{pr}_{n,\leq D}^{\mathrm{phys},\mathbb K}v_n$
for integers $D\geq0$.

\begin{lemma}\label{lem:transportable-operations}
The following assertions hold.
\begin{enumerate}[font=\upshape]
 \item Every bounded heat-packet pair $(\{u_{n,t}\},H)$ is transportable,
 and $|H|\leq R$ a.e., with the bound $R$ in its definition.
 \item If $(\{w_n\}_{n\in I},W_0)$ is transportable and $(\{u_{n,t}\},H)$ is a
 bounded heat-packet pair, then
 $(\{u_{n,t}w_n\},HW_0)$ is transportable.
 \item If $(\{w_n\}_{n\in I},W_0)$ is transportable and $r\geq0$, then
 $(\{P_{\mathbb K,n,r}w_n\},Q_r^{\mathbb K}W_0)$ is transportable.
 If in addition $\abs{w_n}\leq S$ a.e.\ and $r>0$, then this
 is a bounded heat-packet pair with input sequence $\{w_n\}_{n\in I}$.
\end{enumerate}
For every transportable pair,
\begin{equation}\label{eq:transportable-expectation}
 \lim_{\mathcal U}\int_{G_{\mathbb K}(n)} w_n\,\dd\mu_{G_{\mathbb K}(n)}=\E_{\mathbb P}W_0.
\end{equation}
\end{lemma}

The proof is given in \Cref{app:semigroup-domain}.

\begin{theorem}\label{thm:heat-packet-compactness}
For $\ell\in\N$, let
\[
 \begin{aligned}
 u_{n,\ell}&:=P_{\mathbb K,n,t_\ell}b_{n,\ell},
 \qquad b_{n,\ell} \in
 L^\infty(G_{\mathbb K}(n),\mu_{G_{\mathbb K}(n)};\R),\\
 \abs{b_{n,\ell}}&\leq R_\ell\quad\text{a.e.},
 \qquad\quad t_\ell>0,
 \end{aligned}
\]
be a countable family.  Let $I\subset\N$ index any increasing
subsequence. Choose a free ultrafilter $\mathcal U$ on $I$ and form the
spaces $E_s^{\mathbb K}$ for this choice of $(I,\mathcal U)$.
For each $\ell\in\N$, let $B_\ell$ be the Fock representative of
$\{b_{n,\ell}\}_{n\in I}$.  Then $\norm{B_\ell}_2\leq R_\ell$.
There are closed separable subspaces $E_s\subset E_s^{\mathbb K}$ for $s\geq1$
such that $B_\ell\in\mathcal W(E)$ for every $\ell$, where
$E:=\widehat{\bigoplus}_{s\geq1}E_s$.  Set
$H_\ell:=Q_{t_\ell}^{\mathbb K,E}B_\ell$.
Then $\abs{H_\ell}\leq R_\ell$ a.e.  There is a further increasing
subsequence along which every finite subfamily of the variables
\[
 u_{n,\ell},\qquad
 u_{n,\ell}^2,\qquad
 P_{\mathbb K,n,\varepsilon}u_{n,\ell},\qquad
 P_{\mathbb K,n,\varepsilon}(u_{n,\ell}^2),\qquad
 (P_{\mathbb K,n,\varepsilon}u_{n,\ell})^2,
 \qquad \varepsilon\in\mathbb Q_{>0},
\]
converges jointly in distribution to the corresponding variables
\[
 H_\ell,\qquad
 H_\ell^2,\qquad
 Q_\varepsilon^{\mathbb K,E}H_\ell,\qquad
 Q_\varepsilon^{\mathbb K,E}(H_\ell^2),\qquad
 (Q_\varepsilon^{\mathbb K,E}H_\ell)^2.
\]
\end{theorem}

\begin{proof}
For each $\ell$, \eqref{eq:general-fock-representative} gives
$\norm{B_\ell}_2\leq\lim_{\mathcal U}\norm{b_{n,\ell}}_2\leq R_\ell$.
Put $B_{\ell,q}:=\Pi_q^{\mathbb K}B_\ell$ for $q\geq0$.

We now construct a single separable space $E$ for all $\ell$.
For $q\geq1$, symmetric tensors whose factors have weights adding up to $q$
span a dense subspace of $\mathcal W_q(E^{\mathbb K})$
by \eqref{eq:weighted-fock-sector}.  Thus, for each $\ell\in\N$ and
each pair of integers $q,m\geq1$, we can choose a finite sum
\[
 S_{\ell,q,m}:=\sum_{a=1}^{N} c_a
   (h_{a,1}\odot\cdots\odot h_{a,r_a}),
 \qquad \norm{B_{\ell,q}-S_{\ell,q,m}}_2<2^{-m}.
\]
For each triple $(\ell,q,m)$, $N$ is the number of summands, and the
$a$th summand has coefficient $c_a\in\R$ and $r_a$ factors.
These factors satisfy $h_{a,j}\in E_{s_{a,j}}^{\mathbb K}$
for $1\leq j\leq r_a$, where the positive integer weights satisfy
$\sum_{j=1}^{r_a}s_{a,j}=q$.

For $s\geq1$, let $D_s$ be the set of all factors $h_{a,j}$ of weight
$s_{a,j}=s$ occurring in these sums as $\ell,q,m$ vary.  There are
countably many triples $(\ell,q,m)$, and each sum uses only finitely many
factors.  Hence $D_s$ is countable.  Set
\[
 E_s:=\overline{\operatorname{span}}\,D_s\subset E_s^{\mathbb K},
 \qquad E:=\widehat{\bigoplus}_{s=1}^{\infty}E_s\subset E^{\mathbb K}.
\]
Each $E_s$ is closed and separable, so $E$ is a closed separable subspace
of $E^{\mathbb K}$.

Every factor $h_{a,j}$ now belongs to $E_{s_{a,j}}$.  Since the weights
in each summand add up to $q$, we have $S_{\ell,q,m}\in\mathcal W_q(E)$.
For fixed $\ell$ and $q\geq1$, the error bound gives
$S_{\ell,q,m}\to B_{\ell,q}$ in norm as $m\to\infty$.
The subspace $\mathcal W_q(E)$ is closed, so $B_{\ell,q}\in\mathcal W_q(E)$.
For $q=0$ this inclusion also holds, since $\mathcal W_0(E)=
\mathcal W_0(E^{\mathbb K})=\R$.  Taking the orthogonal sum gives
$B_\ell=\sum_{q=0}^{\infty}B_{\ell,q}\in\mathcal W(E)$ for every $\ell$.
By \eqref{eq:restricted-weighted-semigroup},
\[
 H_\ell=Q_{t_\ell}^{\mathbb K,E}B_\ell
       =Q_{t_\ell}^{\mathbb K}B_\ell.
\]
Applying \Cref{lem:bounded-multiplier-transfer} to
$\{b_{n,\ell}\}_{n\in I}$ gives $\abs{H_\ell}\leq R_\ell$ a.e.

For each $\ell$, the pair $(\{u_{n,\ell}\},H_\ell)$ is a bounded
heat-packet pair by construction.  In particular, it is transportable
by \Cref{lem:transportable-operations}(1).  Applying part~(2) with both inputs equal to
this pair shows that $(\{u_{n,\ell}^2\},H_\ell^2)$ is
transportable.  Here
$|u_{n,\ell}|\leq R_\ell$ and $|H_\ell|\leq R_\ell$
a.e.

Fix $\varepsilon\in\mathbb Q_{>0}$.  Apply \Cref{lem:transportable-operations}(3)
with $r=\varepsilon$, first to $(\{u_{n,\ell}\},H_\ell)$ using
$\abs{u_{n,\ell}}\leq R_\ell$ a.e., and then to
$(\{u_{n,\ell}^2\},H_\ell^2)$ using $0\leq u_{n,\ell}^2\leq R_\ell^2$ a.e.
This gives the following bounded heat-packet pairs:
\[
 \bigl(\{P_{\mathbb K,n,\varepsilon}u_{n,\ell}\},
       Q_\varepsilon^{\mathbb K,E}H_\ell\bigr),\qquad
 \bigl(\{P_{\mathbb K,n,\varepsilon}(u_{n,\ell}^2)\},
       Q_\varepsilon^{\mathbb K,E}(H_\ell^2)\bigr).
\]
Here the restricted Gaussian semigroup agrees with
$Q_\varepsilon^{\mathbb K}$ on $\mathcal W(E)$.
The following three sequences of functions
\[
 \{u_{n,\ell}\}_{n\in I},\qquad
 \{P_{\mathbb K,n,\varepsilon}u_{n,\ell}\}_{n\in I},\qquad
 \{P_{\mathbb K,n,\varepsilon}(u_{n,\ell}^2)\}_{n\in I}
\]
form bounded heat-packet pairs with $H_\ell$, $Q_\varepsilon^{\mathbb K,E}H_\ell$, and
$Q_\varepsilon^{\mathbb K,E}(H_\ell^2)$, respectively.

Every mixed monomial in the five types of variables in the theorem
is a product of these three types.  For example, for
$a,b,c,d,e\in\mathbb Z_{\geq0}$ and fixed $\ell,\varepsilon$, the monomial
on $G_{\mathbb K}(n)$ is
\[
 u_{n,\ell}^{\,a+2b}
 (P_{\mathbb K,n,\varepsilon}u_{n,\ell})^{c+2e}
 \cdot
 \bigl(P_{\mathbb K,n,\varepsilon}(u_{n,\ell}^2)\bigr)^d.
\]
The corresponding monomial on $\Omega$ is
\[
 H_\ell^{\,a+2b}
 (Q_\varepsilon^{\mathbb K,E}H_\ell)^{c+2e}
 \bigl(Q_\varepsilon^{\mathbb K,E}(H_\ell^2)\bigr)^d.
\]
The same factorization applies to a monomial involving finitely many
different $\ell$ and $\varepsilon$.  For a nonconstant monomial,
starting from one bounded
heat-packet pair and repeatedly applying
\Cref{lem:transportable-operations}(2) shows that each such product
pair is transportable.  Therefore
\Cref{eq:transportable-expectation} gives the convergence of every
mixed moment along $\mathcal U$; the constant monomial is immediate.

Fix $m\geq1$ variables on the group side of the theorem, with indices
$\ell_1,\ldots,\ell_m$.  Let $\nu_n$ be their joint law under normalized Haar measure
on $G_{\mathbb K}(n)$ and $\nu$ the joint law of the corresponding
variables on $(\Omega,\mathcal F_E,\mathbb P)$.  Set
\[
 M:=\max_{1\leq k\leq m}\max\{R_{\ell_k},R_{\ell_k}^2\},
 \qquad K:=[-M,M]^m.
\]
The $k$th variable on either space has absolute value at most
$\max\{R_{\ell_k},R_{\ell_k}^2\}$ a.e.  Thus $\nu_n(K)=\nu(K)=1$ for every $n\in I$.
Convergence of the mixed moments gives
$\lim_{\mathcal U}\int_K p\,\dd\nu_n=\int_K p\,\dd\nu$ for every polynomial $p$.
Every $f\in C(K)$ can be approximated uniformly on $K$ by polynomials,
and replacing $f$ by $p$ in either integral changes it by at most
$\sup_{x\in K}|f(x)-p(x)|$.  Hence $\nu_n$ converges weakly to $\nu$
along $\mathcal U$.

We now extract a single subsequence along which every finite family
converges jointly in distribution.  The variables listed in the theorem
form a countable family since there are five types, $\ell\in\N$, and
$\varepsilon\in\mathbb Q_{>0}$.  Each monomial uses finitely many of
these variables with nonnegative integer exponents, so we can enumerate
all such monomials by $i\in\N$.  Let $M_{n,i}$ and $M_i$ denote the
$i$th monomial evaluated at the variables on $G_{\mathbb K}(n)$ and at
their counterparts on $\Omega$, respectively.  Set
\[
 e_{n,i}:=\bigl|\E_{G_{\mathbb K}(n)}M_{n,i}
                 -\E_{\mathbb P}M_i\bigr|.
\]
By the convergence of each mixed moment along $\mathcal U$, we have
$\lim_{\mathcal U}e_{n,i}=0$ for every $i\in\N$.  Thus for fixed $j\geq1$ each set
$\{n\in I\mid e_{n,i}<1/j\}$, $1\leq i\leq j$, belongs to $\mathcal U$.
An ultrafilter is closed under finite intersections, so
\[
 I_j:=\bigcap_{i=1}^j\{n\in I\mid e_{n,i}<1/j\}
\]
belongs to $\mathcal U$.  It is infinite because $\mathcal U$ is free.
Choose $n_1\in I_1$ and, for $j\ge2$, choose
$n_j\in I_j$ with $n_j>n_{j-1}$.  For every fixed $i$,
$e_{n_j,i}<1/j$ when $j\ge i$.
Thus, for any fixed finite family, all its mixed moments converge along
$\{n_j\}_{j\geq1}$.  Uniform polynomial approximation on the cube $K$
for that family gives $\nu_{n_j}\Rightarrow\nu$ as $j\to\infty$.
This completes the proof.
\end{proof}

\subsection{Gradient transfer and Gaussian absorption}\label{sec:gradient-transfer}

Pointwise gradients on the varying group spaces cannot be compared
directly with those on the Gaussian space.  We instead transfer
gradient bounds through the normalized semigroup variance
$\bigl(T_\varepsilon(f^2)-(T_\varepsilon f)^2\bigr)/(2\varepsilon)$,
where $f$ is bounded, $\varepsilon>0$, and $T$ is the corresponding
group or Gaussian semigroup.
We then use \Cref{thm:gaussian-absorption} to realize the limiting laws
as Gaussian measurements.

To compare Malliavin derivatives for a Gaussian process and its restriction
to a closed graded subspace, take closed subspaces $E_s\subset V_s\subset E_s^{\mathbb K}$
for each $s\geq1$.  Put $V:=\widehat{\bigoplus}_{s\geq1}V_s$ and
$E:=\widehat{\bigoplus}_{s\geq1}E_s$.  The ambient process is
$W_V:=W|_V$, with completed Gaussian $\sigma$-algebra $\mathcal F_V$.
Write
\[
 P_s^{\mathrm{amb}}\colon V\to V_s,
 \qquad
 P_s^E\colon E\to E_s
\]
for the two orthogonal projections and
$\jmath_s\colon E_s\hookrightarrow V_s$ for the inclusion.
For $h_1,\ldots,h_k\in V$ and a smooth function
$\phi\colon\R^k\to\R$ with bounded derivatives, consider the cylinder
function $H:=\phi(W_V(h_1),\ldots,W_V(h_k))$ and define the $V_s$-component
of its Malliavin derivative by
\[
 D_s^{\mathrm{amb}}H
 \coloneqq\sum_{i=1}^k\partial_i\phi(W_V(h_1),\ldots,W_V(h_k))
 P_s^{\mathrm{amb}}h_i.
\]
Its closure is a closed operator
\[
 D_s^{\mathrm{amb}}\colon\operatorname{Dom}(D_s^{\mathrm{amb}})
 \subset L^2(\Omega,\mathcal F_V,\mathbb P;\R)
 \longrightarrow L^2(\Omega,\mathcal F_V,\mathbb P;V_s).
\]
Set $W_E:=W|_E$.  For $h_1,\ldots,h_k\in E$, put
$X:=(W_E(h_1),\ldots,W_E(h_k))$ and $H:=\phi(X)$.
The \emph{Malliavin derivative of $H$ with respect to $W_E$} is
$DH=\sum_{i=1}^k\partial_i\phi(X)h_i$.
We define the \emph{$E_s$-component of the Malliavin derivative} by
\[
 D_s^EH\coloneqq P_s^E(DH)
 =\sum_{i=1}^k\partial_i\phi(X)P_s^Eh_i.
\]
This operator is closable.  We denote its closure by the same symbol $D_s^E$.
\[
 D_s^E\colon\operatorname{Dom}(D_s^E)
 \subset L^2(\Omega,\mathcal F_E,\mathbb P;\R)
 \longrightarrow L^2(\Omega,\mathcal F_E,\mathbb P;E_s).
\]
For any closed real subspace $E\subset V$, let $\mathcal F_E$ be the
$\mathbb P$-completion of $\sigma(W_V(h)\mid h\in E)$, and let
$P_E^{\mathrm{amb}}\colon V\to E$ be the orthogonal projection.
For $m\geq1$, $(P_E^{\mathrm{amb}})^{\otimes m}$ commutes with
permutations of the tensor factors.  It therefore maps
$V^{\odot m}$ into $E^{\odot m}$.  We write its restriction as
$(P_E^{\mathrm{amb}})^{\odot m}$.  In the formula below, the canonical
inclusion $E^{\odot m}\hookrightarrow V^{\odot m}$ is understood
before applying $I_m^V$.  For $m=0$, set
$(P_E^{\mathrm{amb}})^{\odot0}:=I_{\R}$.  For every nonnegative integer
$m$ and every $T\in V^{\odot m}$, Gaussian second quantization
\cite[Theorem~4.9]{JansonGaussian} gives the following formula for the
conditional expectation onto $\mathcal F_E$:
\begin{equation}\label{eq:closed-subspace-chaos-projection}
 \E[I_m^V(T)\mid\mathcal F_E]
 =I_m^V\bigl((P_E^{\mathrm{amb}})^{\odot m}T\bigr).
\end{equation}

\begin{lemma}
\label{lem:closed-subspace-derivative}
For the closed graded subspace $E\subset V$ and every $s\geq1$,
\begin{equation}\label{eq:ambient-restricted-derivative}
 \operatorname{Dom}(D_s^E)
 =\mathcal W(E)\cap\operatorname{Dom}(D_s^{\mathrm{amb}}),
 \qquad
 D_s^{\mathrm{amb}}H=\jmath_sD_s^EH
\end{equation}
for every $H\in\operatorname{Dom}(D_s^E)$.  Polynomials in finitely many Gaussian
coordinates $W_E(h)$, $h\in E$, are dense in $\operatorname{Dom}(D_s^E)$
for the graph norm.
\end{lemma}

The proof is given in \Cref{app:semigroup-domain}.

We first define the weighted and unweighted carr\'es du champ for
polynomials $H$ in finitely many coordinates $W_E(h)$, each with
$h\in E_s$ for some $s\geq1$.  For these polynomials set
\[
 \mathscr C_{\mathrm w}^{\mathbb K}(H)
 :=\sum_{s\geq1}s\norm{D_s^EH}_{E_s}^2,
 \qquad
 \mathscr C_0^{\mathbb K}(H)
 :=\sum_{s\geq1}\norm{D_s^EH}_{E_s}^2.
\]
Only finitely many terms are nonzero.  To compute the sums, choose orthonormal
directions $e_1,\ldots,e_d$ with $e_i\in E_{s_i}$, and put
$x_i=W_E(e_i)$.  The $x_i$ are independent standard Gaussian variables.
In each coordinate, \eqref{eq:wiener-isometry-general} gives the squared
norm $k!$ of $\mathrm{He}_k(x_i)$, and distinct orders are orthogonal.
By independence, the products
\[
 H_\alpha(x)=\prod_{i=1}^d
 \frac{\mathrm{He}_{\alpha_i}(x_i)}{\sqrt{\alpha_i!}},
 \qquad \alpha\in\mathbb Z_{\geq0}^d,
\]
are orthonormal.  Let $\mathbf 1_i$ be the multi-index with a one in
position $i$ and zeros elsewhere.  Differentiating in the directions
of weight $s$ gives
\[
 D_s^E H_\alpha
 =\sum_{\substack{1\leq i\leq d\\s_i=s,\ \alpha_i>0}}
    \sqrt{\alpha_i}\,H_{\alpha-\mathbf 1_i}e_i .
\]
Since the $e_i$ are orthonormal and every $H_{\alpha-\mathbf 1_i}$ in
this sum has $L^2$ norm one, $\E\norm{D_s^E H_\alpha}_{E_s}^2
=\sum_{1\leq i\leq d,\,s_i=s}\alpha_i$, the occupation number $m_s$ of this product.
For fixed $i$, distinct products with $\alpha_i>0$ remain orthogonal
after differentiation.  Hence for any linear combination $H$ of these
products with the same occupation numbers $\{m_s\}_{s\geq1}$,
\[
 \E\norm{D_s^EH}_{E_s}^2=m_s\norm{H}_2^2=\ip{\mathcal N_sH}{H},
 \qquad
 \sum_{s\geq1}s\E\norm{D_s^EH}_{E_s}^2
 =\Bigl(\sum_{s\geq1}sm_s\Bigr)\norm H_2^2.
\]
Summing over the orthogonal Hermite products in a polynomial $F$ gives
\[
 \sum_{s\geq1}s\norm{D_s^EF}_2^2
 =\sum_{q\geq0}q\norm{\Pi_q^{\mathbb K}F}_2^2
 =\norm{(\mathcal A_{\mathrm w}^{\mathbb K,E})^{1/2}F}_2^2.
\]
Set $A:=\mathcal A_{\mathrm w}^{\mathbb K,E}$ in this calculation.
Since $A$ acts by $q$ on weight $q$, its form domain is
\[
 \operatorname{Dom}(A^{1/2})
 =\left\{H\in\mathcal W(E)\mid
 \sum_{q=0}^{\infty}q\norm{\Pi_q^{\mathbb K}H}_2^2<\infty\right\},
\]
and the form norm on this domain satisfies
\[
 \norm{H}_{\mathrm{form},A}^2
 =\sum_{q=0}^{\infty}(1+q)\norm{\Pi_q^{\mathbb K}H}_2^2.
\]
Fix $H\in\operatorname{Dom}(A^{1/2})$ and truncate its expansion
$H=\sum_{q=0}^{\infty}\Pi_q^{\mathbb K}H$.
For each retained $q$, approximate $\Pi_q^{\mathbb K}H$ in $L^2$
by finite linear combinations of Hermite products $H_\alpha$
of total weight $\sum_{i=1}^d s_i\alpha_i=q$,
allowing the finite family of coordinates to vary.
Adding these approximations over the retained weights and using the
formula for $\norm{\cdot}_{\mathrm{form},A}$ gives polynomials $F_j$ with
$\norm{F_j-H}_{\mathrm{form},A}\to0$ as $j\to\infty$.
For each $s\geq1$, the polynomial identity gives
$s\norm{D_s^EF}_2^2\leq\norm{A^{1/2}F}_2^2$.
Applying this bound to $F_j-F_k$ shows that $\{D_s^EF_j\}_{j\geq1}$
is Cauchy in $L^2(\Omega,\mathcal F_E,\mathbb P;E_s)$.
Closedness of $D_s^E$ gives $H\in\operatorname{Dom}(D_s^E)$ and
$D_s^EF_j\to D_s^EH$ for every $s$.

For $H\in\operatorname{Dom}(A^{1/2})$ and $\mathbb P$-a.e.\ $\omega\in\Omega$, define
\[
  \mathscr C_{\mathrm w}^{\mathbb K}(H)(\omega)
  :=\lim_{m\to\infty}\sum_{s=1}^{m}s\,\norm{(D_s^E H)(\omega)}_{E_s}^2,
  \ \ \mathscr C_0^{\mathbb K}(H)(\omega)
  :=\lim_{m\to\infty}\sum_{s=1}^{m}\norm{(D_s^E H)(\omega)}_{E_s}^2.
\]
In both formulas, the partial sums increase with $m$ because each summand
is nonnegative.
The polynomial identity applied to $F_j-F_k$ gives convergence of
$\{\sqrt{s}\,D_s^EF_j\}_{s\geq1}$ in
$\widehat{\bigoplus}_{s\geq1}L^2(\Omega,\mathcal F_E,\mathbb P;E_s)$.
Its limit has components $\sqrt{s}\,D_s^EH$.  Taking norms and using
Tonelli's theorem gives
\[
 \norm{(\mathcal A_{\mathrm w}^{\mathbb K,E})^{1/2}H}_2^2
 =\E\mathscr C_{\mathrm w}^{\mathbb K}(H),
 \qquad
 \mathscr C_0^{\mathbb K}(H)\leq\mathscr C_{\mathrm w}^{\mathbb K}(H).
\]
Taking $V=E^{\mathbb K}$ in \eqref{eq:ambient-restricted-derivative} now
gives $D_s^{\mathrm{amb}}H=\jmath_sD_s^EH$.  Since $\jmath_s$ is an
isometry, the ambient derivatives give the same squared norm a.e.\
in every term of both sums.

Define the semigroup families
\[
 \begin{aligned}
  \mathbf P_{\mathbb K,n}
  &\coloneqq\{P_{\mathbb K,n,r}\}_{r\geq0}
  &&\text{on }L^2(G_{\mathbb K}(n),\mu_{G_{\mathbb K}(n)};\R),\\
  \mathbf Q^{\mathbb K,E}
  &\coloneqq\{Q_r^{\mathbb K,E}\}_{r\geq0}
  &&\text{on }L^2(\Omega,\mathcal F_E,\mathbb P;\R).
 \end{aligned}
\]
For
$\mathbf T\in\{\mathbf P_{\mathbb K,n},\mathbf Q^{\mathbb K,E}\}$,
write $T_r$ for its member at time $r$.
For bounded $f$ and $\varepsilon>0$, set
\[
 \mathscr V_\varepsilon^{\mathbf T}(f)
 \coloneqq\frac{T_\varepsilon(f^2)-(T_\varepsilon f)^2}{2\varepsilon}.
\]
For these two semigroups, \Cref{app:semigroup-domain} records
the variance identity for smooth functions on $G_{\mathbb K}(n)$ and
for bounded functions in the weighted Gaussian form domain.

\begin{theorem}\label{thm:gradient-transfer}
Let $t>0$ and $R\geq0$, and let
$b_n\in L^\infty(G_{\mathbb K}(n),\mu_{G_{\mathbb K}(n)};\R)$ satisfy
$\abs{b_n}\leq R$ a.e., and put
$u_{n,t}:=P_{\mathbb K,n,t}b_n$.  Assume
$\mathscr C_{\mathbb K,n}(u_{n,t})\leq1$ a.e.  Let $E$ and
the further subsequence be as in \Cref{thm:heat-packet-compactness}
for $\{u_{n,t}\}_{n\in I}$, either alone or as a member of a countable
family of sequences.  With the same ultrafilter on $I$, let $B$ be
the Fock representative of $\{b_n\}_{n\in I}$ and set
$H:=Q_t^{\mathbb K,E}B\in\mathcal W(E)$.  Then, along that same further
subsequence and for every
$\varepsilon\in\mathbb Q_{>0}$,
\begin{gather*}
 \mathscr V_{\varepsilon}^{\mathbf P_{\mathbb K,n}}(u_{n,t})
 \Rightarrow \mathscr V_{\varepsilon}^{\mathbf Q^{\mathbb K,E}}(H),\\
 H\in\operatorname{Dom}((\mathcal A_{\mathrm w}^{\mathbb K,E})^{1/2}),
 \qquad \mathscr C_{\mathrm w}^{\mathbb K}(H)\leq1
 \quad\text{a.e.}
\end{gather*}
\end{theorem}

\begin{proof}
For $n\in I$ with $n\geq4$, \Cref{prop:group-hypercontractivity-gradient}(2) gives
\[
 \mathscr C_{\mathbb K,n}(P_{\mathbb K,n,r}u_{n,t})
 \leq e^{-r/2}
 P_{\mathbb K,n,r}\mathscr C_{\mathbb K,n}(u_{n,t})\leq1
 \qquad(r\geq0).
\]
Since $t>0$, $u_{n,t}$ is smooth.  The operator $P_{\mathbb K,n,t}$
is contractive on $L^\infty$, so
\[
 \norm{u_{n,t}}_\infty
 =\norm{P_{\mathbb K,n,t}b_n}_\infty
 \leq\norm{b_n}_\infty\leq R.
\]
Thus \Cref{lem:semigroup-variance} applies and, using the preceding gradient bound,
positivity, and $P_{\mathbb K,n,r}1=1$,
\[
 \mathscr V_{\varepsilon}^{\mathbf P_{\mathbb K,n}}(u_{n,t})
 =\frac1\varepsilon\int_0^\varepsilon
 P_{\mathbb K,n,r}\mathscr C_{\mathbb K,n}
 (P_{\mathbb K,n,\varepsilon-r}u_{n,t})\,\dd r
 \leq1.
\]
Positivity also gives
$0\leq\mathscr V_{\varepsilon}^{\mathbf P_{\mathbb K,n}}(u_{n,t})$.
For rational $\varepsilon>0$, \Cref{thm:heat-packet-compactness} and the
continuous map $(x,y)\mapsto(x-y)/(2\varepsilon)$ give
\[
 \mathscr V_{\varepsilon}^{\mathbf P_{\mathbb K,n}}(u_{n,t})
 \Rightarrow\mathscr V_{\varepsilon}^{\mathbf Q^{\mathbb K,E}}(H).
\]
Thus the limit is also $[0,1]$-valued.  Gaussian invariance gives
$\int_{\Omega} Q_\varepsilon^{\mathbb K,E}F\,\dd\mathbb P=\int_{\Omega} F\,\dd\mathbb P$.
Let $\rho_H$ be the spectral measure of $\mathcal A_{\mathrm w}^{\mathbb K,E}$ at $H$.
Then \eqref{eq:spectral-calculus-form} gives
\[
 \E_{\mathbb P}\mathscr V_\varepsilon^{\mathbf Q^{\mathbb K,E}}(H)
 =\frac{\norm H_2^2-\norm{Q_\varepsilon^{\mathbb K,E}H}_2^2}
 {2\varepsilon}
 =\int_{[0,\infty)}\frac{1-e^{-2\varepsilon\lambda}}{2\varepsilon}
 \,\dd\rho_H(\lambda)\leq1.
\]
Monotone convergence as rational $\varepsilon\downarrow0$ gives
$\int_{[0,\infty)}\lambda\,\dd\rho_H(\lambda)\leq1$, the form-domain assertion.  By
\Cref{lem:variance-time-zero}, the finite-time
variances converge to $\mathscr C_{\mathrm w}^{\mathbb K}(H)$ in $L^1$.
Since every one is at most $1$,
\[
 \E_{\mathbb P}(\mathscr C_{\mathrm w}^{\mathbb K}(H)-1)_+
 \leq\norm{\mathscr C_{\mathrm w}^{\mathbb K}(H)
 -\mathscr V_{\varepsilon}^{\mathbf Q^{\mathbb K,E}}(H)}_1\longrightarrow0.
\]
This proves the pointwise bound.
This completes the proof.
\end{proof}

We write $W^{1,2}(\R^d,\gamma^d)$ for the closure of smooth functions
under the norm
$\bigl(\int_{\R^d}(|F|^2+\norm{\nabla F}_2^2)\,\dd\gamma^d\bigr)^{1/2}$.
Its weak gradient agrees locally with the distributional Euclidean
gradient, because the Gaussian density is positive and bounded away
from zero on compact sets.

\begin{lemma}\label{lem:gaussian-sobolev-lipschitz}
Let $L\geq0$ and $F\in W^{1,2}(\R^d,\gamma^d)$ and suppose that its weak Euclidean
gradient satisfies $\norm{\nabla F}_{\R^d}\leq L$ a.e.  Then
$F$ has an $L$-Lipschitz representative.  If $R\geq0$ and $F$ is essentially valued in
$[-R,R]$, this representative is valued in $[-R,R]$.
\end{lemma}

\begin{proof}
Since the Gaussian density is bounded away from zero on every bounded ball,
$F\in W^{1,2}_{\mathrm{loc}}(\R^d,\mathrm{d}x)$, where $\mathrm{d}x$ denotes
Lebesgue measure.  Convolve locally with
standard mollifiers.  Jensen's inequality preserves the gradient bound, and
integration along line segments makes every mollification $L$-Lipschitz.
Local convergence followed by a diagonal argument gives an $L$-Lipschitz
representative of $F$.  Continuity and the essential range bound give the
last assertion.  This completes the proof.
\end{proof}

\begin{theorem}\label{thm:gaussian-absorption}
Let $E_s\subset E_s^{\mathbb K}$ be closed separable subspaces and
$E:=\widehat{\bigoplus}_{s\geq1}E_s\subset E^{\mathbb K}$.  Use the
restricted isonormal process $W_E$, completed field $\mathcal F_E$, and
weighted generator $\mathcal A_{\mathrm w}^{\mathbb K,E}$ from
\Cref{eq:restricted-weighted-semigroup}.  Let $N\geq1$ and $R>0$.  Suppose
that the measurable map
$H=(H_1,\ldots,H_N)\colon\Omega\to[-R,R]^N$ has
\[
 H_j\in\mathcal W(E)\cap
 \operatorname{Dom}((\mathcal A_{\mathrm w}^{\mathbb K,E})^{1/2})
\]
for every $j$ and
$\mathscr C_{\mathrm w}^{\mathbb K}(H_j)\leq1$ a.e.  Then
\[
 H_*\mathbb P\in\Meas(\Gamma^\infty;N,R).
\]
\end{theorem}

\begin{proof}
Choose increasing finite-dimensional graded subspaces
\[
 E^{(k)}:=\bigoplus_{s\geq1}E_s^{(k)},
 \qquad E_s^{(k)}\subset E_s,
\]
whose union is dense in $E$, and let $\mathcal F_k$ be the
$\mathbb P$-completion of
$\sigma(W_E(h)\mid h\in E^{(k)})$.
Since $\bigcup_{k=1}^{\infty}E^{(k)}$ is dense in $E$ and
$h\mapsto W_E(h)$ is continuous in $L^2$, the increasing $\sigma$-algebras
$\mathcal F_k$ generate $\mathcal F_E$ up to $\mathbb P$-null sets.
For each $1\leq j\leq N$, set $H_j^{(k)}:=\E[H_j\mid\mathcal F_k]$.
Varadhan's convergence theorem for conditional expectations
\cite[Theorem~5.5]{Varadhan2001}, applied with $p=2$, gives
$\norm{H_j^{(k)}-H_j}_2\longrightarrow 0$ as $k\to\infty$.
Moreover, $\abs{H_j}\leq R$ implies
$\abs{H_j^{(k)}}\leq\E[\abs{H_j}\mid\mathcal F_k]\leq R$ a.e.

Let $P_{E_s^{(k)}}\colon E_s\to E_s^{(k)}$ be the orthogonal projection.
Apply \Cref{lem:closed-subspace-derivative} with $E$ as the ambient
space and $E^{(k)}$ as the closed graded subspace.
The conditional-expectation formula for the Malliavin derivative
\cite[Lemmas~15.94 and~15.95]{JansonGaussian} then gives
\[
 D_s^EH_j^{(k)}=P_{E_s^{(k)}}
 \E_{\mathbb P}[D_s^EH_j\mid\mathcal F_k]
 \quad\text{in }L^2(\Omega,\mathcal F_k,\mathbb P;E_s^{(k)}).
\]
Jensen's inequality for conditional expectations and contractivity of orthogonal projections give
\[
 \mathscr C_0^{\mathbb K}(H_j^{(k)})
 \leq\E[\mathscr C_{\mathrm w}^{\mathbb K}(H_j)\mid\mathcal F_k]\leq1.
\]
We now construct the $1$-Lipschitz maps from finite-dimensional
standard Gaussian spaces into $([-R,R]^N,\norm{\cdot}_\infty)$.

Let $d_k:=\dim E^{(k)}$ and choose an orthonormal basis
$\{e_i\}_{i=1}^{d_k}$ of $E^{(k)}$ with $e_i\in E_{s_i}^{(k)}$.  Set
$Z^{(k)}:=(W_E(e_1),\ldots,W_E(e_{d_k}))$, which has law $\gamma^{d_k}$.
Since $H_j^{(k)}$ is measurable with respect to the completed sigma-algebra
generated by $Z^{(k)}$, there is a Borel function
$h_j^{(k)}\colon\R^{d_k}\to\R$ such that
$H_j^{(k)}=h_j^{(k)}(Z^{(k)})$ almost surely.
The map $h\mapsto h(Z^{(k)})$ is unitary from
$L^2(\R^{d_k},\gamma^{d_k})$ onto $L^2(\Omega,\mathcal F_k,\mathbb P)$.
On polynomials in $Z^{(k)}$, the direct sum of the derivatives $D_s^E$
takes values in $L^2(\Omega,\mathcal F_k,\mathbb P;E^{(k)})$.
In these coordinates the formula
\cite[Example~15.107 and~(15.25)]{JansonGaussian} is
\[
 D_s^E(h(Z^{(k)}))
 =\sum_{1\leq i\leq d_k,\,s_i=s}\partial_i h(Z^{(k)})e_i,
 \qquad
 \mathscr C_0^{\mathbb K}(h(Z^{(k)}))
 =\norm{\nabla h(Z^{(k)})}_2^2.
\]
Fix $j$ and $k$.  For $m\geq0$, let $P_{\leq m}^{(k)}$ be the orthogonal
projection in $L^2(\Omega,\mathcal F_k,\mathbb P)$ onto the span of the
Hermite products in $Z^{(k)}$ of total degree at most $m$.  Let $p_m$
be the polynomial satisfying
$p_m(Z^{(k)})=P_{\leq m}^{(k)}H_j^{(k)}$.
Differentiating a Hermite product in any coordinate gives zero or a
multiple of a Hermite product of total degree one less
(see the proof of \Cref{lem:closed-subspace-derivative}).  Thus for $s\geq1$ and $m\geq1$,
\[
 D_s^E\bigl(p_m(Z^{(k)})\bigr)
 =P_{\leq m-1}^{(k)}\bigl(D_s^E H_j^{(k)}\bigr),
\]
where the projection on the right acts on each coordinate in $E_s^{(k)}$.

By completeness of the Hermite basis, $p_m(Z^{(k)})\to H_j^{(k)}$ in
$L^2(\mathbb P)$ as $m\to\infty$.  Since $D_s^E H_j^{(k)}$ is square
integrable, the same completeness applied to its coordinates gives
\[
 D_s^E\bigl(p_m(Z^{(k)})\bigr)\longrightarrow D_s^E H_j^{(k)}
 \quad\text{in }L^2(\Omega,\mathcal F_k,\mathbb P;E_s^{(k)}).
\]
Only finitely many $E_s^{(k)}$ are nonzero.  By the coordinate formula
for $D_s^E$ and the law of $Z^{(k)}$, the gradients $\nabla p_m$ are
therefore Cauchy in $L^2(\R^{d_k},\gamma^{d_k};\R^{d_k})$, while
$p_m\to h_j^{(k)}$ in $L^2(\R^{d_k},\gamma^{d_k})$.
Hence $h_j^{(k)}\in
W^{1,2}(\R^{d_k},\gamma^{d_k})$ and
\[
 \mathscr C_0^{\mathbb K}(H_j^{(k)})
 =\norm{\nabla h_j^{(k)}(Z^{(k)})}_2^2
 \quad\text{a.e.}
\]
Thus $\norm{\nabla h_j^{(k)}}_2\leq1$ $\gamma^{d_k}$-a.e.
By \Cref{lem:gaussian-sobolev-lipschitz}, choose its
$1$-Lipschitz representative valued in $[-R,R]$.
The map $h^{(k)}=(h_1^{(k)},\ldots,h_N^{(k)})$ is therefore
$1$-Lipschitz from $\Gamma^{d_k}$ to the cube with
its maximum metric.  If $d_k=0$, the same assertion means the constant
map from a one-point space.  Thus
\[
 (H^{(k)})_*\mathbb P
 \in\Meas(\Gamma^\infty;N,R).
\]
The $L^2$ convergence on the same probability space yields
$(H^{(k)})_*\mathbb P\Rightarrow H_*\mathbb P$.  Closedness of the bounded
measurement proves the assertion.  This completes the proof.
\end{proof}

\begin{theorem}\label{thm:upper-inclusion}
Every weak subsequential limit $\mathcal Q$ of the Frobenius pyramids
\[
 \Pyr\bigl(\sqrt{r_{\mathbb K}n/2}\,G_{\mathbb K}(n)\bigr)
\]
satisfies $\mathcal Q\subset\Gamma^\infty$.
\end{theorem}

\begin{proof}
By \Cref{lem:measurement-inclusion}, it suffices to prove
$\Meas(\mathcal Q;N,R)\subset\Meas(\Gamma^\infty;N,R)$ for every
$N\geq1$ and $R>0$.  Fix such $N,R$ and
$\nu\in\Meas(\mathcal Q;N,R)$.  Along a subsequence $\{n_k\}$ on which the
Frobenius pyramids converge to $\mathcal Q$, the convergence criterion in
\Cref{sec:preliminaries} gives Hausdorff convergence of their
$(N,R)$-measurements.  We may therefore choose
\[
 \nu_k\in\Meas\left(
 \Pyr\bigl(\sqrt{r_{\mathbb K}n_k/2}\,G_{\mathbb K}(n_k)\bigr);N,R\right),
 \qquad d_{\mathrm P}(\nu_k,\nu)\longrightarrow0.
\]
By the definition of the associated pyramid, choose measure-preserving
$1$-Lipschitz domination maps
\[
 F_k=(f_{k,1},\ldots,f_{k,N})\colon
 (G_{\mathbb K}(n_k),\sqrt{r_{\mathbb K}n_k/2}\,d_{\mathrm{F},\mathbb K})
 \longrightarrow([-R,R]^N,\norm{\cdot}_\infty)
\]
with $(F_k)_*\mu_{G_{\mathbb K}(n_k)}=\nu_k$.  The final assertion of
\Cref{prop:group-hypercontractivity-gradient} gives
$f_{k,j}\in H^1_{\mathbb K,n_k}$ and
$\mathscr C_{\mathbb K,n_k}(f_{k,j})\leq1$ a.e.  Let
$t_\ell>0$ decrease to zero.  Applying the heat semigroup at time
$t_\ell$ to each component of $F_k$ gives the map
\[
 u_{k,\ell}:=(u_{k,\ell,1},\ldots,u_{k,\ell,N})
 \colon G_{\mathbb K}(n_k)\longrightarrow[-R,R]^N,
 \qquad u_{k,\ell,j}:=P_{\mathbb K,n_k,t_\ell}f_{k,j}.
\]
Applying the $L^p$-contractivity of the heat semigroup
$P_{\mathbb K,n_k,t_\ell}$ with $p=\infty$, we obtain
\[
 \norm{u_{k,\ell,j}}_\infty
 =\norm{P_{\mathbb K,n_k,t_\ell}f_{k,j}}_\infty
 \leq\norm{f_{k,j}}_\infty\leq R.
\]
Since $u_{k,\ell,j}$ is continuous and Haar measure has full support,
$\abs{u_{k,\ell,j}(x)}\leq R$ for every $x\in G_{\mathbb K}(n_k)$.
The form-domain
estimate \Cref{prop:group-hypercontractivity-gradient}(2), with
$f=f_{k,j}$, $L_0=1$, and $t=t_\ell$, gives
$\mathscr C_{\mathbb K,n_k}(u_{k,\ell,j})\leq1$.  Apply
\Cref{thm:heat-packet-compactness} to the family of sequences
$\{u_{k,\ell,j}\}_{k\geq1}$, one for each $\ell\geq1$ and
$1\leq j\leq N$.  It gives one common
further subsequence, one closed separable graded space
$E=\widehat{\bigoplus}_{s\geq1}E_s\subset E^{\mathbb K}$, and vectors
$H_{\ell,j}=Q_{t_\ell}^{\mathbb K,E}B_j$, where $B_j\in\mathcal W(E)$
is the Fock representative of the input sequence $\{f_{k,j}\}_{k\geq1}$
for the ultrafilter used in that theorem.  On this same subsequence and in this same
$E$, apply \Cref{thm:gradient-transfer} to every coordinate.  Then apply
\Cref{thm:gaussian-absorption} to
$H_\ell=(H_{\ell,1},\ldots,H_{\ell,N})$.  This gives
\[
 (H_\ell)_*\mathbb P\in\Meas(\Gamma^\infty;N,R).
\]

Let $\rho_{k,j}$ be the spectral measure of $A_{\mathbb K,n_k}$ at
$f_{k,j}$.  The spectral theorem represents
$f_{k,j}-P_{\mathbb K,n_k,t_\ell}f_{k,j}$ by the multiplier
$1-e^{-t_\ell\lambda}$, and since
$(1-e^{-t_\ell\lambda})^2\leq t_\ell\lambda$ for $\lambda\geq0$ and
$f_{k,j}$ has $H^1$ form energy at most $1$, \eqref{eq:spectral-calculus-form}
and the form-energy identity give
\begin{align*}
 \norm{f_{k,j}-u_{k,\ell,j}}_2^2
 &=\int_{[0,\infty)}(1-e^{-t_\ell\lambda})^2
 \,\dd\rho_{k,j}(\lambda)\\
 &\leq t_\ell\int_{[0,\infty)}\lambda\,\dd\rho_{k,j}(\lambda)
 =t_\ell\int_{G_{\mathbb K}(n_k)}\mathscr C_{\mathbb K,n_k}(f_{k,j})\,\dd\mu_{G_{\mathbb K}(n_k)}
 \leq t_\ell.
\end{align*}
For every $\delta>0$ and each $1\leq j\leq N$, the $L^2$ estimate and
Markov's inequality give
\[
 \mu_{G_{\mathbb K}(n_k)}\bigl(\abs{f_{k,j}-u_{k,\ell,j}}>\delta\bigr)
 \leq \frac{t_\ell}{\delta^2}.
\]
Summing over the coordinates gives
$\mu_{G_{\mathbb K}(n_k)}(\norm{F_k-u_{k,\ell}}_\infty>\delta)
\leq Nt_\ell/\delta^2$.
Let $U$ have law $\mu_{G_{\mathbb K}(n_k)}$ and denote the joint law of
$(F_k(U),u_{k,\ell}(U))$ by $\pi_{k,\ell}$.  Taking
$\delta=\delta_\ell:=(Nt_\ell)^{1/3}$ in the union-bound estimate gives
\[
 \begin{aligned}
 &\pi_{k,\ell}\!\left(
   \left\{(x,y)\in[-R,R]^N\times[-R,R]^N
     \mid \max_{1\leq j\leq N}\abs{x_j-y_j}\leq\delta_\ell\right\}
   \right)\\
 &\qquad=1-\mathbb P\!\left(
   \norm{F_k(U)-u_{k,\ell}(U)}_\infty>\delta_\ell\right)
 \geq 1-\frac{Nt_\ell}{\delta_\ell^2}=1-\delta_\ell .
 \end{aligned}
\]
Applying Strassen's characterization \cite[Theorem~1.22]{ShioyaMMG} to this coupling gives
\[
 d_{\mathrm P}((F_k)_*\mu_{G_{\mathbb K}(n_k)},
 (u_{k,\ell})_*\mu_{G_{\mathbb K}(n_k)})\leq\delta_\ell.
\]
For fixed $\ell$, \Cref{thm:heat-packet-compactness} gives
$(u_{k,\ell})_*\mu_{G_{\mathbb K}(n_k)}\Rightarrow(H_\ell)_*\mathbb P$.
The Prokhorov triangle inequality therefore yields
\begin{align*}
 d_{\mathrm P}(\nu,(H_\ell)_*\mathbb P)
 &\leq \limsup_{k\to\infty}\bigl\{
 d_{\mathrm P}(\nu,\nu_k)
 +d_{\mathrm P}(\nu_k,(u_{k,\ell})_*\mu_{G_{\mathbb K}(n_k)})\\
 &\hspace{20mm}
 +d_{\mathrm P}((u_{k,\ell})_*\mu_{G_{\mathbb K}(n_k)},
 (H_\ell)_*\mathbb P)\bigr\}\leq\delta_\ell.
\end{align*}
Thus the limit $k\to\infty$ is taken for fixed $\ell$, and only afterward
$\ell\to\infty$.  Since the bounded measurement is closed,
$\nu\in\Meas(\Gamma^\infty;N,R)$.  Since $N,R$, and $\nu$ were
arbitrary, \Cref{lem:measurement-inclusion} gives $\mathcal Q\subset\Gamma^\infty$.
This completes the proof.
\end{proof}

\section{Limits of the matrix groups}\label{sec:matrix-limits}

The chordal lower inclusion and the intrinsic upper inclusion,
together with the comparison of the two distances, identify both limits
for each connected matrix group. We then deduce the chordal limit for
the full orthogonal group from its two connected components.

\begin{proof}[Proof of \Cref{thm:main,thm:connected-chordal-limit} for the matrix groups]
Fix $\mathbb K\in\{\R,\C,\HH\}$.
The Frobenius length of any curve joining $U,V\in G_{\mathbb K}(n)$
is at least $\norm{U-V}_{\mathrm F,\mathbb K}$, so
$d_{\mathrm{ch},\mathbb K}(U,V)\leq d_{\mathrm{F},\mathbb K}(U,V)$.
Since both mm-spaces carry the same Haar measure, the identity map gives
$G_{\mathbb K}(n)_{\mathrm{ch}}\prec G_{\mathbb K}(n)$.
Thus, at the common scale $\sqrt{r_{\mathbb K}n/2}$, each chordal pyramid
is contained in its intrinsic counterpart.

By compactness of the pyramid space, any subsequence admits a further
subsequence along which the pyramids associated with
$\sqrt{r_{\mathbb K}n/2}\,G_{\mathbb K}(n)_{\mathrm{ch}}$ and
$\sqrt{r_{\mathbb K}n/2}\,G_{\mathbb K}(n)$
converge weakly to $\mathcal Q_{\mathrm{ch}}$ and $\mathcal Q$,
respectively. Pyramid inclusion passes to weak limits by the definition
of weak convergence. Hence \Cref{thm:lower-inclusion,thm:upper-inclusion} give
\[
 \Gamma^\infty\subset\mathcal Q_{\mathrm{ch}}
 \subset\mathcal Q\subset\Gamma^\infty.
\]
Since the initial subsequence was arbitrary, both pyramid sequences
converge to $\Gamma^\infty$.
By \cite[Lemma~2.20(1)]{shioya-takatsu2018stiefel-flag}, rescaling distances
by $\sqrt{2/r_{\mathbb K}}$ gives the limits
$\sqrt2\,\Gamma^\infty$, $\Gamma^\infty$, and
$2^{-1/2}\Gamma^\infty$ for $\SO(n)$, $\SU(n)$, and $\Sp(n)$,
respectively, with either distance at scale $\sqrt n$.
\end{proof}

The chordal limit for $\SO(n)$ in \Cref{thm:connected-chordal-limit}
determines the limit of each connected component of $\OO(n)$.
To combine the two component limits, we use the following result.
\begin{lemma}[Lemma~4.2 of \cite{miyamoto2026direct}]
\label{lem:miyamoto}
Let $X_n$ be mm-spaces with closed
subsets $A_n,B_n$ of positive measure.  If
\[
 \mu_{X_n}(A_n)\to\alpha,\qquad
 \mu_{X_n}(B_n)\to1-\alpha,\qquad
 d_{X_n}(A_n,B_n)\to\infty,
\]
where $0<\alpha<1$ and
$d_{X_n}(A_n,B_n):=\inf\{d_{X_n}(x,y)\mid x\in A_n,\ y\in B_n\}$,
and the pyramids associated with
\[
 (A_n,d_{X_n}|_{A_n\times A_n},\mu_{X_n}|_{A_n}/\mu_{X_n}(A_n)),
 \qquad
 (B_n,d_{X_n}|_{B_n\times B_n},\mu_{X_n}|_{B_n}/\mu_{X_n}(B_n))
\]
converge weakly to $\mathcal P$ and $\mathcal Q$, respectively, then
\[
 \Pyr(X_n)\longrightarrow\mathcal P^\alpha+\mathcal Q^{1-\alpha}.
\]
\end{lemma}

\begin{proof}[Proof of \Cref{thm:orthogonal-direct-sum}]
Write
\[
 \OO^\pm(n)
 :=\{U\in\OO(n)\mid\det U=\pm1\}.
\]
Let $X_n^\pm$ be $\OO^\pm(n)$ equipped with
the restriction of $\sqrt{n}\,d_{\mathrm{ch},\R}$
and the probability measure $2\mu_{\OO(n)}|_{\OO^\pm(n)}$.
Left multiplication by
$\operatorname{diag}(-1,1,\ldots,1)$ gives an
mm-isomorphism between $X_n^+$ and $X_n^-$.
Since $X_n^+$ is isomorphic to
$\sqrt{n}\,\SO(n)_{\mathrm{ch}}$,
Theorem~\ref{thm:connected-chordal-limit} yields
$\Pyr(X_n^\pm)\to \sqrt{2}\,\Gamma^\infty$.

If $U\in \OO^+(n)$ and $V\in \OO^-(n)$, then $\det(U^{\mathsf T}V)=-1$,
so $U^{\mathsf T}V$ has a unit eigenvector $v\in\R^n$ with eigenvalue $-1$.
Consequently,
\[
 d_{\mathrm{ch},\R}(U,V)=\norm{U-V}_{\mathrm F,\R}
 =\norm{I-U^{\mathsf T}V}_{\mathrm F,\R}
 \geq\norm{(I-U^{\mathsf T}V)v}_2=2.
\]
The matrices $U=I$ and $V=\operatorname{diag}(-1,1,\ldots,1)$ attain
this bound.  Hence
\[
 \inf_{U\in \OO^+(n),\,V\in \OO^-(n)}
 \sqrt{n}\,d_{\mathrm{ch},\R}(U,V)=2\sqrt{n}\longrightarrow+\infty
 \qquad(n\to\infty).
\]
Thus $A_n=\OO^+(n)$, $B_n=\OO^-(n)$, and $\alpha=1/2$ satisfy the stated
hypotheses of Lemma \ref{lem:miyamoto} with both component limits equal to $\sqrt{2}\,\Gamma^\infty$.  Lemma \ref{lem:miyamoto} gives the asserted convergence.
This completes the proof.
\end{proof}

\begin{remark}\label{rem:orthogonal-limit-variance}
The limiting pyramid in \Cref{thm:orthogonal-direct-sum} is distinct
from $a\Gamma^\infty$ for every $a>0$.  Fix $a>0$ and choose $R>a$.
Equip $\{-R,R\}\subset\R$ with the Euclidean distance and the measure
$\tfrac12(\delta_{-R}+\delta_R)$.  This two-point space belongs to the
weighted direct sum.  Indeed, take the one-point mm-space in each summand
and send the point in the first summand to $-R$ and the point in the
second to $R$.  The inclusion $\{-R,R\}\hookrightarrow\R$ is
$1$-Lipschitz and has variance $R^2$.  On every mm-space in
$a\Gamma^\infty$, each real-valued $1$-Lipschitz function has variance
at most $a^2$ \cite{esaki-kazukawa-mitsuishi2024invariants}.
Since $R^2>a^2$, the two-point space distinguishes the two pyramids.
\end{remark}

\section{The spin groups}\label{sec:spin-limits}

We now transfer the intrinsic limit for $\SO(n)$ to its two-fold cover
$\Spin(n)$. We estimate the difference between a Lipschitz function and
its average over the two-point fibers of the covering map.

For $n\geq3$, let $\pi_n\colon\Spin(n)\to\SO(n)$ be the standard
two-fold covering homomorphism.
Every piecewise smooth path in $\SO(n)$ has a
unique lift to $\Spin(n)$ once its initial point
is specified. Since $\pi_n$ is a local isometry,
lifting and projection preserve path lengths.
If a path joins $\pi_n(x)$ to $\pi_n(y)$,
its lift starting at $x$ ends at either $y$ or
$-y$.
Taking infima of path lengths therefore gives
\begin{equation}\label{eq:spin-quotient-distance}
 d_{\mathrm{F},\R}(\pi_n(x),\pi_n(y))
 =\min\{\widetilde d_{\mathrm{F},n}(x,y),\widetilde d_{\mathrm{F},n}(x,-y)\}.
\end{equation}
Moreover, $\pi_n$ is a continuous surjective group homomorphism.
The pushforward $(\pi_n)_*\mu_{\Spin(n)}$ is a left-invariant probability measure on $\SO(n)$.
To verify left invariance, let $U\in\SO(n)$ and let $A\subseteq\SO(n)$ be a Borel set.
Choose $x\in\Spin(n)$ such that $\pi_n(x)=U$.
Since $\pi_n(xg)=U\pi_n(g)$ for every $g\in\Spin(n)$, we have
\[
 \pi_n^{-1}(UA)=x\,\pi_n^{-1}(A).
\]
Thus, by the left invariance of $\mu_{\Spin(n)}$,
\[
 \begin{aligned}
 ((\pi_n)_*\mu_{\Spin(n)})(UA)
 &=\mu_{\Spin(n)}\bigl(x\,\pi_n^{-1}(A)\bigr)\\
 &=\mu_{\Spin(n)}\bigl(\pi_n^{-1}(A)\bigr)
 =((\pi_n)_*\mu_{\Spin(n)})(A).
 \end{aligned}
\]
Uniqueness of normalized Haar measure then gives
\begin{equation}\label{eq:spin-haar}
 (\pi_n)_*\mu_{\Spin(n)}=\mu_{\SO(n)}
\end{equation}
\cite[Chapter~I, Section~11 and Theorem~8.23]{Knapp}.

We use complex $L^2$ spaces for the Peter--Weyl decomposition.
For the deck transformation
$\tau_n\colon\Spin(n)\to\Spin(n)$,
$\tau_n(x):=-x$, set
\[
 P_{n,\pm}\colon L^2(\Spin(n),\mu_{\Spin(n)})
 \longrightarrow L^2(\Spin(n),\mu_{\Spin(n)}),\qquad
 P_{n,\pm}f:=\frac{f\pm f\circ\tau_n}{2},
\]
and
\[
 L^2_\pm\coloneqq\left\{f\in L^2(\Spin(n),\mu_{\Spin(n)})
 \ \middle|\ f\circ\tau_n=\pm f\quad\mu_{\Spin(n)}\text{-a.e.}\right\}.
\]
Then $L^2(\Spin(n),\mu_{\Spin(n)})
=L^2_+\widehat\oplus^\perp L^2_-$, and
$\pi_n^*\colon L^2(\SO(n),\mu_{\SO(n)})\to L^2_+$,
$\pi_n^*f=f\circ\pi_n$, is unitary.
Both $P_{n,+}$ and $P_{n,-}$ preserve real-valued functions.

\begin{proposition}\label{prop:spin-odd-gap}
The Peter--Weyl decomposition restricts $L^2_-$ to the matrix-coefficient
spaces of precisely those irreducible representations on which the central
element $-1$ acts by $-I$, namely
\[
 L^2_-=\widehat{\bigoplus}_{\substack{\pi\in\widehat{\Spin(n)}\\
 \pi(-1)=-I}}\mathcal C_\pi.
\]
Use $d\pi_n$ to identify the Lie algebras of corresponding maximal
tori in $\Spin(n)$ and $\SO(n)$, and use the orthogonal weight
coordinates of \Cref{sec:finite-degree-transfer} on their common dual.
In these coordinates the dominant highest weights of the odd
representations are precisely
\begin{align*}
\lambda_1\geq\cdots\geq\lambda_m\geq\tfrac12,\quad
   &\lambda_i\in\mathbb Z+\tfrac12 \quad (n=2m+1),\\
\lambda_1\geq\cdots\geq\lambda_{m-1}\geq\abs{\lambda_m},\quad
   &\lambda_i\in\mathbb Z+\tfrac12 \qquad (n=2m).
\end{align*}
For the unscaled pullback Frobenius metric, the positive Laplacian
acts on the coefficient space of such a representation by
 \[
 \alpha_n(\lambda)
 =\frac12\sum_{i=1}^{\lfloor n/2\rfloor}
 \lambda_i(\lambda_i+n-2i).
 \]
Let $H^1(\Spin(n))$ denote the closed form
 domain of the positive Laplacian for the
pullback Frobenius metric. Then
\[
 \inf_{\substack{0\ne h\in H^1(\Spin(n))\\
                         h\in L^2_-}}
 \frac{1}{\norm h_2^2}
       \int_{\Spin(n)}
       \norm{\nabla h}_{\widetilde g_{\mathrm F,n}}^2
       \,\dd\mu_{\Spin(n)}
 =\frac{n(n-1)}{16}.
\]
The infimum is attained. After multiplying
the metric tensor by $n/2$, the optimal
constant is $(n-1)/8$.
\end{proposition}

\begin{proof}
Let $\pi$ be an irreducible representation of $\Spin(n)$ on $H_\pi$.
Since $-1$ is central and has order two, Schur's lemma gives
$\pi(-1)=\epsilon_\pi I$ with $\epsilon_\pi\in\{-1,1\}$.
For $v,w\in H_\pi$, the matrix coefficient
$c_{v,w}(x):=\ip{\pi(x)v}{w}_{H_\pi}$ satisfies
\[
 c_{v,w}(-x)=\ip{\pi(-1)\pi(x)v}{w}_{H_\pi}
 =\epsilon_\pi c_{v,w}(x)
 \qquad(x\in\Spin(n)).
\]
Thus $L^2_-$ is the Hilbert direct sum of the Peter--Weyl coefficient
spaces $\mathcal C_\pi$ for which $\epsilon_\pi=-1$.

Let $\lambda_\pi=(\lambda_1,\ldots,\lambda_m)$ be the highest weight
of $\pi$ in the orthogonal coordinates used in the statement, where
$m=\lfloor n/2\rfloor$. By \cite[Corollary~6.3.7 and Section~8.1]{GoodmanWallach},
\[
 \pi(-1)=-I
 \quad\Longleftrightarrow\quad
 \lambda_i\in\mathbb Z+\tfrac12
 \quad\text{for every }i=1,\ldots,m.
\]

The Casimir formula is verified in
\Cref{app:casimir}.
Since $d\pi_n$ identifies the pullback
Lie-algebra metric with the real Frobenius
metric, the positive Laplacian acts on
each coefficient space by the
eigenvalue $\alpha_n(\lambda)$.

By the spectral theorem, for every
$h\in H^1(\Spin(n))\cap L^2_-$,
\[
 \int_{\Spin(n)}
 \norm{\nabla h}_{\widetilde g_{\mathrm F,n}}^2
 \,\dd\mu_{\Spin(n)}
 =
 \sum_{\substack{\pi\in\widehat{\Spin(n)}\\
                 \pi(-1)=-I}}
 \alpha_n(\lambda_\pi)\norm{h_\pi}_2^2,
\]
where $h_\pi$ is the orthogonal projection
of $h$ onto the coefficient space of $\pi$.

By the highest-weight conditions and the
Casimir formula, a minimizing weight is
$(1/2,\ldots,1/2)$ for odd $n$.
For even $n$, a minimizing weight is
$(1/2,\ldots,1/2,\pm1/2)$.
In both cases the eigenvalue equals
$n(n-1)/16$.
A nonzero coefficient in a minimizing
representation attains the Rayleigh
infimum.

Finally, multiplying the metric tensor
by $n/2$ divides the Rayleigh quotient
by $n/2$, giving $(n-1)/8$.
\end{proof}

\begin{proposition}\label{prop:spin-observable}
Let $b>0$.  If $f\colon(\Spin(n),b\widetilde d_{\mathrm{F},n})\to\R$ is $1$-Lipschitz, then
\[
 \norm{P_{n,-}f}_2^2\leq\frac{16b^2}{n(n-1)}.
\]
If $N\geq1$, $R>0$, and
$\Psi\colon(\Spin(n),b\widetilde d_{\mathrm{F},n})
\to([-R,R]^N,\norm{\cdot}_\infty)$ is $1$-Lipschitz, there is a
$1$-Lipschitz map
$\overline\Psi\colon(\SO(n),bd_{\mathrm{F},\R})
\to([-R,R]^N,\norm{\cdot}_\infty)$ such that
\begin{equation}\label{eq:spin-prokhorov}
 d_{\mathrm P}(\Psi_*\mu_{\Spin(n)},\overline\Psi_*\mu_{\SO(n)})
 \leq\left(\frac{16Nb^2}{n(n-1)}\right)^{1/3}.
\end{equation}
\end{proposition}

\begin{proof}
All gradients in this proof are taken with respect to the unscaled metric
$\widetilde g_{\mathrm{F},n}$.  Apply
\Cref{lem:compact-riemannian-lipschitz-form} with
$g=\widetilde g_{\mathrm{F},n}$ and $L=b$.  Then $f$ belongs to the closed
form domain and $\norm{\nabla f}\leq b$ a.e.  The deck map
$\tau_n$ is an isometry, so it preserves the closed form by the same lemma.
Consequently, $P_{n,-}f$ belongs to the odd part of the form domain.
Moreover,
\[
 \mathcal E_{\widetilde g_{\mathrm{F},n}}(P_{n,-}f)^{1/2}
 \leq\frac12\left(
 \mathcal E_{\widetilde g_{\mathrm{F},n}}(f)^{1/2}
 +\mathcal E_{\widetilde g_{\mathrm{F},n}}(f\circ\tau_n)^{1/2}\right)
 =\mathcal E_{\widetilde g_{\mathrm{F},n}}(f)^{1/2}.
\]
Therefore,
\[
 \int_{\Spin(n)}\norm{\nabla P_{n,-}f}^2\dd\mu_{\Spin(n)}
 \leq\int_{\Spin(n)}\norm{\nabla f}^2\dd\mu_{\Spin(n)}\leq b^2.
\]
If $P_{n,-}f\ne0$, apply the Rayleigh inequality in
\Cref{prop:spin-odd-gap} to $P_{n,-}f$; if it is zero, the scalar estimate is
immediate.  This proves the scalar estimate.

Apply this estimate to each coordinate of $\Psi$.  For $U\in \SO(n)$,
choose $x\in\pi_n^{-1}(U)$ and set
\[
 \overline\Psi(U):=\frac{\Psi(x)+\Psi(-x)}2.
\]
Changing $x$ to $-x$ does not change this value, and convexity of the cube
shows that it lies in $[-R,R]^N$.  For $U,V\in \SO(n)$, choose lifts
$x,y$ so that
$\widetilde d_{\mathrm{F},n}(x,y)=d_{\mathrm{F},\R}(U,V)$, using
\Cref{eq:spin-quotient-distance}.  Since $\tau_n$ is an isometry,
\begin{align*}
 \norm{\overline\Psi(U)-\overline\Psi(V)}_\infty
 &\leq\frac12\norm{\Psi(x)-\Psi(y)}_\infty
      +\frac12\norm{\Psi(-x)-\Psi(-y)}_\infty\\
 &\leq b\widetilde d_{\mathrm{F},n}(x,y)
 =b d_{\mathrm{F},\R}(U,V).
\end{align*}
This proves the Lipschitz bound.  For $1\leq j\leq N$,
$(\Psi-\overline\Psi\circ\pi_n)_j=P_{n,-}\Psi_j$.
Applying Markov's inequality to $|P_{n,-}\Psi_j|^2$, using the scalar
estimate, and summing over the $N$ coordinates gives, for $r>0$,
\[
 \mu_{\Spin(n)}\bigl(\norm{\Psi-\overline\Psi\circ\pi_n}_\infty>r\bigr)
 \leq\frac{16Nb^2}{n(n-1)r^2}.
\]
Take $r=(16Nb^2/(n(n-1)))^{1/3}$, so that the right-hand side equals $r$.
By the definition of the Ky Fan distance, it follows that
$d_{\mathrm{KF}}^{\mu_{\Spin(n)}}(\Psi,\overline\Psi\circ\pi_n)\leq r$.
By \Cref{eq:spin-haar},
$(\overline\Psi\circ\pi_n)_*\mu_{\Spin(n)}=\overline\Psi_*\mu_{\SO(n)}$.
Hence \cite[Lemma~1.26]{ShioyaMMG} gives
\[
 d_{\mathrm P}(\Psi_*\mu_{\Spin(n)},\overline\Psi_*\mu_{\SO(n)})
 \leq d_{\mathrm{KF}}^{\mu_{\Spin(n)}}(\Psi,\overline\Psi\circ\pi_n)
 \leq r,
\]
which proves \eqref{eq:spin-prokhorov}.
\end{proof}

\begin{proof}[Proof of \Cref{thm:main} for $\Spin(n)$]
By \Cref{eq:spin-quotient-distance}, $\pi_n$ is $1$-Lipschitz.  Hence
each $1$-Lipschitz map from $\sqrt n\,\SO(n)$ into the cube pulls back
to a $1$-Lipschitz map from the scaled spin group with the same pushforward
measure.  Thus, for $N\in\N$ and $R>0$,
\[
 \Meas\bigl(\Pyr(\sqrt n\,\SO(n));N,R\bigr)
 \subset
 \Meas\bigl(\Pyr(\sqrt n\,\Spin(n));N,R\bigr).
\]
Conversely, take an arbitrary $1$-Lipschitz map $\Psi$ of the scaled
spin group into $[-R,R]^N$.  Applying \Cref{prop:spin-observable} with
$b=\sqrt n$ gives a $1$-Lipschitz map $\overline\Psi$ of the scaled
$\SO(n)$ group, with $\overline\Psi_*\mu_{\SO(n)}$ in the left-hand set and
\[
 d_{\mathrm P}(\Psi_*\mu_{\Spin(n)},\overline\Psi_*\mu_{\SO(n)})
 \leq\left(\frac{16N}{n-1}\right)^{1/3}.
\]
The inclusion and this approximation give the same bound for the Hausdorff
distance, with respect to $d_{\mathrm P}$, between the two bounded measurement sets.
This bound tends to zero as $n\to\infty$.  By \Cref{sec:matrix-limits},
$\sqrt n\,\SO(n)$ converges weakly as a pyramid to $\sqrt2\,\Gamma^\infty$.
The measurement criterion therefore gives the same limit for $\sqrt n\,\Spin(n)$.
\end{proof}

\section{Potential Applications to Quantum Information Science} 
Although the results of this paper are formulated in metric-measure geometry, they may provide a useful asymptotic framework for future questions in quantum information science. Haar-distributed unitary matrices, as well as orthogonal and symplectic symmetry classes, occur in the analysis of random quantum systems, quantum designs, and parameterised quantum circuits; see, for example, \cite{haar_tutorial_2024}. For a system of $N$ qubits, the Hilbert-space dimension is $n=2^N$. 
Consequently, asymptotic results for classical groups as $n\to\infty$ may potentially be relevant to many-qubit regimes, provided that the observables and metrics considered here can be related to those arising in a specific circuit model. 

One possible direction concerns the concentration of cost functions and their derivatives in variational quantum algorithms. Under the assumptions considered by McClean et al.~\cite{mcclean2018barren}, the variance of a cost-function derivative with respect to an individual circuit parameter decays exponentially with the number $N$ of qubits, or equivalently, as an inverse power of the Hilbert-space dimension $n=2^N$. 
This phenomenon is commonly referred to as a barren plateau. More recent work has related such concentration phenomena to the dynamical Lie algebra generated by a parameterised circuit \cite{lie_algebra_barren_2024}. These results motivate the study of high-dimensional observables on compact classical groups, but the theorems proved here do not by themselves establish a barren-plateau result for any concrete circuit architecture. 

The methods developed in Section~\ref{sec:upper-inclusion} suggest a possible analytic route for studying such questions. Proposition~\ref{prop:casimir-degree} compares the Casimir eigenvalue associated with an irreducible representation of fixed physical degree $q$ with $q$, with an error of order $q^2/n$. 
This estimate is therefore a fixed-degree asymptotic statement, rather than a uniform error bound over arbitrary representation degrees. Combined with the fixed-degree Haar--Gaussian moment comparison and the heat-tail estimates, it allows bounded Lipschitz observables to be approximated by finite-physical-degree components and transferred to a Gaussian realisation. 
For uniformly bounded $1$-Lipschitz observables $b_n$ on
$\sqrt{r_{\mathbb K}n/2}\,G_{\mathbb K}(n)$, fix a regularization time
$t>0$ and set $f=P_{\mathbb K,n,t}b_n$.
For each rational $\varepsilon>0$, Section~\ref{sec:gradient-transfer}
shows that the normalised semigroup variance
\[
 \frac{P_{\mathbb K,n,\varepsilon}(f^2)
       -(P_{\mathbb K,n,\varepsilon}f)^2}{2\varepsilon}
\]
converges in distribution along the subsequence given by
\Cref{thm:heat-packet-compactness} to the corresponding variance of the
limiting Gaussian observable $H$.  Letting $\varepsilon\downarrow0$ on
the Gaussian space gives the weighted carr\'e du champ bound
$\mathscr C_{\mathrm w}^{\mathbb K}(H)\leq1$ a.e.
This indirect mechanism may be useful in future investigations of concentration and trainability, because it avoids the need to compare pointwise gradients defined on different group manifolds. 

To turn this possibility into an application to quantum circuits, additional work would be required. In particular, one would need to identify a family of circuit ensembles whose distributions are controlled by the Haar measures considered here, express the relevant cost functions and parameter derivatives as observables compatible with the chosen Frobenius scaling, and determine whether their physical-degree and heat-tail components remain controlled in the many-qubit limit. 
It would then be natural to compare the resulting Gaussian limit and carr\'e-du-champ estimates with the Lie-algebraic description of trainability in \cite{lie_algebra_barren_2024}. Establishing these connections for concrete circuit ensembles lies beyond the scope of the present paper. The results developed here nevertheless provide a rigorous high-dimensional framework in which such questions can be formulated, and potentially investigated, through finite-degree approximation, Gaussian limits, and semigroup gradient estimates.

\appendix

\section{Algebraic input in the three field cases}\label{app:algebraic-input}

We prove the representation-theoretic and tensor identities used in
\Cref{sec:upper-inclusion}.

\subsection{Physical degree}\label{app:physical-degree}

We verify the physical-degree formulas used in
\Cref{eq:physical-degree}.  Use the highest-weight coordinates introduced
there.  For $\SO(n)$, $\SU(n)$, and $\Sp(n)$, let $V$ denote
$V_{\R,n}^{\C}$, $V_{\C,n}$, and $V_{\HH,n}$, respectively.
Thus $\bigwedge^rV$ is the alternating subspace in $V^{\otimes r}$.  For $\Sp(n)$, put
$\bigwedge_0^1V\coloneqq V$ and, for $r\geq2$, let
\[
\bigwedge_0^rV
 \coloneqq\ker\!\left(
 \bigwedge^rV\longrightarrow\bigwedge^{r-2}V\right),
\]
where $\mathsf J_n$ is the standard matrix of the symplectic
form and $\omega_n(v,w):=v^{\mathsf T}\mathsf J_nw$ is the resulting
alternating bilinear form; the arrow is
\[
 v_1\wedge\cdots\wedge v_r\longmapsto
 \sum_{1\leq i<j\leq r}(-1)^{i+j-1}\omega_n(v_i,v_j)
 v_1\wedge\cdots\widehat v_i\cdots\widehat v_j\cdots\wedge v_r.
\]
A hat means that the indicated factor is omitted.
The \emph{Cartan product} of irreducibles $H_\lambda$
and $H_\mu$ is the submodule of $H_\lambda\otimes H_\mu$ generated by the
tensor product of highest-weight vectors.

For $V=V_{\R,2m}^{\C}$, fix an oriented orthonormal real basis
and let $\operatorname{vol}\in\bigwedge^{2m}V$ be its complexified
volume element.  Equip $\bigwedge^mV$ with the complex-bilinear
pairing induced by the Euclidean inner product.  Define the
complex-linear Hodge operator
$\star_m\colon\bigwedge^mV\to\bigwedge^mV$ by
\[
 \alpha\wedge\star_m\beta
 =\ip{\alpha}{\beta}_{\wedge^mV}\operatorname{vol}
 \qquad(\alpha,\beta\in\bigwedge^mV).
\]
The defining identity is $\SO(2m)$-equivariant, and
$\star_m^2=(-1)^mI$.  Thus $\widehat{\star}_m\coloneqq i^m\star_m$
is an $\SO(2m)$-equivariant involution.  Its $+1$ and $-1$ eigenspaces
are, respectively,
\begin{equation}\label{eq:normalized-middle-hodge}
 \bigwedge_+^mV\coloneqq\ker(\widehat{\star}_m-I),
 \qquad
 \bigwedge_-^mV\coloneqq\ker(\widehat{\star}_m+I).
\end{equation}
For an $m$-element subset $I\subset\{1,\ldots,2m\}$, let $e_I$
be the wedge of the corresponding basis vectors in increasing order.
The defining identity for $\star_m$ shows that $\widehat\star_m$ exchanges
the lines spanned by $e_I$ and $e_{I^c}$.  On their two-dimensional
span it is an involution with trace zero, so both eigenvalues occur.
For $m\geq2$, the eigenspaces $\bigwedge_\pm^mV$ are the two
irreducible summands of the middle exterior power
\cite[Theorem~5.5.13]{GoodmanWallach}.  For $m=1$, the two eigenspaces
are lines in the complexified defining representation of $\SO(2)$.
A rotation through $\theta$ acts by $e^{i\theta}$ on one eigenline
and by $e^{-i\theta}$ on the other.
Choose the orientation so that
$\bigwedge_+^mV$ and $\bigwedge_-^mV$ have highest weights
$\varepsilon_1+\cdots+\varepsilon_m$ and
$\varepsilon_1+\cdots+\varepsilon_{m-1}-\varepsilon_m$,
respectively.

The irreducible representations of $\SO(n,\C)$, $\SL(n,\C)$, and
$\Sp(2n,\C)$ used below remain irreducible on restriction to
$\SO(n)$, $\SU(n)$, and $\Sp(n)$, respectively
\cite[Proposition~1.7.7]{GoodmanWallach}.
For $\SU(n)$, we first restrict the relevant representations of
$\GL(n,\C)$ to $\SL(n,\C)$.  The highest weight of such an
irreducible $\GL(n,\C)$ representation is
specified by a weakly decreasing tuple of integers
$(\lambda_1,\ldots,\lambda_n)$, called its \emph{signature}.
Two such tuples give the same highest weight on $\SL(n,\C)$ precisely
when they differ by $(k,\ldots,k)$ for some $k\in\mathbb Z$.
This shift corresponds to tensoring with the character $\det^k$,
which is trivial on $\SL(n,\C)$.

\begin{proposition}[{\cite[Proposition~1.7.7, p.~65, Section~1.7.2,
pp.~65--66, Theorems~5.5.11, 5.5.13, and~5.5.15, and
Proposition~5.5.19]{GoodmanWallach}}]
\label{prop:exterior-cartan-occurrence}
The following inclusions and highest weights hold.
\begin{enumerate}[font=\upshape]
 \item For $\SO(2m+1)$ and $1\leq r\leq m$,
 $\bigwedge^rV\subset V^{\otimes r}$ is irreducible of highest weight
 $\varepsilon_1+\cdots+\varepsilon_r$.  For $\SO(2m)$ and
 $1\leq r<m$, the same statement holds, while the middle exterior power
 decomposes as
 $\bigwedge^m V=\bigwedge_+^m V\oplus\bigwedge_-^m V$,
 with the two summands having highest weights
 $\varepsilon_1+\cdots+\varepsilon_m$ and
 $\varepsilon_1+\cdots+\varepsilon_{m-1}-\varepsilon_m$,
 respectively.
 \item For $\SU(n)$ and $1\leq r<n$,
 $\bigwedge^rV\subset V^{\otimes r}$ is irreducible of highest weight
 $\omega_r$, while the irreducible module
 $(\bigwedge^{n-r}V)^*\subset\overline V^{\otimes(n-r)}$ has the same
 highest weight.
 \item For $\Sp(n)$ and $1\leq r\leq n$,
 $\bigwedge_0^rV\subset V^{\otimes r}$ is irreducible of highest weight
 $\omega_r$.
 \item The Cartan product of $H_\lambda$ and $H_\mu$ is irreducible of
 highest weight $\lambda+\mu$ and occurs in $H_\lambda\otimes H_\mu$
 \cite[Proposition~5.5.19(1) and Corollary~5.5.20]{GoodmanWallach}.
\end{enumerate}
\end{proposition}

For each of these compact groups, irreducible representations with the
same highest weight are equivalent.  For $\SO(2)$ this follows directly
from its characters.  In the other cases, differentiating the two
representations at the identity and extending complex-linearly gives
representations of the complexified Lie algebra with that same highest
weight.  By \cite[Theorem~3.2.5(2)]{GoodmanWallach}, there is an
isomorphism intertwining these Lie algebra actions.  Since the group
is connected, this isomorphism also intertwines the group actions.
The physical-degree formulas in \Cref{eq:physical-degree} are derived below.

\begin{proof}[Proof of \Cref{eq:physical-degree}]
A tensor of torus eigenvectors with weights $\nu_1,\ldots,\nu_d$
has weight $\nu_1+\cdots+\nu_d$.  Since the torus weight spaces decompose each
tensor factor, any irreducible occurring in a tensor product has its highest
weight among these sums \cite[Proposition~2.1.3, Corollary~3.2.3, and
Definition~3.2.4]{GoodmanWallach}.
The weights of the standard orthogonal module are
$0,\pm\varepsilon_i$ in odd dimension and $\pm\varepsilon_i$ in even
dimension.  Hence occurrence in $V^{\otimes d}$ forces
\[
 d\geq\sum_{i=1}^m\lambda_i\quad\text{in odd dimension},
 \qquad
 d\geq\sum_{i=1}^{m-1}\lambda_i+\abs{\lambda_m}
 \quad\text{in even dimension}.
\]
\enlargethispage{3\baselineskip}
Conversely, let $b_j$ denote the height of column $j$, with $b_j=0$
beyond the last column, in the diagram with
rows $(\lambda_1,\ldots,\lambda_m)$ or
$(\lambda_1,\ldots,\lambda_{m-1},\abs{\lambda_m})$.  Use
$\bigwedge^{b_j}V$, except that a length-$m$ even-orthogonal column uses
$\bigwedge_+^mV$ for $\lambda_m>0$ and $\bigwedge_-^mV$ for
$\lambda_m<0$.  The Cartan product of these factors has highest weight
$\lambda$ and occurs in $V^{\otimes\sum_{j\geq1}b_j}$.  Since $\sum_{j\geq1}b_j$ equals
the right-hand side of the corresponding inequality above, the lower bound
is attained.  For $\SO(2)$,
the weights $\pm1$ give degree $\abs k$.

For $\SU(n)$, fix a highest weight $\Lambda=\sum_{r=1}^{n-1}m_r\omega_r$.
For each $1\leq r<n$, take $m_r$ copies of the representation of highest
weight $\omega_r$, using $\bigwedge^rV_{\C,n}$ when $r\leq n-r$ and
$(\bigwedge^{n-r}V_{\C,n})^*$ otherwise.  Their Cartan product has
highest weight $\Lambda$ and occurs in a tensor product of
$\sum_{r=1}^{n-1}m_r\min\{r,n-r\}$ standard or conjugate-standard
factors.  Conversely, put
$a_i:=\sum_{r=i}^{n-1}m_r$ for $1\leq i<n$ and $a_n:=0$.  On the
$\SU(n)$ weight lattice $\mathbb Z^n/\mathbb Z(1,\ldots,1)$, define
\[
 \ell([b])\coloneqq\min_{h\in\mathbb Z}\sum_{i=1}^n\abs{b_i-h}.
\]
Since the classes of $\pm\varepsilon_i$ have length one, occurrence in $d$ standard
or conjugate-standard factors gives $d\geq\ell([a])$.  Put $N_s:=\#\{1\leq i\leq n\mid a_i\geq s\}$.  For
$h\in\mathbb Z_{\geq0}$,
\[
 \sum_{i=1}^n\abs{a_i-h}
 =\sum_{s=1}^{h}(n-N_s)+\sum_{s=h+1}^{\infty}N_s.
\]
The last $h$ with $N_h\geq n/2$ (or $0$) minimizes this sum; negative $h$
does not.  Since the diagram of $\{a_i\}$ has $m_r$ columns of length $r$,
\[
 \ell([a])=\sum_{s\geq1}\min\{N_s,n-N_s\}
 =\sum_{r=1}^{n-1}m_r\min\{r,n-r\}.
\]

The standard $\Sp(n)$ weights $\pm\varepsilon_i$ give
$d\geq\sum_{i=1}^n\lambda_i$.  For column lengths $b_j$, the Cartan product of
$\bigwedge_0^{b_j}V\subset V^{\otimes b_j}$ has highest weight $\lambda$
and uses $\sum_{j\geq1}b_j=\sum_{i=1}^n\lambda_i$ factors.
This completes the proof.
\end{proof}

\subsection{Casimir normalization}\label{app:casimir}

The formulas below supply the Casimir bounds in \Cref{prop:casimir-degree},
the heat-tail and Ricci normalizations used in
\Cref{lem:heat-tail,eq:ricci-bound}, and the Spin odd-sector estimate in
\Cref{prop:spin-odd-gap}.

Let $\rho$ be half the sum of the positive roots, for the positive root
system corresponding to the dominant weights used above.
The Casimir value is $\ip{\Lambda}{\Lambda+2\rho}$
\cite[Lemma~3.3.8]{GoodmanWallach}.  Thus, for an irreducible representation
of dominant highest weight $\Lambda$, the positive Laplacian in this invariant
inner-product normalization acts by $\ip{\Lambda}{\Lambda+2\rho}$.  For
$B_m$ ($\SO(2m+1)$) and $D_m$ ($\SO(2m)$), we use
$\abs{\varepsilon_i}^2=1$ and
\[
 \rho_B:=(m-1/2,m-3/2,\ldots,1/2),
 \qquad
 \rho_D:=(m-1,m-2,\ldots,0).
\]
For $C_n$ ($\Sp(n)$), we use $\abs{\varepsilon_i}^2=1/2$ and
$\rho_C:=\sum_{i=1}^n(n-i+1)\varepsilon_i$.  Write
$\Lambda=\sum_{i=1}^{d}\lambda_i\varepsilon_i$, where $d=\lfloor n/2\rfloor$
for the orthogonal groups and $d=n$ for $\Sp(n)$.  Direct expansion gives
\begin{align*}
 \ip{\Lambda}{\Lambda+2\rho}
 &=\sum_{i=1}^{\lfloor n/2\rfloor}\lambda_i(\lambda_i+n-2i)
 \quad\text{in types $B$ and $D$},\\
 \ip{\Lambda}{\Lambda+2\rho}
 &=\frac12\sum_{i=1}^n\lambda_i(\lambda_i+2n-2i+2)
 \quad\text{in type $C$}.
\end{align*}
For type $A$, writing $\Lambda=\sum_{r=1}^{n-1}m_r\omega_r$, the
fundamental-weight pairings
$\ip{\omega_r}{\omega_s}=\min\{r,s\}-rs/n$ and
$2\ip{\omega_r}{\rho}=r(n-r)$ give
\[
 \ip{\Lambda}{\Lambda+2\rho}
 =\sum_{r,s=1}^{n-1}m_rm_s\left(\min\{r,s\}-\frac{rs}{n}\right)
 +\sum_{r=1}^{n-1}m_rr(n-r).
\]
For $\SO(n)$, a torus tangent vector with angular velocities
$\theta_i$ has a rotation block with entries $-\theta_i,\theta_i$
off the diagonal for each $1\leq i\leq\lfloor n/2\rfloor$.  Its raw
Frobenius norm squared is $2\sum_{i=1}^{\lfloor n/2\rfloor}\theta_i^2$.
The dual metric on weights therefore has factor $1/2$ in these
coordinates.  For $\SU(n)$, the diagonal tangent vector
$\operatorname{diag}(i\theta_1,\ldots,i\theta_n)$ with
$\sum_{i=1}^{n}\theta_i=0$ has raw Frobenius norm squared
$\sum_{i=1}^n\theta_i^2$, so the dual metric is the usual Euclidean
one on the trace-zero hyperplane.  For $\Sp(n)$, the complex trace
form $\operatorname{Re}\Tr_{\C}(A^*B)$ in the defining representation
induces the dual inner product for which the long roots
$\pm2\varepsilon_i$ ($1\leq i\leq n$) have squared length $2$.  Under the
embedding defined in \Cref{eq:quaternionic-complex-embedding}, this form pulls
back to twice the raw quaternionic Frobenius form.  Consequently, the raw
unscaled Frobenius Casimir eigenvalue equals
$\frac12\ip{\Lambda}{\Lambda+2\rho}$ for $\mathbb K=\R$,
$\ip{\Lambda}{\Lambda+2\rho}$ for $\mathbb K=\C$, and
$2\ip{\Lambda}{\Lambda+2\rho}$ for $\mathbb K=\HH$,
with the inner product normalized as specified above in each case.
Replacing $g_{\mathrm{F},\mathbb K}$ by
$(r_{\mathbb K}n/2)g_{\mathrm{F},\mathbb K}$ divides each eigenvalue by
$r_{\mathbb K}n/2$. Thus, for the positive Laplacian of the metric
$(r_{\mathbb K}n/2)g_{\mathrm{F},\mathbb K}$ from \Cref{sec:upper-inclusion}, they are
\[
\begin{array}{ll}
 \mathbb K=\R:&\displaystyle
 \alpha_{\R,n}(\lambda)=\frac1n\sum_{i=1}^{\lfloor n/2\rfloor}\lambda_i(\lambda_i+n-2i),\\[4pt]
 \mathbb K=\C:&\displaystyle
 \alpha_{\C,n}(\Lambda)=\frac1n\left\{
 \sum_{r,s=1}^{n-1}m_rm_s\left(\min\{r,s\}-\frac{rs}{n}\right)
 +\sum_{r=1}^{n-1}m_rr(n-r)\right\},\\[5pt]
 \mathbb K=\HH:&\displaystyle
 \alpha_{\HH,n}(\lambda)=\frac1{2n}\sum_{i=1}^n\lambda_i(\lambda_i+2n-2i+2).
\end{array}
\]
Parametrize $\SO(2)$ by
$R_\theta:=\left(\begin{smallmatrix}\cos\theta&-\sin\theta\\\sin\theta&\cos\theta\end{smallmatrix}\right)$.
Then $\norm{R'_0}_{\mathrm{F},\R}^2=2$, hence the auxiliary metric is
$g_{\R,2}=g_{\mathrm{F},\R}=2\,d\theta^2$.  The positive Laplacian is
$-\tfrac12\partial_\theta^2$, and $e^{ik\theta}$ has eigenvalue $k^2/2$.
For $\SO(3)$, direct substitution of
$\abs{\varepsilon_1}^2=1$, $\rho=\varepsilon_1/2$, and
$\Lambda=\lambda\varepsilon_1$ gives
\[
 \alpha_{\R,3}(\lambda)
 =\frac13\ip{\lambda\varepsilon_1}{\lambda\varepsilon_1+2\rho}
 =\frac{\lambda(\lambda+1)}3.
\]
These low-rank values agree with the formula for $\alpha_{\R,n}$ above.

\begin{lemma}\label{lem:bi-invariant-ricci}
For the rescaled metrics $g_{\mathbb K,n}=(r_{\mathbb K}n/2)g_{\mathrm F,\mathbb K}$,
the Ricci tensors are
\[
 \operatorname{Ric}_{\R,n}=\frac{n-2}{2n}g_{\R,n},\qquad
 \operatorname{Ric}_{\C,n}=\frac12g_{\C,n},\qquad
 \operatorname{Ric}_{\HH,n}=\frac{n+1}{2n}g_{\HH,n}.
\]
In particular, $\operatorname{Ric}_{\mathbb K,n}\geq\tfrac14g_{\mathbb K,n}$
for $n\geq4$, as asserted in \eqref{eq:ricci-bound}.
\end{lemma}

\begin{proof}
For the raw Frobenius metrics, the Ricci tensor is a multiple of the metric
with coefficient $(n-2)/4$ on $\SO(n)$, $n/2$ on $\SU(n)$, and $n+1$ on $\Sp(n)$
\cite[Propositions~5.13--5.14]{Meckes}.
In the quaternionic calculation the inner product is
$\operatorname{Re}\Tr_{\HH}(X^*Y)$, which agrees with our raw metric.
Multiplying a metric by a constant leaves its Ricci tensor unchanged as a
$(0,2)$-tensor, so the coefficient relative to $g_{\mathbb K,n}$ is the
raw coefficient divided by $r_{\mathbb K}n/2$.
\end{proof}

\subsection{Contractions and harmonic realization}\label{app:harmonic-realization}

We use the tensor identifications and row--column pairings fixed in
\Cref{sec:finite-degree-transfer}.  We first describe the coefficient
map and the trace-one normalization for fixed vectors under diagonal
permutations.  We then give the contractions and restriction maps for
each of the three fields.

Put
$\Delta\mathfrak S_q:=\{(\sigma,\sigma)\mid\sigma\in\mathfrak S_q\}$, and
define $\Delta(\mathfrak S_a\times\mathfrak S_b)$ analogously.
Each diagonal subgroup acts by applying the same place
permutation to both tensor-power factors.  For complex $H$, write
$H^*:=\operatorname{Hom}_{\C}(H,\C)$.

For an arbitrary compact group $G$ and a finite-dimensional unitary
representation $\pi$ of $G$, let $\mathcal C_\pi\subset C(G;\C)$
denote the complex span of its matrix coefficients.

\begin{lemma}\label{lem:coefficient-map}
Let $\pi\colon G\to\UU(H_\pi)$ be an irreducible finite-dimensional complex
representation of a compact group $G$.  For $v\in H_\pi$ and $\varphi\in H_\pi^*$,
define the two coefficient maps on $H_\pi\otimes H_\pi^*$ by
\[
 \operatorname{coef}_\pi(v\otimes\varphi)(U):=\varphi(\pi(U)v),\qquad
 \operatorname{coef}_\pi^-(v\otimes\varphi)(U):=\varphi(\pi(U^{-1})v).
\]
Their ranges are $\mathcal C_\pi$ and $\mathcal C_{\pi^\vee}$, respectively,
where $\pi^\vee(U)\varphi:=\varphi\circ\pi(U^{-1})$.
For all $S,T\in H_\pi\otimes H_\pi^*$ and normalized Haar measure $\mu_G$,
\[
 \int_G \operatorname{coef}_\pi(S)(U)\,
 \overline{\operatorname{coef}_\pi(T)(U)}\,\dd\mu_G(U)
 =\frac{1}{\dim H_\pi}\ip{S}{T}_{H_\pi\otimes H_\pi^*}.
\]
Both maps are injective and intertwine the action
$((g,h)f)(U):=f(g^{-1}Uh)$ with the following actions on their common domain:
\[
\begin{aligned}
  (g,h)(v\otimes\varphi)
   &=\pi(h)v\otimes(\varphi\circ\pi(g^{-1})) &&\text{for }\operatorname{coef}_\pi,\\
 (g,h)(v\otimes\varphi)
   &=\pi(g)v\otimes(\varphi\circ\pi(h^{-1})) &&\text{for }\operatorname{coef}_\pi^-.
\end{aligned}
\]
Each range occurs with multiplicity one in $L^2(G,\mu_G;\C)$ as a
$G\times G$-module.
\end{lemma}

\begin{proof}
Schur orthogonality gives the integral identity and hence injectivity.
Inversion preserves Haar measure, so the second map is injective as well.
Its values are the coefficients
$(\pi^\vee(U)\varphi)(v)=\varphi(\pi(U^{-1})v)$ of the dual representation.
Substituting $g^{-1}Uh$ and its inverse $h^{-1}U^{-1}g$ in the two
coefficient formulas gives the stated actions.  Multiplicity one follows
from the Peter--Weyl decomposition
\cite[Corollary~4.10 and Theorem~4.20]{Knapp}.
\end{proof}

For each partition $\lambda\vdash q$, write $[\lambda]$ for the
corresponding irreducible complex Specht module of $\mathfrak S_q$.
Under $[\lambda]\otimes[\eta]^*\simeq
\operatorname{Hom}_{\C}([\eta],[\lambda])$, the diagonal fixed vectors
are precisely the intertwining maps.  Schur's lemma gives the first
identity below for $\lambda,\eta\vdash q$ and the second for
$\lambda,\eta\vdash a$ and $\mu,\nu\vdash b$:
\begin{align}
 ([\lambda]\otimes[\eta]^*)^{\Delta\mathfrak S_q}
 &\simeq\begin{cases}\C,&\lambda=\eta,\\0,&\lambda\ne\eta,
 \end{cases}
 \label{eq:specht-diagonal-invariants}\\
 (([\lambda]\otimes[\mu])\otimes([\eta]\otimes[\nu])^*)^{
 \Delta(\mathfrak S_a\times\mathfrak S_b)}
 &\simeq\begin{cases}\C,&(\lambda,\mu)=(\eta,\nu),\\0,&\text{otherwise}.
 \end{cases}
 \label{eq:specht-product-diagonal-invariants}
\end{align}
For $\lambda\vdash q$, set
\[
 \delta_\lambda\coloneqq(\dim[\lambda])^{-1}\operatorname{Id}_{[\lambda]}
 \in[\lambda]\otimes[\lambda]^*,
 \qquad
 \delta_{\lambda,\mu}\coloneqq\delta_\lambda\otimes\delta_\mu.
\]
Thus
\[
 \operatorname{tr}_{[\lambda]}(\delta_\lambda)
 =(\dim[\lambda])^{-1}\operatorname{tr}_{[\lambda]}
 \operatorname{Id}_{[\lambda]}=1,
 \qquad
 \operatorname{tr}(\delta_{\lambda,\mu})=1.
\]
The trace maps identify the invariant lines
$\C\delta_\lambda$ and $\C\delta_{\lambda,\mu}$ with $\C$,
sending $\delta_\lambda$ and $\delta_{\lambda,\mu}$ to $1$,
respectively.  Consequently the
coefficient-block identifications below introduce no extra factors
$\dim[\lambda]$ or $\dim[\mu]$.

For $\mathbb F\in\{\R,\HH\}$, use the row--column identifications
fixed in \Cref{sec:finite-degree-transfer}.  Put
$V_{\R}:=V_{\R,n}^{\C}$ and $V_{\HH}:=\C^{2n}$, and write
$\Phi_{\HH,n}:=\Psi_{\HH,n}$, using
$\iota_{\HH,n}^{\C}$ to identify
$W_{\HH,n}\otimes_{\R}\C$ with $M_{2n}(\C)$.
The bilinear forms are
$\beta_{\R,n}:=\beta_n^{\R}$ and
$\beta_{\HH,n}:=\omega_n$.

The quaternionic real form is
fixed by $\rho_{\HH,n}(X):=\mathsf J_n\overline X\mathsf J_n^{-1}$.
For $q\geq1$, define the conjugate-linear involution
$\rho_{\HH,n}^{(q)}$ on
$(W_{\HH,n}\otimes_{\R}\C)^{\odot q}$ by
\[
 \rho_{\HH,n}^{(q)}(X_1\odot\cdots\odot X_q)
 :=\rho_{\HH,n}(X_1)\odot\cdots\odot\rho_{\HH,n}(X_q).
\]
For $q=0$, set $\rho_{\HH,n}^{(0)}(z):=\overline z$ for $z\in\C$.
In the notation of the proof of \Cref{thm:moment-transfer}, set
$Q_{\HH,n}:=\mathsf B_{\HH,n}\colon(W_{\HH,n}\otimes_{\R}\C)^2\to\C$.
This is the complex-bilinear extension of the real inner product
$(A,B)\mapsto2\operatorname{Re}\Tr_{\HH}(A^*B)$ on $W_{\HH,n}$.
On pure tensors,
\begin{equation}\label{eq:quaternionic-product-form}
 Q_{\HH,n}(\Psi_{\HH,n}(x\otimes y),\Psi_{\HH,n}(x'\otimes y'))
 =\omega_n(x,x')\omega_n(y,y').
\end{equation}
For $\mathbb F\in\{\R,\HH\}$ and $1\leq r<s\leq q$, define
$c_{rs}^{\mathbb F} \colon V_{\mathbb F}^{\otimes q}
 \to V_{\mathbb F}^{\otimes(q-2)}$ by
\[
 c_{rs}^{\mathbb F}(v_1\otimes\cdots\otimes v_q)
 :=\beta_{\mathbb F,n}(v_r,v_s)v_1\otimes\cdots
 \widehat v_r\cdots\widehat v_s\cdots\otimes v_q,
\]
and put $\mathcal H_{\mathbb F,n,q}:=\bigcap_{1\leq r<s\leq q}\ker c_{rs}^{\mathbb F}$.
Apply $\Phi_{\mathbb F,n}^{-1}$ to each matrix factor, first identifying
it with a complex matrix by $\iota_{\HH,n}^{\C}$ when $\mathbb F=\HH$.
Collect the $q$ row factors in order, followed by the $q$ column factors
in the same order.  A permutation of the matrix factors therefore acts
by the same permutation on both lists.  On symmetric tensors this defines
\[
 \Theta_{\mathbb F,q}\colon
 W_{\mathbb F,n}^{\odot q}\otimes_{\R}\C
 \longrightarrow
 (V_{\mathbb F}^{\otimes q}\otimes V_{\mathbb F}^{\otimes q})^{
 \Delta\mathfrak S_q}.
\]
The left and right contractions are
\[
 \begin{aligned}
 C_{rs}^{\mathbb F,\mathrm L}&:=(c_{rs}^{\mathbb F}\otimes I)
 \Theta_{\mathbb F,q}\colon
 W_{\mathbb F,n}^{\odot q}\otimes\C\to
 V_{\mathbb F}^{\otimes(q-2)}\otimes V_{\mathbb F}^{\otimes q},\\
 C_{rs}^{\mathbb F,\mathrm R}&:=(I\otimes c_{rs}^{\mathbb F})
 \Theta_{\mathbb F,q}\colon
 W_{\mathbb F,n}^{\odot q}\otimes\C\to
 V_{\mathbb F}^{\otimes q}\otimes V_{\mathbb F}^{\otimes(q-2)}.
 \end{aligned}
\]
Thus
\begin{align}
 \mathscr T_{n,q,\C}^{\R}&:=\bigcap_{r<s}
 (\ker C_{rs}^{\R,\mathrm L}\cap\ker C_{rs}^{\R,\mathrm R}),
 \notag\\
 \mathscr T_{n,q,\C}^{\HH}&:=\bigcap_{r<s}
 (\ker C_{rs}^{\HH,\mathrm L}\cap\ker C_{rs}^{\HH,\mathrm R}),
 \notag\\
 \Theta_{\R,q}(\mathscr T_{n,q,\C}^{\R})
 &=(\mathcal H_{\R,n,q}\otimes\mathcal H_{\R,n,q})^{\Delta\mathfrak S_q},
 \label{eq:real-kernel-regrouping}\\
 \Theta_{\HH,q}(\mathscr T_{n,q,\C}^{\HH})
 &=(\mathcal H_{\HH,n,q}\otimes\mathcal H_{\HH,n,q})^{\Delta\mathfrak S_q},
 \label{eq:quaternionic-kernel-regrouping}\\
 \mathscr T_{n,q}^{\R}&=\mathscr T_{n,q,\C}^{\R}
 \cap W_{\R,n}^{\odot q},
 \label{eq:real-coefficient-form}\\
 \mathscr T_{n,q}^{\HH}&=\{T\in\mathscr T_{n,q,\C}^{\HH}\mid
 \rho_{\HH,n}^{(q)}T=T\}
 =\mathscr T_{n,q,\C}^{\HH}\cap W_{\HH,n}^{\odot q}.
 \label{eq:quaternionic-real-form}
\end{align}
For $\mathbb F\in\{\R,\HH\}$, the complex harmonic kernel is the
complexification of the real harmonic coefficient space:
\[
 \mathscr T_{n,q,\C}^{\mathbb F}
 =\mathscr T_{n,q}^{\mathbb F}\otimes_{\R}\C.
\]
Indeed, the defining kernel conditions are invariant under the
corresponding real structure, and their real fixed-point space is
$\mathscr T_{n,q}^{\mathbb F}$.
For $q=0,1$, there are no contractions, so each kernel is the full tensor space.

For $\mathbb F\in\{\R,\HH\}$, let
$b_{\mathbb F,n}\colon V_{\mathbb F}\to
(V_{\mathbb F})^*$ be the
$G_{\mathbb F}(n)$-equivariant map
\[
 b_{\mathbb F,n}(x)(z):=\beta_{\mathbb F,n}(x,z),
 \qquad
 \varepsilon_{\R}:=1,\quad\varepsilon_{\HH}:=-1.
\]
For $q\geq0$, write
\[
 \operatorname{ev}_{\mathbb F,n,q}\colon
 (V_{\mathbb F})^{\otimes q}\otimes
 ((V_{\mathbb F})^{\otimes q})^*\longrightarrow
 C(G_{\mathbb F}(n);\C),\qquad
 \operatorname{ev}_{\mathbb F,n,q}(v\otimes\varphi)(U)
 :=\varphi(U^{\otimes q}v).
\]
The action of $G_{\mathbb F}(n)\times G_{\mathbb F}(n)$ on the source of
$\Theta_{\mathbb F,q}$ is transported to
\[
 (g,h)(X\otimes Y):=g^{\otimes q}X\otimes h^{\otimes q}Y,
\]
whereas its action on the domain of $\operatorname{ev}_{\mathbb F,n,q}$ is
\[
 (g,h)(v\otimes\varphi):=h^{\otimes q}v\otimes
 (\varphi\circ g^{-\otimes q}).
\]
The induced action on functions is $((g,h)f)(U):=f(g^{-1}Uh)$.  Define the
product-group intertwiner
$J_{\mathbb F,n,q}\colon
 (V_{\mathbb F})^{\otimes q}\otimes
 (V_{\mathbb F})^{\otimes q}
 \to
 (V_{\mathbb F})^{\otimes q}\otimes
 ((V_{\mathbb F})^{\otimes q})^*$ by
\[
 J_{\mathbb F,n,q}(X\otimes Y)
 :=\varepsilon_{\mathbb F}^qY\otimes b_{\mathbb F,n}^{\otimes q}(X).
\]
Extend $J_{\mathbb F,n,q}$ by linearity from pure tensors to its full
domain.  To factor the harmonic restriction map, first use its evaluation
formula $T\mapsto (U\mapsto N_{\mathbb F,n}^{q/2}\ip{T}{U^{\otimes q}})$
on all of $W_{\mathbb F,n}^{\odot q}$ and extend it complex-linearly.
For $q=1$, the real and quaternionic calculations are, respectively,
\[
 \ip{xy^{\mathsf T}}{U}=x^{\mathsf T}Uy
 =\operatorname{ev}_{\R,n,1}(y\otimes b_{\R,n}(x))(U)
\]
and
\[
 Q_{\HH,n}(\Psi_{\HH,n}(x\otimes y),U)
 =-\omega_n(x,Uy)
 =\operatorname{ev}_{\HH,n,1}(-y\otimes b_{\HH,n}(x))(U).
\]
Multiplying the degree-one identities over $q$ factors gives the
factor $\varepsilon_{\mathbb F}^q$.  All slots are evaluated at the same
$U$, so every term in the symmetrization gives the same product.  The symmetrized
products of these rank-one matrices span the full complexified symmetric
power.  By linearity
and restriction to $\mathscr T_{n,q,\C}^{\mathbb F}$ we obtain
\[
 \operatorname{Res}_{n,q}^{\mathbb F}\otimes_{\R}\C
 =N_{\mathbb F,n}^{q/2}\operatorname{ev}_{\mathbb F,n,q}\circ
 J_{\mathbb F,n,q}\circ\Theta_{\mathbb F,q}
 \quad\text{on }\mathscr T_{n,q,\C}^{\mathbb F}.
\]
For $q=0$ each zeroth tensor power is $\C$, and both
$b_{\mathbb F,n}^{\otimes0}$ and $J_{\mathbb F,n,0}$ are its identity
map.  Thus the formula is the identity on constants.  For general $q$,
the factor swap and $b_{\mathbb F,n}^{\otimes q}$ intertwine the
diagonal permutation actions and hence preserve the corresponding
fixed subspaces.  To see the induced duality on the harmonic space,
put $jx=\overline x$ in the real case and $jx=\mathsf J_n\overline x$
in the quaternionic case.  Then
$\beta_{\mathbb F,n}(jx,jy)=\overline{\beta_{\mathbb F,n}(x,y)}$, so
$j^{\otimes q}$ preserves the common kernel of the contractions.
For a harmonic tensor $X$,
$\beta_{\mathbb F,n}^{\otimes q}(X,j^{\otimes q}X)
=\varepsilon_{\mathbb F}^q\norm X^2$.
The restricted pairing is therefore nondegenerate and identifies the
harmonic space with its dual.  In the quaternionic case,
$\Psi_{\HH,n}(x\otimes y)=xy^{\mathsf T}\mathsf J_n$ gives
\[
 \rho_{\HH,n}\bigl(\Psi_{\HH,n}(x\otimes y)\bigr)
 =\Psi_{\HH,n}(jx\otimes jy).
\]
Thus after regrouping, $\rho_{\HH,n}^{(q)}$ acts by
$j^{\otimes q}$ on both the row and the column factors.  Since
$j^2=-I$, the two signs $(-1)^q$ cancel when this action is squared.

For $\mathbb K=\C$, recall the bidegree decomposition
$W_{\C,n}\otimes_{\R}\C=W_{\C,n}^+\oplus W_{\C,n}^-$
from \Cref{sec:finite-degree-transfer}.  The following explicit
embeddings fix the evaluation convention.
Here $iA$ uses the original complex structure on $W_{\C,n}$, while
$i_{\mathrm c}$ denotes the imaginary scalar in $W_{\C,n}\otimes_{\R}\C$.
For $A\in M_n(\C)$, let $\overline A$ denote the corresponding element
of the conjugate vector space $\overline{M_n(\C)}$.  Define the
complex-linear isomorphisms $\iota_+$ and $\iota_-$ by
\[
 \begin{aligned}
 \iota_+&\colon M_n(\C)\longrightarrow W_{\C,n}^+,
 &\iota_+(A)&:=\tfrac12(A\otimes1-(iA)\otimes i_{\mathrm c}),\\
 \iota_-&\colon\overline{M_n(\C)}\longrightarrow W_{\C,n}^-,
 &\iota_-(\overline A)&:=\tfrac12(A\otimes1+(iA)\otimes i_{\mathrm c}).
 \end{aligned}
\]
Under the row--column identifications, $\iota_+(xy^*)$ corresponds to
$x\otimes\overline y$ and $\iota_-(\overline{zw^*})$ to $\overline z\otimes w$.
Let $B\colon(W_{\C,n}\otimes_{\R}\C)^2\to\C$ be the complex-bilinear
extension of $(A,C)\mapsto2\operatorname{Re}\operatorname{Tr}(A^*C)$
on $W_{\C,n}$.  Thus $B=\mathsf B_{\C,n}$ in the notation of the proof
of \Cref{thm:moment-transfer}.  For every $U\in\UU(n)$,
\[
 B(\iota_+(xy^*),U)=y^*U^{-1}x,\qquad
 B(\iota_-(\overline{zw^*}),U)=z^*Uw.
\]
Indeed, expanding the definitions of $\iota_+$ and $\iota_-$ and using
$\operatorname{Tr}(U^*xy^*)=y^*U^{-1}x$ proves both identities.
For $a,b\geq0$, put
\[
 \mathcal X_{n;a,b}^{\C}:=V_{\C,n}^{\otimes a}\otimes
 \overline V_{\C,n}^{\otimes b}.
\]
The bidegree spaces $\mathcal B_{n;a,b}^{\C}$ and
embeddings $j_{a,b}$ were defined in
\Cref{sec:finite-degree-transfer}.
On diagonal evaluation all factors are evaluated at the same $U$, so
the averaged symmetrizer in $j_{a,b}$ introduces no
binomial factor.  Using the identifications for $\iota_+$ and $\iota_-$
above, collect the row factors ($x$ or $\overline z$) in
$\mathcal X_{n;a,b}^{\C}$ and the column factors ($\overline y$ or $w$)
in $(\mathcal X_{n;a,b}^{\C})^*$.  In each list keep the factors from
the $a$ copies of $W_{\C,n}^+$ before those from the $b$ copies of
$W_{\C,n}^-$.  This defines
\[
 \Theta_{\C;a,b}\colon\mathcal B_{n;a,b}^{\C}\longrightarrow
 \left(\mathcal X_{n;a,b}^{\C}\otimes
 (\mathcal X_{n;a,b}^{\C})^*\right)^{\Delta(\mathfrak S_a\times\mathfrak S_b)}.
\]
Put $V:=V_{\C,n}$.  For $1\leq r\leq a$ and $1\leq s\leq b$, the left
and right evaluation maps are
\[
 \begin{aligned}
 C_{rs}^{\C,\mathrm L}\colon\mathcal B_{n;a,b}^{\C}&\to
 V^{\otimes(a-1)}\otimes\overline V^{\otimes a}\otimes
 \overline V^{\otimes(b-1)}\otimes V^{\otimes b},\\
 C_{rs}^{\C,\mathrm R}\colon\mathcal B_{n;a,b}^{\C}&\to
 V^{\otimes a}\otimes\overline V^{\otimes(a-1)}\otimes
 \overline V^{\otimes b}\otimes V^{\otimes(b-1)}.
\end{aligned}
\]
Write $\bm i=(i_1,\ldots,i_a)$, $\bm j=(j_1,\ldots,j_a)$,
$\bm k=(k_1,\ldots,k_b)$ and $\bm l=(l_1,\ldots,l_b)$.
A hat denotes omission of the indicated index.
For $T\in\mathcal B_{n;a,b}^{\C}$, denote its components by
$T_{i_1j_1;\ldots;i_aj_a;k_1l_1;\ldots;k_bl_b}$.
The components of the two contractions are then
{\small
\[
 \begin{aligned}
 (C_{rs}^{\C,\mathrm L}T)_{\bm i_{\widehat r};\bm j;
  \bm k_{\widehat s};\bm l}
 &=\sum_{u=1}^{n}T_{i_1j_1;\ldots;uj_r;\ldots;i_aj_a;
 k_1l_1;\ldots;ul_s;\ldots;k_bl_b},\\
 (C_{rs}^{\C,\mathrm R}T)_{\bm i;\bm j_{\widehat r};
  \bm k;\bm l_{\widehat s}}
 &=\sum_{u=1}^{n}T_{i_1j_1;\ldots;i_ru;\ldots;i_aj_a;
 k_1l_1;\ldots;k_su;\ldots;k_bl_b}.
 \end{aligned}
\]
}
Thus
\[
 \mathscr T_{n;a,b}^{\C}
 :=\bigcap_{\substack{1\leq r\leq a\\1\leq s\leq b}}(\ker C_{rs}^{\C,\mathrm L}\cap
 \ker C_{rs}^{\C,\mathrm R}),
\]
with the entire space $\mathcal B_{n;a,b}^{\C}$ when $a=0$ or $b=0$.
The row evaluation $e_{rs}^{\C}$ from $\mathcal X_{n;a,b}^{\C}$ to
$\mathcal X_{n;a-1,b-1}^{\C}$ is given by
\[
 (e_{rs}^{\C}X)_{\bm i_{\widehat r};\bm k_{\widehat s}}
 =\sum_{u=1}^{n}X_{i_1;\ldots;u;\ldots;i_a;k_1;\ldots;u;\ldots;k_b}.
\]
Put $\mathcal H_{n;a,b}^{\C}
:=\bigcap_{1\leq r\leq a,\,1\leq s\leq b}\ker e_{rs}^{\C}$.
Vanishing of all row contractions restricts the first tensor factor to
$\mathcal H_{n;a,b}^{\C}$.  In the second factor, the column conditions
on a functional $\varphi\in(\mathcal X_{n;a,b}^{\C})^*$ are
$\varphi\circ(e_{rs}^{\C})^*=0$ for every $1\leq r\leq a$ and
$1\leq s\leq b$.  Here the adjoint is taken with respect to the
tensor-product Hermitian inner products.  Since
$\operatorname{ran}((e_{rs}^{\C})^*)=(\ker e_{rs}^{\C})^\perp$,
these ranges span $(\mathcal H_{n;a,b}^{\C})^\perp$.
Thus a functional satisfies all column conditions precisely when it
vanishes on this orthogonal complement.  Restriction identifies these
functionals with $(\mathcal H_{n;a,b}^{\C})^*$, with inverse given by
extension by zero.  It follows that
\[
 \Theta_{\C;a,b}(\mathscr T_{n;a,b}^{\C})
 =\Bigl(\mathcal H_{n;a,b}^{\C}\otimes
 (\mathcal H_{n;a,b}^{\C})^*\Bigr)^{
 \Delta(\mathfrak S_a\times\mathfrak S_b)}.
\]
Let $\kappa_{\C,n}^{(q)}$ denote the conjugate-linear involution on
$(W_{\C,n}\otimes_{\R}\C)^{\odot q}$ induced by
$A\otimes z\mapsto A\otimes\overline z$.
It exchanges the bidegree $(a,b)$ and $(b,a)$ summands.
In the following direct sum and restriction formula, we identify
each bidegree space $\mathscr T_{n;a,b}^{\C}$ with its image
under $j_{a,b}$.  Thus
\begin{equation}\label{eq:complex-bidegree}
 \mathscr T_{n,q}^{\C}\otimes_{\R}\C
 =\bigoplus_{a+b=q}\mathscr T_{n;a,b}^{\C},\qquad
\mathscr T_{n,q}^{\C}
 =\left(\bigoplus_{a+b=q}\mathscr T_{n;a,b}^{\C}\right)^{\kappa_{\C,n}^{(q)}}.
\end{equation}
Let $\pi_{n;a,b}$ be the tensor-product representation of
$\UU(n)$ on $\mathcal X_{n;a,b}^{\C}$.

Define
$\operatorname{ev}_{n;a,b}^-\colon
\mathcal X_{n;a,b}^{\C}\otimes(\mathcal X_{n;a,b}^{\C})^*
\longrightarrow C(\UU(n);\C)$ by
\[
 \operatorname{ev}_{n;a,b}^-(v\otimes\varphi)(U)
 :=\varphi\bigl(\pi_{n;a,b}(U^{-1})v\bigr).
\]
For $g,h\in\UU(n)$, let $(g,h)$ act on the source by
\[
 (g,h)(v\otimes\varphi):=\pi_{n;a,b}(g)v\otimes
 \bigl(\varphi\circ\pi_{n;a,b}(h^{-1})\bigr)
\]
and on functions by $((g,h)f)(U):=f(g^{-1}Uh)$.
The evaluation map $\operatorname{ev}_{n;a,b}^-$ is equivariant.
Indeed, for every $S\in\mathcal X_{n;a,b}^{\C}\otimes(\mathcal X_{n;a,b}^{\C})^*$
and $g,h,U\in\UU(n)$,
\[
 \operatorname{ev}_{n;a,b}^-\bigl((g,h)S\bigr)(U)
 =\operatorname{ev}_{n;a,b}^-(S)(g^{-1}Uh).
\]
Since $\operatorname{Res}_{n,q}^{\C}$ takes values in
functions on $\SU(n)$, denote the restriction map by
$\operatorname{res}_{\SU(n)}\colon
C(\UU(n);\C)\to C(\SU(n);\C)$.
The two degree-one identities above, multiplied over the
factors and restricted to $\SU(n)$, give the exact formula
\[
 \left.(\operatorname{Res}_{n,q}^{\C}\otimes_{\R}\C)\right|_{
 \mathscr T_{n;a,b}^{\C}}
 =n^{q/2}\operatorname{res}_{\SU(n)}\circ
 \operatorname{ev}_{n;a,b}^-\circ\Theta_{\C;a,b},
 \qquad q=a+b.
\]
For $q=1$ and $U=\operatorname{diag}(i,-i,1)\in \SU(3)$, the identity
$B(\iota_+(xy^*),U)=y^*U^{-1}x$ evaluates $\iota_+(E_{11})$ as $-i$,
confirming the inverse convention.
For bidegree $(1,1)$, $j_{1,1}$ has the same diagonal evaluation as the
unsymmetrized tensor, so again no binomial factor occurs.

To verify the pure-chaos assertion in \Cref{prop:harmonic-input},
we use the following covariance-trace expansion.

Let $W$ be a finite-dimensional real Hilbert space and $q\geq2$,
and define the \emph{covariance trace}
$\operatorname{Tr}_W\colon W^{\odot q}\to W^{\odot (q-2)}$ by requiring, for an
orthonormal basis $\{e_i\}_{i=1}^{\dim W}$ and $u\in W^{\odot(q-2)}$,
\[
 \ip{\operatorname{Tr}_WT}{u}:=
 \sum_{i=1}^{\dim W}\ip{T}{e_i\otimes e_i\otimes u}.
\]
This definition is independent of the basis.  Put $\operatorname{Tr}_W^0T:=T$.
Let $Z$ be a centered Gaussian vector in $W$ with identity covariance,
and define the Wiener integrals $I_m^W$ using the isonormal process
$X^W(h):=\ip{Z}{h}_W$ for $h\in W$.  Then
\begin{equation}\label{eq:hermite-covariance-trace-expansion}
 \ip{T}{Z^{\otimes q}}
 =\sum_{r=0}^{\lfloor q/2\rfloor}\frac{q!}{2^rr!(q-2r)!}
 I_{q-2r}^W(\operatorname{Tr}_W^rT).
\end{equation}
This is \cite[Corollary~3.17 and Theorem~4.1]{JansonGaussian} in the
normalization of \Cref{eq:wiener-isometry-general}.

\begin{proof}[Proof of \Cref{prop:harmonic-input}]
For $\mathbb F\in\{\R,\HH\}$, the harmonic tensor space
$\mathcal H_{\mathbb F,n,q}=\bigcap_{1\leq r<s\leq q}\ker c_{rs}^{\mathbb F}$
has commuting actions of the classical group and $\mathfrak S_q$.
We use the respective stable ranges $2q<n$ for $\mathbb F=\R$ and
$q\leq n$ for $\mathbb F=\HH$.
For $\mathbb F=\R$, consider the $\OO(n)$-modules in the harmonic
decomposition of \cite[Theorems~10.2.9 and~10.2.12]{GoodmanWallach}.
On restriction to $\SO(n)$, a module splits only when $n$ is even and
the first column of its diagram has height $n/2$.  Two distinct diagrams
can give the same irreducible restriction only when their first columns
have complementary heights $h$ and $n-h$ and all other columns agree
\cite[Sections~5.5.5, 10.2.4, and~10.2.5]{GoodmanWallach}.
Here $h\leq q<n/2$ and $n-h>q$, so the restrictions are irreducible
and pairwise nonisomorphic.
For $\mathbb F=\HH$, the corresponding decomposition for
$\Sp(n)$ is given by \cite[Theorem~10.2.7]{GoodmanWallach}.
In either case, every partition $\lambda\vdash q$ occurs.  Writing
$V_{n,\lambda}^{\mathbb F}$ for the irreducible
$G_{\mathbb F}(n)$-module of highest weight $\lambda$, we obtain
\[
 \mathcal H_{\mathbb F,n,q}\simeq
 \bigoplus_{\lambda\vdash q}V_{n,\lambda}^{\mathbb F}\otimes[\lambda],
 \qquad
 \mathscr T_{n,q,\C}^{\mathbb F}\simeq
 \bigoplus_{\lambda\vdash q}V_{n,\lambda}^{\mathbb F}\otimes
 (V_{n,\lambda}^{\mathbb F})^*.
\]
For the second decomposition, apply $J_{\mathbb F,n,q}$ to the two
harmonic factors in
\eqref{eq:real-kernel-regrouping} and \eqref{eq:quaternionic-kernel-regrouping}.
It exchanges the factors and identifies their tensor product with
$\mathcal H_{\mathbb F,n,q}\otimes\mathcal H_{\mathbb F,n,q}^*$,
intertwining the diagonal $\mathfrak S_q$-actions.  In the quaternionic
case the identification with the dual uses
$h^{\mathsf T}\mathsf J_n=\mathsf J_nh^{-1}$.
By \eqref{eq:specht-diagonal-invariants}, the diagonal invariants in
$[\lambda]\otimes[\eta]^*$ form a line when $\lambda=\eta$ and vanish
otherwise, giving the stated sum.

By \eqref{eq:physical-degree}, each $V_{n,\lambda}^{\mathbb F}$ in this
sum has physical degree $\abs\lambda=q$.  Conversely, for $\SO(2m+1)$
and $\Sp(n)$, that formula makes each dominant weight of physical
degree $q$ a partition of $q$.  For $\SO(2m)$ with $m\geq2$, the stable
range gives $q<m$.  If $\lambda_m\ne0$, dominance gives
$\lambda_i\geq\abs{\lambda_m}\geq1$ for $1\leq i<m$, so
\eqref{eq:physical-degree} would give $q\geq m$.  Thus $\lambda_m=0$,
and the weight is again a partition of $q$.  For $\SO(2)$ the stable
range allows only $q=0$, and only the trivial character has that degree.

For $\mathbb K=\C$, the harmonic tensor space is
$\mathcal H_{n;a,b}^{\C}=\bigcap_{\substack{1\leq r\leq a\\1\leq s\leq b}}\ker e_{rs}^{\C}$, with the commuting
$\UU(n)$ action and place-permutation
$\mathfrak S_a\times\mathfrak S_b$ action.
For a partition $\lambda$, let $\ell(\lambda)$ denote the number
of its nonzero parts.  Put
\[
 \sigma_{\lambda,\mu}
 :=(\lambda_1,\ldots,\lambda_{\ell(\lambda)},0,\ldots,0,
 -\mu_{\ell(\mu)},\ldots,-\mu_1),
\]
and let $V_{n,[\lambda,\mu]}$ denote the irreducible $\UU(n)$ module with
highest-weight signature $\sigma_{\lambda,\mu}$.  
For $a+b=q$ and $2q<n$, each pair of partitions
$\lambda\vdash a$ and $\mu\vdash b$ satisfies
$\ell(\lambda)+\ell(\mu)\leq q<n$.
Thus \cite[Theorem~1.1(2), p.~62]{KoikeTensor} gives the following
multiplicity-free decomposition as a
$\UU(n)\times(\mathfrak S_a\times\mathfrak S_b)$-module:
\[
 \mathcal H_{n;a,b}^{\C}\simeq
 \bigoplus_{\lambda\vdash a,\,\mu\vdash b}
 V_{n,[\lambda,\mu]}\otimes[\lambda]\otimes[\mu].
\]
Now take the diagonal $\mathfrak S_a\times\mathfrak S_b$-invariants in
$\mathcal H_{n;a,b}^{\C}\otimes(\mathcal H_{n;a,b}^{\C})^*$.
By \eqref{eq:specht-product-diagonal-invariants}, only the terms in
which both partition labels agree contribute, and each contributes one
invariant line in the Specht factors.  Thus
\[
\mathscr T_{n;a,b}^{\C}\simeq
\bigoplus_{\lambda\vdash a,\,\mu\vdash b}
 V_{n,[\lambda,\mu]}\otimes V_{n,[\lambda,\mu]}^*.
\]
Put $\sigma=\sigma_{\lambda,\mu}$.  On restriction to $\SU(n)$ the
fundamental-weight coefficients in \eqref{eq:physical-degree} are
$m_r=\sigma_r-\sigma_{r+1}$ for $1\leq r<n$.  Since $2q<n$, the
positive entries lie strictly in the first half of the signature and
the negative entries strictly in the second half.  Summing the
successive differences with coefficients $\min\{r,n-r\}$ therefore gives
\[
 \deg_{\C,n}(V_{n,[\lambda,\mu]}|_{\SU(n)})
 =\sum_{r=1}^{n-1}\min\{r,n-r\}(\sigma_r-\sigma_{r+1})
 =\abs\lambda+\abs\mu=a+b=q.
\]
Consequently, these representations occur in bidegree $(a,b)$, but in no
bidegree $(r,s)$ with $r+s<q$.
Each such signature has at most $q$ nonzero coordinates.  Two signatures
restrict to the same $\SU(n)$ highest weight only if they differ by a
constant vector.  If $\sigma_{\lambda',\mu'}$ is a second such signature, then
\[
 \abs{\supp\sigma_{\lambda,\mu}
 \cup\supp\sigma_{\lambda',\mu'}}
 \leq2q<n.
\]
There is therefore a coordinate outside this union at which both signatures
vanish, so the constant is zero and the signatures agree.
Conversely, consider an irreducible $\SU(n)$ representation of physical
degree $q$, and represent its highest weight by integers
$c_1\geq\cdots\geq c_n$.
The proof of \Cref{eq:physical-degree} gives an integer $h$ such that
\[
 \sum_{i=1}^n\abs{c_i-h}=q.
\]
Let $\lambda$ consist of the positive entries of $(c_i-h)_{i=1}^n$,
and let $\mu$ consist of the absolute values of its negative entries
in reverse order.  Then $\abs\lambda+\abs\mu=q$ and
$(c_i-h)_{i=1}^n=\sigma_{\lambda,\mu}$.
Thus the listed representations exhaust all irreducible $\SU(n)$
representations of physical degree $q$.
Summing over $a+b=q$ and taking the fixed points in
\Cref{eq:complex-bidegree} therefore gives the required real space.

The real-form identities in
\Cref{eq:real-coefficient-form,eq:complex-bidegree,%
eq:quaternionic-real-form}
recover $\mathscr T_{n,q}^{\mathbb K}$ from
the complex coefficient spaces above.

We make explicit how these spaces are
identified with Peter--Weyl coefficient
spaces.  First let
$\mathbb F\in\{\R,\HH\}$ and fix
$\lambda\vdash q$.  Let $\pi$ be the
representation on $H_\pi:=V_{n,\lambda}^{\mathbb F}$.
By
\Cref{eq:real-kernel-regrouping,%
eq:quaternionic-kernel-regrouping},
the relevant tensors are obtained by
taking diagonal $\mathfrak S_q$-invariants
in the tensor product of two harmonic
modules.

The map $J_{\mathbb F,n,q}$ exchanges the
two tensor factors and identifies one
with its dual through
$b_{\mathbb F,n}$.
On an isotypic summand $H_\pi\otimes M$ with multiplicity space $M$,
the group acts by $\pi(U)\otimes I_M$.  Thus a coefficient with
multiplicity factors $m\in M$ and $\eta\in M^*$ acquires the factor
$\eta(m)=\operatorname{tr}(m\otimes\eta)$.  For $M=[\lambda]$ the
diagonal fixed line is $\C\delta_\lambda$, and $\delta_\lambda$ has
trace one.  Hence on the $\lambda$-summand the restriction map is
\[
\begin{aligned}
 &(H_\pi\otimes H_\pi^*)\otimes
 \C\delta_\lambda
 \xrightarrow{\ \operatorname{id}
 \otimes\operatorname{tr}_{[\lambda]}\ }
 H_\pi\otimes H_\pi^*,\\
 &H_\pi\otimes H_\pi^*
 \xrightarrow{\ N_{\mathbb F,n}^{q/2}
 \operatorname{coef}_\pi\ }
 \mathcal C_\pi.
\end{aligned}
\]
For $\mathbb K=\C$, fix $a+b=q$,
$\lambda\vdash a$, and $\mu\vdash b$.
Let $\pi$ be the representation of $\UU(n)$ on
$H_\pi:=V_{n,[\lambda,\mu]}$ and put
$\pi_0:=\pi|_{\SU(n)}$.
Since the center of $\UU(n)$ acts by scalars on the
irreducible module $H_\pi$ and
$\UU(n)=\{zI_n\mid |z|=1\}\,\SU(n)$,
the restricted representation $\pi_0$ is irreducible.
Taking $\Delta(\mathfrak S_a\times\mathfrak S_b)$
invariants gives the line
$\C\delta_{\lambda,\mu}$ in the
Specht factors.  In the following display,
$\operatorname{tr}$ denotes
$\operatorname{tr}_{[\lambda]}\otimes
\operatorname{tr}_{[\mu]}$.
The exact restriction identity involving
$\operatorname{res}_{\SU(n)}\circ
\operatorname{ev}_{n;a,b}^{-}$ then gives
\[
\begin{aligned}
 &(H_\pi\otimes H_\pi^*)\otimes
 \C\delta_{\lambda,\mu}
 \xrightarrow{\ \operatorname{id}
 \otimes\operatorname{tr}\ }
 H_\pi\otimes H_\pi^*,\\
 &H_\pi\otimes H_\pi^*
 \xrightarrow{\ n^{q/2}
 \operatorname{coef}_{\pi_0}^{-}\ }
 \mathcal C_{\pi_0^\vee}.
\end{aligned}
\]
The inverse convention is essential:
the resulting coefficient block is that
of the contragredient representation
$\pi_0^\vee$ of $\SU(n)$.
Its physical degree is still $q$,
since physical degree is invariant
under duality.
Indeed, duality exchanges the labels
$(\lambda,\mu)$ and $(\mu,\lambda)$,
so summing over all $a+b=q$ exhausts
all physical-degree-$q$ coefficient blocks.

By \Cref{lem:coefficient-map}, each
coefficient map is an isomorphism onto
its range.  As shown above, when $2q<n$, distinct signatures
$\sigma_{\lambda,\mu}$ with $\abs\lambda+\abs\mu=q$ restrict to
distinct $\SU(n)$ highest weights.
They therefore give distinct coefficient spaces on $\SU(n)$.  For
$T\in\mathscr T_{n,q}^{\mathbb K}\otimes_{\R}\C$, let $\overline T$ be
its conjugate relative to the real coefficient space, given by $\rho_{\HH,n}^{(q)}T$
in the quaternionic case and $\kappa_{\C,n}^{(q)}T$ in the complex case.
Since evaluation sends real tensors to real-valued functions, its complexification satisfies
\[
 ((\operatorname{Res}_{n,q}^{\mathbb K}\otimes_{\R}\C)\overline T)(U)
 =\overline{((\operatorname{Res}_{n,q}^{\mathbb K}\otimes_{\R}\C)T)(U)}
 \qquad(U\in G_{\mathbb K}(n)).
\]
Restricting to the fixed points of these conjugations gives the asserted
real-linear isomorphism
 $\operatorname{Res}_{n,q}^{\mathbb K}
 \colon \mathscr T_{n,q}^{\mathbb K}
 \longrightarrow
 \mathscr R_{n,q}^{\mathbb K}$.
Finally, coefficient spaces of distinct
physical degrees are orthogonal by the
Peter--Weyl theorem.

For the pure-chaos assertion, it suffices to consider $q\geq2$.
For $\mathbb F\in\{\R,\HH\}$ and $T\in\mathscr T_{n,q}^{\mathbb F}$,
contract slots $1,2$ in both factors of $\Theta_{\mathbb F,q}T$.
The remaining slots retain their order $3,\ldots,q$.  Invariance under
simultaneous permutations gives the same contraction, after relabelling,
for any other pair of slots.  In the real case this gives
\begin{equation}\label{eq:real-covariance-trace-factorization}
 \Theta_{\R,q-2}(\operatorname{Tr}_{W_{\R,n}}T)
 =(c_{12}^{\R}\otimes c_{12}^{\R})\Theta_{\R,q}T
 =(I\otimes c_{12}^{\R})C_{12}^{\R,\mathrm L}T=0,
\end{equation}
and \Cref{eq:quaternionic-product-form} gives
\begin{equation}\label{eq:quaternionic-covariance-trace-factorization}
 \Theta_{\HH,q-2}(\operatorname{Tr}_{W_{\HH,n}}T)
 =(c_{12}^{\HH}\otimes c_{12}^{\HH})\Theta_{\HH,q}T
 =(I\otimes c_{12}^{\HH})C_{12}^{\HH,\mathrm L}T=0.
\end{equation}
For $\mathbb K=\C$, extend the covariance trace complex-linearly.
For the matrix units $E_{ij}$, set
$e_{ij}^+:=\iota_+(E_{ij})$ and
$e_{ij}^-:=\iota_-(\overline{E_{ij}})$.
The complex-bilinear extension $B$ of the real inner product on
$W_{\C,n}$ satisfies
\[
 B(e_{ij}^+,e_{kl}^+)=B(e_{ij}^-,e_{kl}^-)=0,\qquad
 B(e_{ij}^+,e_{kl}^-)=B(e_{kl}^-,e_{ij}^+)
 =\delta_{ik}\delta_{jl}.
\]
The covariance trace contracts the first two matrix factors using $B$.
Let $T\in\mathscr T_{n,q}^{\C}$ and use
$T^{\C}=\sum_{a+b=q}j_{a,b}(T^{a,b})$.
Fix $a,b\geq1$ with $a+b=q$.  Write
$(T^{a,b})_{\bm i,\bm j;\bm k,\bm l}$ for the coefficients
in the tensor-product basis
$\bigotimes_{r=1}^{a}e_{i_rj_r}^+
 \otimes\bigotimes_{s=1}^{b}e_{k_sl_s}^-$.
Define $R^{a,b}\in\mathcal B_{n;a-1,b-1}^{\C}$ by
\[
 (R^{a,b})_{\bm i,\bm j;\bm k,\bm l}
 :=\sum_{v=1}^n\sum_{u=1}^n
 (T^{a,b})_{(u,\bm i),(v,\bm j);(u,\bm k),(v,\bm l)}.
\]
Here $\bm i,\bm j$ have length $a-1$, $\bm k,\bm l$ have
length $b-1$, and all entries lie in $\{1,\ldots,n\}$;
$(u,\bm i)$ denotes the tuple obtained by prepending $u$ to
$\bm i$.  This formula contracts both the row and column indices
of the first plus factor with those of the first minus factor.
For each fixed $v$, the inner sum is a coefficient of
$C_{11}^{\C,\mathrm L}T^{a,b}$, which is zero by the
harmonic condition.  Hence $R^{a,b}=0$.

In the averaged symmetrization $j_{a,b}$, exactly $2ab$ of the
$q(q-1)$ ordered choices for the first two factors have opposite
signs.  Since $T^{a,b}$ is symmetric within each group of factors,
each such choice leaves the same symmetrized contraction.
Therefore
\begin{equation}\label{eq:complex-covariance-trace-factorization}
 \operatorname{Tr}_{W_{\C,n}}
 \bigl(j_{a,b}(T^{a,b})\bigr)
 =\frac{2ab}{q(q-1)}\,
 j_{a-1,b-1}(R^{a,b})=0.
\end{equation}
If $ab=0$, the trace is zero because $B$ vanishes on pairs of
factors of the same sign.  Summing over $a+b=q$ gives
$\operatorname{Tr}_{W_{\C,n}}T^{\C}=0$.
\Cref{eq:real-covariance-trace-factorization,%
eq:complex-covariance-trace-factorization,%
eq:quaternionic-covariance-trace-factorization} therefore show that
$\operatorname{Tr}_{W_{\mathbb K,n}}T=0$ in every field, so all iterated
traces vanish.  Thus \Cref{eq:hermite-covariance-trace-expansion} reduces to
its $r=0$ term $I_{n,q}^{\mathbb K}(T)$, normalized as in
\Cref{prop:harmonic-input}.
This completes the proof.
\end{proof}

\subsection{Weingarten estimates}\label{app:weingarten}

The estimates in this subsection provide the Haar--Gaussian moment transfer
in \Cref{thm:moment-transfer} and the fixed-degree product comparison in
\Cref{prop:fixed-degree-calculus}.

Define the \emph{complex-bilinear evaluation}
$\epsilon\colon V_{\C,n}\times\overline V_{\C,n}\to\C$ by
$\epsilon(x,\overline y):=y^*x$.
Its bilinear norm is $1$, since
$\abs{y^*x}\leq\norm x\norm y$ with equality for $x=y$ of norm one.
Let $\widetilde\epsilon\colon V_{\C,n}\otimes\overline V_{\C,n}\to\C$
be the linear functional on the Hilbert tensor product induced by $\epsilon$.
For the standard basis $\{e_i\}_{i=1}^n$ of $\C^n$, set
$w:=\sum_{i=1}^n e_i\otimes\overline e_i$.  Then
$\widetilde\epsilon(x\otimes\overline y)=y^*x=\ip{x\otimes\overline y}{w}$,
so $w$ is its Riesz vector.  The $n$ summands of $w$ are orthonormal,
giving $\norm{\widetilde\epsilon}=\norm w=\sqrt n$.

Let $\mathcal P_2(2k)$ be the set of partitions of
$\{1,\ldots,2k\}$ into unordered pairs.
For $k\geq0$, put
\[
 I_{\R,k}:=I_{\HH,k}:=\mathcal P_2(2k),\qquad
 I_{\C,k}:=\mathfrak S_k,
\]
with singleton sets at $k=0$; operator norms are on
$\ell^2(I_{\mathbb K,k})$.  For $p\in\mathcal P_2(2k)$, order its pairs
upward as $\{a_r,b_r\}$, where $a_r<b_r$ and $a_1<\cdots<a_k$, and let
$\varepsilon_p$ be the sign of $(a_1,b_1,\ldots,a_k,b_k)$.  For pairings $p,q$, let $\ell(p,q)$ be the number of connected
components of the multigraph whose edges are the pairs in $p$ and $q$
(a common pair gives two parallel edges).  Each component is an even
cycle.  For permutations $\sigma,\tau$, let $c(\sigma^{-1}\tau)$ be
the number of cycles, including fixed points, of $\sigma^{-1}\tau$.  Set
\[
 G_{n,k}^{\R}(p,q):=n^{\ell(p,q)},\qquad
 G_{n,k}^{\C}(\sigma,\tau):=n^{c(\sigma^{-1}\tau)}.
\]
Using the embedding $\iota_{\HH,n}$ from
\Cref{eq:quaternionic-complex-embedding}, for
$\bm i=(i_1,\ldots,i_{2k})\in\{1,\ldots,2n\}^{2k}$, set
\[
 \Delta_{\bm i}^{p}
 :=\prod_{\{a,b\}\in p,\,a<b}(\mathsf J_n)_{i_ai_b},\qquad
 G_{n,k}^{\HH}(p,q):=\sum_{\bm i}\Delta_{\bm i}^p\Delta_{\bm i}^q.
\]
Equivalently,
\begin{equation}\label{eq:symplectic-gram}
 G_{n,k}^{\HH}(p,q)
 =(-1)^k\varepsilon_p\varepsilon_q(-2n)^{\ell(p,q)}.
\end{equation}
This is the signed Brauer convention of \cite[Section~4]{CollinsSniady}.
On $\ell^2(I_{\mathbb K,k})$, let $\mathsf S_{\mathbb K,k}:=I$ for
$\mathbb K=\R,\C$ and
$\mathsf S_{\HH,k}e_p:=\varepsilon_pe_p$ for $\mathbb K=\HH$.  Put
\[
 \widehat G_{n,k}^{\mathbb K}\coloneqq
 N_{\mathbb K,n}^{-k}\mathsf S_{\mathbb K,k}
 G_{n,k}^{\mathbb K}\mathsf S_{\mathbb K,k}.
\]
When $\widehat G_{n,k}^{\mathbb K}$ is invertible, let
$\widehat\Wg_{n,k}^{\mathbb K}:=(\widehat G_{n,k}^{\mathbb K})^{-1}$.

For $p\in\mathcal P_2(2k)$ and multi-indices $\bm i,\bm j$, put
$\delta_{\bm i}^p:=\prod_{\{a,b\}\in p}\mathbf1_{\{i_a=i_b\}}$.
Below $(Z_{\HH,n})_{ij}$ means the $(i,j)$ entry of
$\iota_{\HH,n}(Z_{\HH,n})$.

\begin{lemma}\label{lem:fieldwise-haar-wick}
Fix $k\geq0$.  The Gaussian moments below hold for every $n$; the Haar
moments are asserted for those $n$ for which $\widehat G_{n,k}^{\mathbb K}$
is invertible, which is the case for all sufficiently large $n$ by
\Cref{prop:normalized-weingarten}.
In each of the three cases below, the numbered identity is
the Weingarten formula for Haar integration, and the unnumbered
identity is the corresponding Gaussian Wick formula.
All indices in the following identities are arbitrary: $i_r,j_r$
range over $\{1,\ldots,n\}$ in the real case;
$i_r,j_r,i'_r,j'_r$ range over $\{1,\ldots,n\}$ in the complex case;
and $i_r,j_r$ range over $\{1,\ldots,2n\}$ in the quaternionic case.
In the real case,
\begin{align}
 \E_{\OO(n)}\prod_{r=1}^{2k}(\sqrt n\,U_{i_rj_r})
 &=\sum_{p,q\in\mathcal P_2(2k)}
 \widehat\Wg_{n,k}^{\R}(p,q)\delta_{\bm i}^p\delta_{\bm j}^q,
 \label{eq:weingarten-real}\\
 \E\prod_{r=1}^{2k}(Z_{\R,n})_{i_rj_r}
 &=\sum_{p\in\mathcal P_2(2k)}\delta_{\bm i}^p\delta_{\bm j}^p.
 \notag
\end{align}
In the balanced complex case,
\begin{equation}\label{eq:weingarten-complex}
\begin{aligned}
 &\E_{\UU(n)}\prod_{r=1}^k(\sqrt n\,U_{i_rj_r})
 \prod_{r=1}^k(\sqrt n\,\overline U_{i'_rj'_r})\\
 &\quad=\sum_{\sigma,\tau\in\mathfrak S_k}
 \widehat\Wg_{n,k}^{\C}(\sigma,\tau)
 \prod_{r=1}^k\delta_{i_r,i'_{\sigma(r)}}
 \prod_{r=1}^k\delta_{j_r,j'_{\tau(r)}},
\end{aligned}
\end{equation}
\[
 \E\prod_{r=1}^k(Z_{\C,n})_{i_rj_r}
 \prod_{r=1}^k\overline{(Z_{\C,n})_{i'_rj'_r}}
 =\sum_{\sigma\in\mathfrak S_k}
 \prod_{r=1}^k\delta_{i_r,i'_{\sigma(r)}}
 \prod_{r=1}^k\delta_{j_r,j'_{\sigma(r)}}.
\]
In the quaternionic case,
\begin{align}
 \E_{\Sp(n)}\prod_{r=1}^{2k}
 (\sqrt{2n}\,\iota_{\HH,n}(U)_{i_rj_r})
 &=\sum_{p,q\in\mathcal P_2(2k)}
 \widehat\Wg_{n,k}^{\HH}(p,q)
 (\varepsilon_p\Delta_{\bm i}^p)
 (\varepsilon_q\Delta_{\bm j}^q),
 \label{eq:weingarten-quaternionic}\\
 \E\prod_{r=1}^{2k}(Z_{\HH,n})_{i_rj_r}
 &=\sum_{p\in\mathcal P_2(2k)}
 (\varepsilon_p\Delta_{\bm i}^p)
 (\varepsilon_p\Delta_{\bm j}^p).
 \notag
\end{align}
Odd real and quaternionic moments and unbalanced complex moments vanish.
\end{lemma}

The Haar formulas follow from
\cite[Corollaries~2.4 and~3.4, Theorems~3.9 and~3.13, and Section~4]{CollinsSniady}.
The factors $n^k$ and $(2n)^k$ are absorbed into
$\widehat\Wg_{n,k}^{\mathbb K}$.

For the Gaussian moments, apply Wick's formula to the entries of
$Z_{\mathbb K,n}$.  In the complex case the only nonzero pairings
are between an entry and its conjugate at the same indices, since
$\E[(Z_{\C,n})_{ij}\overline{(Z_{\C,n})_{k\ell}}]
=\delta_{ik}\delta_{j\ell}$ and
$\E[(Z_{\C,n})_{ij}(Z_{\C,n})_{k\ell}]=0$.
In the quaternionic case write $Z_{\HH,n}=A+B\mathbf j$ with complex
matrices $A,B$.  For the real inner product
$2\operatorname{Re}\Tr_{\HH}(X^*Y)$, identity covariance means that
the real and imaginary parts of all entries of $A$ and $B$ are independent
centered Gaussians of variance $1/2$.  Thus the block formula
\eqref{eq:quaternionic-complex-embedding} for
$Z=\iota_{\HH,n}(Z_{\HH,n})$ gives
\[
 \E[Z_{ij}Z_{k\ell}]
 =(\mathsf J_n)_{ik}(\mathsf J_n)_{j\ell},
 \qquad 1\leq i,j,k,\ell\leq 2n.
\]
Each Wick pairing $p$ thus pairs both the row and the column indices
according to $p$, giving $\Delta_{\bm i}^p\Delta_{\bm j}^p$.
This equals $(\varepsilon_p\Delta_{\bm i}^p)(\varepsilon_p\Delta_{\bm j}^p)$
because $\varepsilon_p^2=1$.

\begin{proposition}\label{prop:normalized-weingarten}
For $k=0$, both normalized coefficient operators are the identity on the
one-dimensional coefficient space.  For $k\geq1$, put
$L_k:=\max\{(2k-1)!!-1,k!-1\}$.  If
$L_k/N_{\mathbb K,n}\leq1/2$, then $\widehat G_{n,k}^{\mathbb K}$ is
invertible, so $\widehat\Wg_{n,k}^{\mathbb K}$ is defined, and
\[
 \norm{\widehat G_{n,k}^{\mathbb K}-I}_{\mathrm{op}}
 \leq\frac{L_k}{N_{\mathbb K,n}},
 \qquad
 \norm{\widehat\Wg_{n,k}^{\mathbb K}-I}_{\mathrm{op}}
 \leq\frac{2L_k}{N_{\mathbb K,n}}.
\]
After conjugation by $\mathsf S_{\mathbb K,k}$, the scaled Haar coefficient operator is
$\widehat\Wg_{n,k}^{\mathbb K}$ and the Wick coefficient operator is $I$.
\end{proposition}

\begin{proof}
For $k=0$ the claim is immediate.  For $k\geq1$, diagonal Gram entries have
absolute value $N_{\mathbb K,n}^k$, while nondiagonal pairings have at most
$k-1$ loops and nonidentity permutations at most $k-1$ cycles.  The
conjugation by $\mathsf S_{\HH,k}$ removes the pairing-dependent factors
$\varepsilon_p\varepsilon_q$ in \Cref{eq:symplectic-gram}, so
$\widehat G^{\HH}_{n,k}(p,q)=(-1)^{k+\ell(p,q)}(2n)^{\ell(p,q)-k}$; the
diagonal is one and every non-diagonal entry has absolute value at most
$(2n)^{-1}$.  Thus $E_{n,k}^{\mathbb K}:=\widehat G_{n,k}^{\mathbb K}-I$
has zero diagonal, and each row has at most $L_k$ off-diagonal entries,
each of absolute value at most $N_{\mathbb K,n}^{-1}$.
Since $E_{n,k}^{\mathbb K}$ is real symmetric, its $\ell^2$ operator
norm is bounded by its maximum absolute row sum.  Hence
$\norm{E_{n,k}^{\mathbb K}}_{\mathrm{op}}\leq L_k/N_{\mathbb K,n}$.
The inverse bound follows from
$(I+E)^{-1}-I=-E(I+E)^{-1}$ and
$\norm{(I+E)^{-1}}_{\mathrm{op}}\leq2$.
This completes the proof.
\end{proof}

We specify the contractions used in the next lemma.
Let $m\geq1$ and $r_a\geq0$, $1\leq a\leq m$, be integers, and let
$H_{a,j}$, $1\leq j\leq r_a$, be finite-dimensional Hilbert spaces
over a common scalar field $\mathbb F\in\{\R,\C\}$.
For tensors
$T_a\in\bigotimes_{j=1}^{r_a}H_{a,j}$, the set of factor labels is
\[
 \mathcal S:=\{(a,j)\mid 1\leq a\leq m,\ 1\leq j\leq r_a\}.
\]
Choose a set $\mathcal E$ of pairs of labels from $\mathcal S$,
written $e=((a,j),(b,\ell))$ with $a<b$, such that each label
occurs in at most one pair.
For each $e$, fix a bilinear pairing
$\beta_e\colon H_{a,j}\times H_{b,\ell}\to\mathbb F$.
The allowed pairings are the real inner product or its complex-bilinear
extension, evaluation between a Hilbert space and its dual in either
order, and $(x,y)\mapsto x^{\mathsf T}\mathsf J_ny$ on
$\C^{2n}\times\C^{2n}$.  For a complex Hilbert space $H$,
evaluation on $H\times\overline H$ is
$(x,\overline y)\mapsto\ip{x}{y}_H$, with the inner product
linear in its first argument.
Thus each pairing satisfies $|\beta_e(x,y)|\leq\norm x\norm y$.
The associated multigraph has vertices $1,\ldots,m$ and one edge
between $a$ and $b$ for each $e=((a,j),(b,\ell))$.
There are no self-edges, but parallel edges and cycles are allowed.

Let $\mathcal S_0$ consist of the labels that occur in no pair
of $\mathcal E$.
For pure tensors $T_a=\bigotimes_{j=1}^{r_a}x_{a,j}$, define
\[
 \operatorname{Contr}(T_1,\ldots,T_m)
 :=\left(\prod_{e=((a,j),(b,\ell))\in\mathcal E}
 \beta_e(x_{a,j},x_{b,\ell})\right)
 \bigotimes_{(a,j)\in\mathcal S_0}x_{a,j},
\]
where the remaining labels are in lexicographic order, and extend
multilinearly to arbitrary $T_a$.  Empty tensor products mean
$\mathbb F$, so the result is a scalar when $\mathcal S_0=\emptyset$.

\begin{lemma}\label{lem:network}
For all tensors $T_a\in\bigotimes_{j=1}^{r_a}H_{a,j}$ ($1\leq a\leq m$), the contraction just defined satisfies
\[
 \norm{\operatorname{Contr}(T_1,\ldots,T_m)}
 \leq\prod_{a=1}^m\norm{T_a}.
\]
The norm on the left is the Hilbert tensor norm on
$\bigotimes_{(a,j)\in\mathcal S_0}H_{a,j}$, or absolute value
if $\mathcal S_0=\emptyset$.
\end{lemma}

\begin{proof}
Choose compatible orthonormal bases at the endpoints of each edge,
using dual bases for dual evaluation and the standard bases for
symplectic pairings.  At each symplectic edge, absorb the unitary
matrix $\mathsf J_n$ into its second endpoint factor.
Since each factor belongs to at most one edge, these changes
preserve every tensor norm and make each pairing a sum over
matching basis indices.

Take two adjacent vertices and contract all edges between them at once.
Write their tensors as $A_{\alpha\beta}$ and $B_{\beta\gamma}$, where
$\beta$ lists all the shared indices and $\alpha,\gamma$ list their
remaining indices.  The resulting tensor satisfies
\[
 \sum_{\alpha,\gamma}\left|\sum_\beta
     A_{\alpha\beta}B_{\beta\gamma}\right|^2
 \leq\sum_{\alpha,\gamma}
     \left(\sum_\beta|A_{\alpha\beta}|^2\right)
     \left(\sum_\beta|B_{\beta\gamma}|^2\right)
 =\norm A^2\norm B^2.
\]
Replace these two vertices by the resulting tensor.  Since all edges
between them have been contracted, this operation creates no self-edge.
Repeat until every connected component has one vertex.  The norm of a
tensor product over disconnected components is the product of their
norms.  This proves the stated bound, also when no index remains and the
result is a scalar.  This completes the proof.
\end{proof}

\subsection{Primitive contractions}\label{app:primitive}

We first prove \Cref{lem:contraction-stability} by showing that the
defining row and column contractions of $K\otimes_r u$ vanish at each
$n$ whenever $K$ is harmonic.  We then prove that, for a bounded sequence
$\{K_n\}_{n\in I}$ of harmonic tensors of degree $q\geq1$, the class
$[K_n]_{\mathcal U}$ is primitive if and only if its self-contractions
satisfy $\lim_{\mathcal U}\norm{K_n\otimes_r K_n}=0$ for every $1\leq r<q$.

\begin{proof}[Proof of \Cref{lem:contraction-stability}]
Let $K\in\mathscr T_{n,q}^{\mathbb K}$, $1\leq r<q$, and
$u\in W_{\mathbb K,n}^{\odot r}$.
The tensor $L_{K,r}u=K\otimes_ru$ is symmetric in its $q-r$ remaining
matrix slots.  Apply one of the defining left or right contractions to
two of these remaining slots.  In coordinates, this contraction is a
sum over two row or two column indices belonging to $K$.  The contraction
with $u$ sums only over the $r$ other matrix slots.  The two finite sums
therefore commute.  The first sum is a defining contraction of $K$ and
is zero.  This argument applies after complexification in the complex
and quaternionic cases, with the evaluation or symplectic coefficients
specified in \Cref{app:harmonic-realization}.  Thus
$L_{K,r}u\in\mathscr T_{n,q-r}^{\mathbb K}$.

In the underlying real Hilbert tensor spaces, symmetry of $K$ gives
\[
 \ip{L_{K,r}u}{v}
 =\ip{K}{\Sym(u\otimes v)}
 =\ip{u}{L_{K,q-r}v} \qquad (v\in W_{\mathbb K,n}^{\odot (q-r)}).
\]
Consequently, $L_{K,r}^*=L_{K,q-r}$, whose range is contained in
$\mathscr T_{n,r}^{\mathbb K}$ by the same argument.
The first range inclusion gives
$\operatorname{Har}_{n,q-r}^{\mathbb K}L_{K,r}=L_{K,r}$.
The second implies that $L_{K,r}$ vanishes on the orthogonal complement
of $\mathscr T_{n,r}^{\mathbb K}$.  These identities give
\Cref{eq:flattening-factorization}, including the equality of operator
norms.  This completes the proof.
\end{proof}

\begin{proof}[Proof of the primitive criterion \Cref{eq:primitive-criterion}]
For bounded harmonic sequences $u_n$ and $v_n$ of degrees $r$ and $q-r$,
\Cref{eq:graded-product} gives
\[
 \ip{[K_n]_{\mathcal U}}{[u_n]_{\mathcal U}\diamond[v_n]_{\mathcal U}}
 =\lim_{\mathcal U}q!\ip{L_{K_n,r}u_n}{v_n}.
\]
If $\norm{L_{K_n,r}}_{\mathrm{op}}\to0$ along $\mathcal U$ for every
$1\leq r<q$,
this inner product vanishes for every decomposable vector.  By the
closed-span definition of $\operatorname{Dec}_q^{\mathbb K}$,
$[K_n]_{\mathcal U}$ is primitive.

Conversely, suppose that $[K_n]_{\mathcal U}$ is primitive and fix
$1\leq r<q$.  By \eqref{eq:flattening-factorization}, restricting
$L_{K_n,r}$ to $\mathscr T_{n,r}^{\mathbb K}$ leaves its operator norm
unchanged.  If this subspace is nonzero, choose a unit vector
$u_n\in\mathscr T_{n,r}^{\mathbb K}$ with
$\norm{L_{K_n,r}u_n}\geq\norm{L_{K_n,r}}_{\mathrm{op}}-n^{-1}$.
Set $v_n:=L_{K_n,r}u_n/\norm{L_{K_n,r}u_n}$ if $L_{K_n,r}u_n\ne0$
and $v_n:=0$ otherwise.  If $\mathscr T_{n,r}^{\mathbb K}=\{0\}$,
\eqref{eq:flattening-factorization} gives $L_{K_n,r}=0$, and we set
$u_n=v_n=0$.  Their harmonic conditions and bounded norms define
classes in weights $r$ and $q-r$.  Primitivity and the preceding identity
imply that $q!\lim_{\mathcal U}\norm{L_{K_n,r}u_n}=0$.
Thus $\norm{L_{K_n,r}}_{\mathrm{op}}\to0$ along $\mathcal U$.

For completeness, regard the contraction map $L_{K,r}$ as a matrix
equipped with its Frobenius norm.  Write $\sigma_1,\ldots,\sigma_l$
for its positive singular values, counted with multiplicity, where
$l=\operatorname{rank}L_{K,r}$.  In $K\otimes_rK$, group the
$q-r$ free indices of the first copy of $K$ as a row index and those of
the second copy as a column index.  Summation over the $r$ contracted
indices gives the matrix $L_{K,r}L_{K,r}^*$.  Hence
\[
 \norm K^2=\sum_{j=1}^l\sigma_j^2,\qquad
 \norm{K\otimes_rK}^2=\norm{L_{K,r}L_{K,r}^*}_{\mathrm F}^2
 =\sum_{j=1}^l\sigma_j^4.
\]
It follows that
\[
 \norm{L_{K,r}}_{\mathrm{op}}^4
 \leq\norm{K\otimes_rK}^2
 \leq\norm{L_{K,r}}_{\mathrm{op}}^2\norm K^2.
\]
For bounded $K_n$, these inequalities prove the equivalence with
vanishing self-contractions.  This completes the proof.
\end{proof}

Let $\{S_n\}_{n\in I}$ and $\{T_n\}_{n\in I}$ be bounded sequences of
harmonic tensors in $\mathscr T_{n,p}^{\mathbb K}$ and
$\mathscr T_{n,q}^{\mathbb K}$, respectively, with primitive classes.
For $1\leq a\leq\min\{p,q\}$, expand the squared norm of
$S_n\otimes_a T_n$ in an orthonormal basis of $W_{\mathbb K,n}$.
Summing first over the $p-a$ free slots of the two copies of $S_n$ and
the $q-a$ free slots of the two copies of $T_n$ leaves two tensors in
$W_{\mathbb K,n}^{\otimes 2a}$ with the same ordering of their slots.
Taking their inner product gives
\[
 \begin{aligned}
 \norm{S_n\otimes_aT_n}^2
 &=\ip{S_n\otimes_{p-a}S_n}{T_n\otimes_{q-a}T_n}\\
 &\leq\norm{S_n\otimes_{p-a}S_n}\,\norm{T_n\otimes_{q-a}T_n}.
 \end{aligned}
\]
Unless $a=p=q$, at least one contraction on the right has order strictly
between zero and the degree of its tensor.  Its norm tends to zero along
$\mathcal U$ by the primitive criterion, while the other factor remains bounded.
Thus $\lim_{\mathcal U}\norm{S_n\otimes_aT_n}=0$ unless $a=p=q$.

We now consider the product of the Wiener integrals of two symmetrized
tensors over the real Hilbert space $W_{\mathbb K,n}$.
Let $K_{n,1},\ldots,K_{n,r}$ and $L_{n,1},\ldots,L_{n,t}$ represent
primitive classes of weights $s_1,\ldots,s_r$ and $u_1,\ldots,u_t$,
respectively.  Denote the two lists of labels by
$\beta=(1,\ldots,r)$ and $\gamma=(r+1,\ldots,r+t)$, with
$K_{n,i}$ at label $i$ and $L_{n,j}$ at label $r+j$.
For any subtuple $\alpha$ of their concatenation, let
$\widetilde B_{n,\alpha}$ be the symmetrized tensor product
of its factors, with $\widetilde B_{n,\emptyset}=1$.  Put
$p=\operatorname{wt}(\beta)$ and $q=\operatorname{wt}(\gamma)$.

A partial matching $M$ pairs distinct positions on the left with distinct
positions on the right.  Let $\mathfrak M_{r,t}^{=}$ consist of those
matchings for which $s_i=u_j$ at each pair $(i,j)$.  Deleting all paired
positions from the two lists leaves a tuple $\delta_M$ of weight
$h(M)=\operatorname{wt}(\delta_M)$.  With
$c_{n,M}=\prod_{(i,j)\in M}s_i!\ip{K_{n,i}}{L_{n,j}}$, we claim that
\begin{equation}\label{eq:matrix-gaussian-matching-limit}
 \lim_{\mathcal U}\Bigl\|
 I_{n,p}^{\mathbb K}(\widetilde B_{n,\beta})
 I_{n,q}^{\mathbb K}(\widetilde B_{n,\gamma})
 -\sum_{M\in\mathfrak M_{r,t}^{=}}c_{n,M}
 I_{n,h(M)}^{\mathbb K}(\widetilde B_{n,\delta_M})
 \Bigr\|_2=0.
\end{equation}

To see this, expand the product by \eqref{eq:matrix-wiener-product}.
In the term of contraction order $a$, a matching of $a$ slots on each
side occurs $a!(p-a)!(q-a)!$ times in the two symmetrizations.  Indeed,
the $a$ matched pairs and the two lists of free slots may each be ordered
arbitrarily.  The coefficient of each such matching is therefore
\[
 \frac{a!\binom pa\binom qa}{p!\,q!}\,a!(p-a)!(q-a)!=1.
\]
If exactly $b>0$ slots of $K_{n,i}$ are paired with slots of $L_{n,j}$,
first contract all $b$ of these pairs.  The preceding estimate for
$S_n\otimes_b T_n$ gives
$\lim_{\mathcal U}\norm{K_{n,i}\otimes_b L_{n,j}}=0$ unless
$b=s_i=u_j$.  No edge between these two tensors remains, so
\Cref{lem:network} bounds the norm after the remaining contractions
by $\norm{K_{n,i}\otimes_b L_{n,j}}$ times the bounded norms of
the other tensors.  Symmetrizing the remaining slots preserves this bound.
There are only finitely many slot matchings, and
$\norm{I_{n,h}^{\mathbb K}(T)}_2=\sqrt{h!}\norm T$ for each order $h$.
Thus all terms with a partial contraction of a pair of tensors
vanish in $L^2$ along $\mathcal U$.

The remaining slot matchings pair whole tensors of the same weight
and leave the others untouched.  Two tensors of weight $s$ can be paired
in $s!$ ways, each giving their tensor inner product by symmetry.
Multiplying these factors yields $c_{n,M}$, and symmetrizing the unpaired
tensors gives $\widetilde B_{n,\delta_M}$.  This proves
\eqref{eq:matrix-gaussian-matching-limit}, including the scalar case
when no slots remain.

\begin{proof}[Proof of \Cref{prop:primitive-block-gram}]
Take both tuples to have weight $q$.  By \eqref{eq:graded-product},
replacing the harmonic coefficients by their symmetrized tensors
changes $q!\ip{B_{n,\beta}}{B_{n,\gamma}}$ by a quantity tending to
zero along $\mathcal U$.  Applying \eqref{eq:wiener-isometry-general}
with $H=W_{\mathbb K,n}$ to the symmetrized tensors gives
\[
 q!\ip{\widetilde B_{n,\beta}}{\widetilde B_{n,\gamma}}
 =\E_{\mathbb P_{\mathbb K,n}}\!\left[
 I_{n,q}^{\mathbb K}(\widetilde B_{n,\beta})
 I_{n,q}^{\mathbb K}(\widetilde B_{n,\gamma})\right].
\]
Taking expectations in the approximation \eqref{eq:matrix-gaussian-matching-limit} leaves
only matchings with $h(M)=0$, since all integrals of positive order
are centered.  Such a matching pairs every tensor and hence requires
$r=t$.  Each pair of weight $s_i=u_j$ contributes
$\lim_{\mathcal U}s_i!\ip{K_{n,i}}{L_{n,j}}=\ip{\kappa_i}{\eta_j}$,
where $\kappa_i=[K_{n,i}]_{\mathcal U}$ and $\eta_j=[L_{n,j}]_{\mathcal U}$.
Classes of different weights are orthogonal, so summing over all permutations
gives exactly \eqref{eq:primitive-block-gram}.
\end{proof}

\section{Semigroup domain details}\label{app:semigroup-domain}

We give the domain and approximation arguments used to pass from the
heat semigroups on the groups to the weighted Gaussian semigroup.

For $T_r=P_{\mathbb K,n,r}$ or $Q_r^{\mathbb K,E}$, write
$T_r=e^{rL}$, where $L$ is its nonpositive self-adjoint generator.
The smooth cores are $C^\infty(G_{\mathbb K}(n))$ and,
on the Gaussian side, functions of the form
$\varphi(W_E(h_1),\ldots,W_E(h_m))$ with
$h_j\in E_{s_j}$ ($s_j\geq1$) and
$\varphi\in C_b^\infty(\R^m)$ ($m\geq1$), respectively.
Here $C_b^\infty$ consists of bounded smooth functions all of whose
derivatives are bounded.

To compare the Gaussian smooth core with the polynomial core, choose an
orthonormal basis $e_1,\ldots,e_d$ of a finite-dimensional graded subspace
of $E$, with $e_i\in E_{s_i}$ for $1\leq i\leq d$.  Set $X_i:=W_E(e_i)$.
The vector $X=(X_1,\ldots,X_d)$ has law $\gamma^d$, so for any polynomial
$p\colon\R^d\to\R$ we identify the cylinder function $p(X_1,\ldots,X_d)$
with $x\mapsto p(x)$ on $(\R^d,\gamma^d)$, where $x=(x_1,\ldots,x_d)$.  Choose
$\chi\in C_c^\infty(\R^d)$ equal to one near the origin and put
$p_R(x)=p(x)\chi(x/R)$.  As $R\to\infty$, $p_R\to p$ in the form norm
$(\norm{p}_2^2+\sum_{i=1}^d s_i\norm{\partial_i p}_2^2)^{1/2}$.
Also $Lp_R\to Lp$ in $L^2$, since on these coordinates
$L=\sum_{i=1}^d s_i(\partial_i^2-x_i\partial_i)$.
Both convergences follow by the product rule and Gaussian integrability
of polynomials.  Both semigroups are Markov and $L^p$-contractive for
$r\geq0$ and $1\leq p\leq\infty$.

\Needspace{14\baselineskip}
Let $B$ be a nonnegative self-adjoint operator on $L^2$.
For $h\in L^2$, let $\rho_h$ be its \emph{spectral measure}, defined for
Borel sets $S\subset[0,\infty)$ by
$\rho_h(S):=\norm{\mathbf1_S(B)h}_2^2$.
For any Borel function $\phi$, spectral calculus gives
\[
 h\in\operatorname{Dom}(\phi(B))
 \quad\Longleftrightarrow\quad
 \int_{[0,\infty)}\abs{\phi(\lambda)}^2
 \,\dd\rho_h(\lambda)<\infty.
\]
On this domain,
\begin{equation}\label{eq:spectral-calculus-form}
 \norm{\phi(B)h}_2^2
 =\int_{[0,\infty)}\abs{\phi(\lambda)}^2
 \,\dd\rho_h(\lambda).
\end{equation}
In particular,
\[
 h\in\operatorname{Dom}(B^{1/2})
 \Longleftrightarrow\int_{[0,\infty)}\lambda\,\dd\rho_h(\lambda)<\infty,
 \qquad
 \norm{B^{1/2}h}_2^2=\int_{[0,\infty)}\lambda\,\dd\rho_h(\lambda).
\]

On either smooth core specified above, define the
bilinear map $\mathscr C^T$ by
\[
 \mathscr C^T(f,g):=\frac12(L(fg)-fLg-gLf),
 \qquad \mathscr C^T(f):=\mathscr C^T(f,f).
\]
The carr\'e du champ $\mathscr C^T(f)$ has an $L^1$-continuous
extension in the form norm from each smooth core.  It is
$\mathscr C_{\mathbb K,n}(f)$ on $H^1_{\mathbb K,n}$ and
$\mathscr C_{\mathrm w}^{\mathbb K}(f)$ on
$\operatorname{Dom}((\mathcal A_{\mathrm w}^{\mathbb K,E})^{1/2})$.
For the group applications below, normalized Riemannian volume is
$\mu_{G_{\mathbb K}(n)}$ for each bi-invariant metric and $\mu_{\Spin(n)}$ for
the pullback metric on $\Spin(n)$, since these normalized
volumes are Haar measures.

\begin{lemma}\label{lem:compact-riemannian-lipschitz-form}
Let $(M,g)$ be a compact Riemannian manifold with normalized volume measure
$\mu$,
and let $\mathcal E_g$ be the closed form of its positive Laplacian obtained by
closing $C^\infty(M)$.  If $f\colon M\to\R$ is $L_0$-Lipschitz for $d_g$, then $f$ belongs to
$\operatorname{Dom}(\mathcal E_g)$, its weak differential satisfies
$\abs{df}=\norm{\nabla^g f}_g\leq L_0$ a.e., and
\[
 \mathcal E_g(f)=\int_M\norm{\nabla^g f}_g^2\,d\mu.
\]
Every isometry of $(M,g)$ preserves the closed form $\mathcal E_g$.
\end{lemma}

\begin{proof}
By Rademacher's theorem in local charts
\cite[p.~26]{ShioyaMMG}, $f$ has weak first derivatives and
$\norm{\nabla^g f}_g\leq L_0$ a.e.
A finite smooth partition of unity and local mollification yield
smooth functions converging to $f$ together with their gradients
in $L^2$.  Thus $f$ belongs to the closed form domain, and
passing to the limit in the smooth energy identity gives
\[
 \mathcal E_g(f)=\int_M\norm{\nabla^g f}_g^2\,\dd\mu.
\]
Every isometry preserves volume and the energy of smooth
functions, and hence preserves the closed form.
\end{proof}

\begin{proof}[Proof of \Cref{prop:group-hypercontractivity-gradient}]
Fix $\mathbb K\in\{\R,\C,\HH\}$ and $n\geq4$, and write
$P_t:=P_{\mathbb K,n,t}$ for the heat semigroup of $g_{\mathbb K,n}$.
The group is compact and connected, so $P_t$ preserves constants and is
ergodic for normalized Haar measure.  Let $g:=g_{\mathbb K,n}$ and let
$L$ be the generator of $P_t$, so $Lf=\Delta_g f$ for smooth $f$.
By Bochner's identity and the Ricci lower bound \eqref{eq:ricci-bound},
every $f\in C^\infty(G_{\mathbb K}(n);\R)$ satisfies
\[
 \tfrac12 L\bigl(\norm{\nabla^g f}_g^2\bigr)
 -\ip{\nabla^g f}{\nabla^g(Lf)}_g
 \geq\tfrac14\norm{\nabla^g f}_g^2.
\]
This is the Bakry--\'Emery curvature-dimension condition
$\mathrm{CD}(\rho,\infty)$ for $L$ with $\rho=1/4$.  The logarithmic Sobolev
inequality and its hypercontractive form
\cite[Proposition~5.7.1 and Theorem~5.2.3]{bakry-gentil-ledoux2014}
give $\norm{P_tf}_q\leq\norm f_p$ whenever
$q-1\leq(p-1)e^{2\rho t}=(p-1)e^{t/2}$.  This proves (1).

For smooth $f$, the gradient estimate under the same curvature bound
\cite[Corollary~3.3.19]{bakry-gentil-ledoux2014} gives
\[
 \mathscr C_{\mathbb K,n}(P_tf)
 \leq e^{-t/2}P_t\mathscr C_{\mathbb K,n}(f),
\]
since $2\rho=1/2$.  For $f\in H^1_{\mathbb K,n}$, take smooth functions
converging to $f$ in the form norm.  The squared gradient is continuous
from this norm to $L^1$, and $P_t$ is contractive in both norms, so the
inequality passes to the limit in $L^1$.  Finally, if $f$ is
$L_0$-Lipschitz for the rescaled Riemannian distance, then
\Cref{lem:compact-riemannian-lipschitz-form} gives $f\in H^1_{\mathbb K,n}$
and $\mathscr C_{\mathbb K,n}(f)\leq L_0^2$ a.e.
Positivity and $P_t1=1$ give the same bound for $P_tf$, proving (2).
\end{proof}

\begin{proof}[Proof of \Cref{lem:bounded-multiplier-transfer}]
Fix $q\geq0$.  For all sufficiently large $n\in I$, we have $n\geq4$ and $n>2q$.
The degree-$q$ estimate in \Cref{lem:heat-tail} and $\norm{b_n}_2\leq R$ give
\[
 \lim_{\mathcal U}
 \norm{\operatorname{pr}_{n,q}^{\mathrm{phys},\mathbb K}u_{n,t}
 -e^{-tq}\operatorname{pr}_{n,q}^{\mathrm{phys},\mathbb K}b_n}_2=0.
\]
By \eqref{eq:fock-representative-norm}, the two degree-$q$ sequences
have the same representative, namely $e^{-tq}\Pi_q^{\mathbb K}B
=\Pi_q^{\mathbb K}H$.  Taking the orthogonal sum over $q\geq0$ shows
that $H$ represents $\{u_{n,t}\}_{n\in I}$, which is uniformly
$L^2$-bounded since $\abs{u_{n,t}}\leq R$.  For each integer $D\geq0$, set
$u_{n,t}^{(D)}:=\operatorname{pr}_{n,\leq D}^{\mathrm{phys},\mathbb K}u_{n,t}$.
The Fock representative of $\{u_{n,t}^{(D)}\}_{n\in I}$ is then
$\Pi_{\leq D}^{\mathbb K}H$.

Let $\{v_n\}$ have physical degree at most $L$, be uniformly $L^2$-bounded,
and have Fock representative $V$.  Put
$p:=1+e^{t/4}>2$ and $r:=2p/(p-2)$, so that
$1/2=1/p+1/r$.
By \Cref{prop:fixed-degree-calculus}(4), $\norm{v_n}_r$ is uniformly
bounded for all sufficiently large $n$.  On the Gaussian side, put
$\tau:=\tfrac12\log(r-1)$.  Since $Q_\tau^{\mathbb K}$ acts by
$e^{-\tau q}$ on weight $q$ and $V$ has weights at most $L$, we have
$V=Q_\tau^{\mathbb K}(\sum_{q=0}^L e^{\tau q}\Pi_q^{\mathbb K}V)$.
Now \eqref{eq:gaussian-hypercontractivity} with exponents $2$ and
$r=1+e^{2\tau}$, followed by orthogonality, gives
\[
 \norm V_r\leq\left\|\sum_{q=0}^L e^{\tau q}\Pi_q^{\mathbb K}V\right\|_2
 \leq e^{\tau L}\norm V_2.
\]
By \Cref{lem:heat-tail}, both remainders tend to zero in $L^p$ as
$D\to\infty$, with input bound $\norm B_2$ on the Gaussian side.
H\"older's inequality and the $L^r$ bounds for $v_n$ and $V$ give
\[
 \lim_{D\to\infty}\lim_{\mathcal U}
 \norm{(u_{n,t}-u_{n,t}^{(D)})v_n}_2=0,
 \qquad
 \lim_{D\to\infty}\norm{(H-\Pi_{\leq D}^{\mathbb K}H)V}_2=0.
\]
Choose an orthonormal basis $e_1,\ldots,e_d$ of a finite-dimensional
graded subspace of $E^{\mathbb K}$ with $e_i\in E_{s_i}^{\mathbb K}$,
and set $X_i:=W^{\mathbb K}(e_i)$ for $1\leq i\leq d$.
Every polynomial in $X_1,\ldots,X_d$ is a finite linear combination
of Hermite products $\prod_{i=1}^d\mathrm{He}_{\alpha_i}(X_i)$.
For nonnegative integers $\alpha_1,\ldots,\alpha_d$, this product has
physical weight $\sum_{i=1}^d s_i\alpha_i$.
Thus each such polynomial $V$ has only finitely many physical weights.
As in the proof of \Cref{lem:ordinary-product-recovery}, applying
$\operatorname{Res}_{n,q}^{\mathbb K}$ to the coefficient tensors in each
of these weights and summing gives a uniformly $L^2$-bounded sequence
$\{v_n\}_{n\in I}$ of bounded physical degree with Fock representative $V$.
For each
fixed $D$, \Cref{lem:ordinary-product-recovery} identifies the Fock
representative of $u_{n,t}^{(D)}v_n$ as $(\Pi_{\leq D}^{\mathbb K}H)V$.
By \eqref{eq:fock-representative-norm},
$\norm{(\Pi_{\leq D}^{\mathbb K}H)V}_2
=\lim_{\mathcal U}\norm{u_{n,t}^{(D)}v_n}_2$ and
$\norm{V}_2=\lim_{\mathcal U}\norm{v_n}_2$.  Since $\abs{u_{n,t}}\leq R$,
the two preceding tail limits now give, as $D\to\infty$,
\[
 \norm{HV}_2\leq R\norm V_2
\]
for every such polynomial $V$.  As the finite-dimensional graded subspace
varies, these polynomials are dense in $L^2(\Omega,\mathcal F^{\mathbb K},\mathbb P;\R)$.
For $\delta>0$,
choose $V_j$ from this class to approximate
$\mathbf1_{\{\abs H>R+\delta\}}$ in $L^2$.  Passing to a subsequence makes
$V_j$ converge almost surely to that indicator.
The multiplier estimate gives $\norm{HV_j}_2\leq R\norm{V_j}_2$.
Fatou's lemma and $L^2$ convergence on the right therefore give
$(R+\delta)^2\mathbb P(\abs H>R+\delta)\leq
R^2\mathbb P(\abs H>R+\delta)$.  Positive rational $\delta$ give
\Cref{eq:bounded-fock-image}.
This completes the proof.
\end{proof}

\begin{proof}[Proof of \Cref{lem:transportable-operations}]
\noindent\textbf{(1)}
By \Cref{lem:bounded-multiplier-transfer}, $H$ is the Fock representative
of $\{u_{n,t}\}_{n\in I}$ and $\abs H\leq R$ a.e.  Thus the truncations
$\{u_{n,t}^{(D)}\}_{n\in I}$ have representative $\Pi_{\leq D}^{\mathbb K}H$.
Use this pair in \eqref{eq:transportable-approximation} and let $D\to\infty$.
Both errors tend to zero by \Cref{lem:heat-tail}.

\noindent\textbf{(2)}
First choose a uniformly $L^2$-bounded sequence
$\{a_n\}_{n\in I}$ of physical degree at most some $L$ and its Fock
representative $A$ such that the pair $(\{a_n\}_{n\in I},A)$ approximates
$(\{w_n\}_{n\in I},W_0)$ in \Cref{eq:transportable-approximation}.
Fix this approximating pair, and truncate $u_{n,t}$ and $H$ at degree
$D\geq L$.  The group error satisfies
\[
 \norm{u_{n,t}w_n-u_{n,t}^{(D)}a_n}_2
 \leq R\norm{w_n-a_n}_2
      +\norm{(u_{n,t}-u_{n,t}^{(D)})a_n}_2.
\]
The analogous Gaussian bound has terms
$R\norm{W_0-A}_2$ and
$\norm{(H-\Pi_{\leq D}^{\mathbb K}H)A}_2$.
For this fixed pair, H\"older's inequality and the heat-tail estimates
in the preceding proof give
\[
 \lim_{D\to\infty}\lim_{\mathcal U}
 \norm{(u_{n,t}-u_{n,t}^{(D)})a_n}_2=0,
 \qquad
 \lim_{D\to\infty}\norm{(H-\Pi_{\leq D}^{\mathbb K}H)A}_2=0.
\]
For each fixed $D$, \Cref{lem:ordinary-product-recovery} identifies
$(\Pi_{\leq D}^{\mathbb K}H)A$ as the Fock representative of
$u_{n,t}^{(D)}a_n$.  Choosing the approximating pair with sufficiently
small error and then taking $D$ sufficiently large proves
transportability of the product.

\noindent\textbf{(3)}
For $r=0$ we have $P_{\mathbb K,n,0}w_n=w_n$ and $Q_0^{\mathbb K}W_0=W_0$.
Fix $r>0$ and $\delta>0$.  Choose $(\{a_n\},A)$ as in
\eqref{eq:transportable-approximation}.  Then
$P_{\mathbb K,n,r}a_n$ has the same degree bound, since the
heat semigroup commutes with the physical-degree projections.
The fixed-degree estimate in \Cref{lem:heat-tail} shows that its
Fock representative is $Q_r^{\mathbb K}A$.
Both semigroups are $L^2$-contractive, so
\[
 \begin{aligned}
 &\lim_{\mathcal U}
 \norm{P_{\mathbb K,n,r}w_n-P_{\mathbb K,n,r}a_n}_2
 +\norm{Q_r^{\mathbb K}W_0-Q_r^{\mathbb K}A}_2\\
 &\qquad\leq\lim_{\mathcal U}\norm{w_n-a_n}_2
                    +\norm{W_0-A}_2<\delta.
 \end{aligned}
\]
This proves that $(\{P_{\mathbb K,n,r}w_n\},Q_r^{\mathbb K}W_0)$
is transportable.

If in addition $\abs{w_n}\leq S$ a.e., then $\{w_n\}_{n\in I}$
is a bounded input sequence with Fock representative $W_0$, as shown
after \Cref{def:transportable-pair}.  Thus
$(\{P_{\mathbb K,n,r}w_n\}_{n\in I},Q_r^{\mathbb K}W_0)$ satisfies
the definition of a bounded heat-packet pair.

Finally, the projection of $w_n$ onto degree zero is its Haar mean.
Its scalar ultralimit is the weight-zero component of $W_0$, so
\[
 \lim_{\mathcal U}\int_{G_{\mathbb K}(n)} w_n\,\dd\mu_{G_{\mathbb K}(n)}
 =\Pi_0^{\mathbb K}W_0=\E_{\mathbb P}W_0.
\]
This proves \Cref{eq:transportable-expectation}.
This completes the proof.
\end{proof}

\begin{proof}[Proof of \Cref{lem:closed-subspace-derivative}]
By \eqref{eq:closed-subspace-chaos-projection}, the order-$m$ tensor of
an $\mathcal F_E$-measurable variable lies in $E^{\odot m}$.  For
$h\in E$ and $m\geq1$, write $I_m(h^{\otimes m})$ for its Wiener
integral in either realization.  To apply the closed derivatives to
this Hermite polynomial, use the cutoff from the start of this appendix
in the single variable $x=W_E(h)$.  For any polynomial $p$, Gaussian
integrability and the product rule give $p_R(x)\to p(x)$ and
$p_R'(x)\to p'(x)$ in $L^2$, where $p_R(x)=p(x)\chi(x/R)$.
The cylinder derivatives of $p_R(x)$ are $p_R'(x)P_s^{\mathrm{amb}}h$
and $p_R'(x)P_s^Eh$.  Both projected vectors are fixed, so closedness
allows us to pass to the limit in each derivative.  Applying this to
$I_m(h^{\otimes m})$ gives
\[
 \begin{aligned}
 D_s^{\mathrm{amb}}I_m(h^{\otimes m})
 &=m I_{m-1}(h^{\otimes(m-1)})P_s^{\mathrm{amb}}h\\
 &=\jmath_s D_s^E I_m(h^{\otimes m}),
 \end{aligned}
\]
because $P_s^{\mathrm{amb}}h=\jmath_s P_s^E h$.  Constants have
derivative zero.  Polarization and linearity give the identity on
finite sums of symmetric tensors in finitely many coordinates,
so the two graph norms agree there.
To take graph closures, choose an orthonormal basis of $E_s$ for each
$s\geq1$ and extend it to an orthonormal basis of $V_s$.  The union
of the extended bases is an orthonormal basis of $V$.  For each basis
vector $e\in V_s$, the Gaussian coordinate $W_V(e)$ has weight $s$.
Write $c_\alpha$ for the coefficients of $H$ in the normalized Hermite
products of these coordinates.  For each
finite-support multi-index $\alpha$, let $m_s(\alpha)$ be the sum of
its exponents in the weight-$s$ coordinates.  Differentiation lowers
one exponent, as in the calculation following
\Cref{lem:closed-subspace-derivative}.  Gaussian integration by parts
against the same products identifies the coefficients of the closed
derivative, so its squared graph norm is
$\sum_{\alpha}(1+m_s(\alpha))|c_\alpha|^2$, summed over all finite-support
multi-indices.  For an $\mathcal F_E$-measurable $H$, every coefficient
involving a coordinate outside $E$ vanishes.  When the displayed sum
is finite, the finite Hermite sums therefore approximate $H$ in both
graph norms.  Each such sum is a polynomial in finitely many coordinates
from $E$.  The cutoff argument at the start of this appendix approximates
it in both graph norms by bounded smooth cylinders in the same coordinates.
This proves
\Cref{eq:ambient-restricted-derivative}; this is the componentwise content
of \cite[Lemmas~15.94 and~15.95]{JansonGaussian}.
This completes the proof.
\end{proof}

\begin{lemma}\label{lem:semigroup-variance}
Let $f$ be either a real-valued smooth function on
$G_{\mathbb K}(n)$ or a bounded real-valued function in
$\operatorname{Dom}((\mathcal A_{\mathrm w}^{\mathbb K,E})^{1/2})$
on the Gaussian space.  Then, for every $\varepsilon>0$,
\begin{equation}\label{eq:semigroup-variance}
 T_\varepsilon(f^2)-(T_\varepsilon f)^2
 =2\int_0^\varepsilon T_r\mathscr C^T(T_{\varepsilon-r}f)\dd r
\end{equation}
in $L^1$.
\end{lemma}

\begin{proof}
On either smooth core, differentiate
$r\mapsto T_r((T_{\varepsilon-r}f)^2)$.
The product rule for $L$ gives its derivative as
$2T_r\mathscr C^T(T_{\varepsilon-r}f)$.
At $r=0$ and $r=\varepsilon$ the values are $(T_\varepsilon f)^2$ and
$T_\varepsilon(f^2)$, respectively.  Integrating gives
\Cref{eq:semigroup-variance}; this is the interpolation identity in
\cite[Equations~(3.1.20)--(3.1.21)]{bakry-gentil-ledoux2014}.

In the application to \Cref{thm:gradient-transfer}, $E$ is the separable
graded space supplied by \Cref{thm:heat-packet-compactness}.
For bounded $f$ in the weighted Gaussian form domain over a general
closed graded space $E$, take a sequence of smooth cylinders converging
to $f$ in form norm.
Let $E^{(j)}$ be the span of the homogeneous directions used by the first
$j$ cylinders.  The closure of $\bigcup_{j\geq1}E^{(j)}$ is a separable
graded subspace of $E$, and $f$, as an $L^2$ limit of these cylinders,
is measurable with respect to its completed Gaussian sigma-algebra.
Let $\mathcal F_j$ be the completion of
$\sigma(W_E(h)\mid h\in E^{(j)})$ and set
\[
 f_j:=Q_{1/j}^{\mathbb K,E}\E[f\mid\mathcal F_j].
\]
Finite-dimensional Gaussian smoothing makes $f_j$ a smooth cylinder,
and the Markov property gives $\norm{f_j}_\infty\leq\norm f_\infty$.
Let $P_j$ be the orthogonal projection of $E$ onto $E^{(j)}$.
By \eqref{eq:closed-subspace-chaos-projection}, under the Wiener--It\^o
identification the restriction of $\E[\,\cdot\mid\mathcal F_j]$ to the
$m$th chaos corresponds to $P_j^{\odot m}$.
Since $E^{(j)}$ is graded, $P_j$ preserves each $E_s$, so
$P_j^{\odot m}$ preserves physical weight.  The semigroup
$Q_t^{\mathbb K,E}$ acts by $e^{-tq}$ on weight $q$.  Hence for every
$g\in L^2(\Omega,\mathcal F_E,\mathbb P;\R)$ and $t\geq0$,
\[
 \E[Q_t^{\mathbb K,E}g\mid\mathcal F_j]
 =Q_t^{\mathbb K,E}\E[g\mid\mathcal F_j].
\]
The conditional expectation $\E[\,\cdot\mid\mathcal F_j]$ is contractive
in the form norm and fixes the $j$th cylinder in the original approximating
sequence.  Since
these cylinders converge to $f$ in the form norm, so does
$\E[f\mid\mathcal F_j]$.
Strong continuity of $Q_t^{\mathbb K,E}$ in that norm then gives
$f_j\to f$ in form norm.
For form-domain functions $g_j,g$,
\[
 \norm{\mathscr C_{\mathrm w}^{\mathbb K}(g_j)-\mathscr C_{\mathrm w}^{\mathbb K}(g)}_1
 \leq
 \left(\sqrt{\E\mathscr C_{\mathrm w}^{\mathbb K}(g_j)}
 +\sqrt{\E\mathscr C_{\mathrm w}^{\mathbb K}(g)}\right)
 \sqrt{\E\mathscr C_{\mathrm w}^{\mathbb K}(g_j-g)}.
\]
Set $A:=\mathcal A_{\mathrm w}^{\mathbb K,E}$. Since $Q_s^{\mathbb K,E}$
acts by $e^{-sq}$ on weight $q$, we have
$\norm{Q_s^{\mathbb K,E}h}_{\mathrm{form},A}\leq\norm h_{\mathrm{form},A}$
for every $h\in\operatorname{Dom}(A^{1/2})$ and $s\geq0$.
Taking $g_j=Q_s^{\mathbb K,E}f_j$ and $g=Q_s^{\mathbb K,E}f$ in the preceding
estimate therefore gives
\[
 \begin{aligned}
 &\sup_{0\leq s\leq\varepsilon}
 \norm{\mathscr C_{\mathrm w}^{\mathbb K}(Q_s^{\mathbb K,E}f_j)
       -\mathscr C_{\mathrm w}^{\mathbb K}(Q_s^{\mathbb K,E}f)}_1\\
 &\qquad\leq
 \bigl(\norm{f_j}_{\mathrm{form},A}+\norm f_{\mathrm{form},A}\bigr)
 \norm{f_j-f}_{\mathrm{form},A}\longrightarrow0.
 \end{aligned}
\]
Together with the $L^1$-contractivity of $Q_r^{\mathbb K,E}$, this proves
$L^1$ convergence on the right of \Cref{eq:semigroup-variance}.
On the left, $L^1$ convergence follows from $f_j\to f$ in $L^2$.
This completes the proof.
\end{proof}

\begin{lemma}\label{lem:variance-time-zero}
If $H$ is bounded and belongs to the form domain of
$\mathcal A_{\mathrm w}^{\mathbb K,E}$, then
\[
 \frac{Q_\varepsilon^{\mathbb K,E}(H^2)
 -(Q_\varepsilon^{\mathbb K,E}H)^2}{2\varepsilon}
 \longrightarrow\mathscr C_{\mathrm w}^{\mathbb K}(H)
 \quad\text{in $L^1$ as $\varepsilon\downarrow0$}.
\]
\end{lemma}

\begin{proof}
By \Cref{eq:spectral-calculus-form}, $Q_r^{\mathbb K,E}H\to H$
in the form norm as $r\downarrow0$.
The carr\'e du champ estimate in the proof of
\Cref{lem:semigroup-variance} then gives
$\mathscr C_{\mathrm w}^{\mathbb K}(Q_r^{\mathbb K,E}H)
\to\mathscr C_{\mathrm w}^{\mathbb K}(H)$ in $L^1$.
By the $L^1$ contraction and strong continuity of $Q_r^{\mathbb K,E}$,
\[
 \sup_{0\leq r,s\leq\varepsilon}
 \bigl\|Q_r^{\mathbb K,E}
 \mathscr C_{\mathrm w}^{\mathbb K}(Q_s^{\mathbb K,E}H)
 -\mathscr C_{\mathrm w}^{\mathbb K}(H)\bigr\|_1
 \longrightarrow0
 \quad(\varepsilon\downarrow0).
\]
The conclusion follows from \Cref{eq:semigroup-variance} by setting
$s=\varepsilon-r$ and averaging over $0\leq r\leq\varepsilon$.
\end{proof}

\section*{Acknowledgments}

Takashi Shioya was supported by JSPS KAKENHI Grant Number 24K06729.
Pietro Ursino acknowledges financial support from the Universit\`a degli
Studi di Catania, PIAno di inCEntivi per la RIcerca di Ateneo 2024/2026 -
Linea di intervento 1.

Shigeaki Yokota used Claude, ChatGPT, and the GPT-5.5 and GPT-5.6 series
of Codex models as artificial-intelligence-assisted tools in preparing
this manuscript.  
Takashi Shioya used ChatGPT 6.2 Astra to help edit the English and clarify the mathematical exposition in this manuscript.
The authors are responsible for the mathematical content of the manuscript.

The authors would like to thank Alessio Figalli for helpful discussions.

\end{document}